\documentclass[10pt]{article}
\usepackage[utf8]{inputenc}
\usepackage[T1]{fontenc}
\usepackage[english]{babel}
\usepackage{lmodern}
\usepackage{microtype}
\usepackage[a4paper,margin=1.9cm]{geometry}
\usepackage{amsmath,amssymb,amsfonts,amsthm,mathtools}
\usepackage{mathrsfs}
\usepackage{bm}
\usepackage{stmaryrd}
\usepackage{enumitem}
\usepackage{xcolor}
\usepackage{hyperref}
\hypersetup{
  colorlinks=true,
  linkcolor=blue!60!black,
  citecolor=blue!60!black,
  urlcolor=blue!60!black
}

\theoremstyle{plain}
\newtheorem{theorem}{Theorem}[section]
\newtheorem{proposition}[theorem]{Proposition}
\newtheorem{lemma}[theorem]{Lemma}
\newtheorem{corollary}[theorem]{Corollary}
\theoremstyle{definition}
\newtheorem{definition}[theorem]{Definition}

\newtheorem{remark}[theorem]{Remark}
\newtheorem*{remark*}{Remark}
\newtheorem*{definition*}{Definition}
\mathtoolsset{showonlyrefs}

\newcommand{\R}{\mathbb R}
\newcommand{\N}{\mathbb N}
\newcommand{\E}{\mathbb E}
\newcommand{\PP}{\mathbb P}

\newcommand{\Id}{\mathrm{Id}}

\newcommand{\bbW}{\mathbb{W}}

\newcommand{\tomega}{\widetilde\omega}

\newcommand{\ZZ}{\mathbb Z}
\newcommand{\XX}{\mathbb X}

\providecommand{\vvvert}{|\kern-1pt|\kern-1pt|}

\title{\textbf{Probability density with respect to Lebesgue measure for the solution
of the rough Feynman--Kac equation with Brownian input via Malliavin calculus}}
\author{Mehdi THAOUI\textbf{}}
\date{}
\begin{document}

\maketitle

\begin{abstract}
We consider the Feynman--Kac functional \(u(s,x;\mathbf W)\) associated with a
stochastic differential equation perturbed by a Brownian rough path \(\mathbf W\).
We show that \(u(s,x;\mathbf W)\) is Malliavin differentiable with respect to
\(\mathbf W\), that its derivative has moments of all orders, and that, under some conditions, its Malliavin matrix is non-degenerate. As a
consequence, the law of \(u(s,x;\mathbf W)\) has a  density with respect to
Lebesgue measure.
\end{abstract}
\noindent\textbf{Keywords:} rough paths; Feynman--Kac formula; Malliavin calculus;
Brownian rough paths; Hörmander condition; Greedy partitions; Probability density; Lebesgue measure; Grönwnall lemma; Cameron-Martin.

\tableofcontents

\section{Introduction}
We work on a probability space \((\Omega_{\mathbf W},\mathcal F_{\mathbf W},\PP_{\mathbf W})\)
carrying a Brownian rough path with its Stratonovich lift
\[
  \mathbf W:\Omega_{\mathbf W}\longrightarrow\mathcal C^{\alpha}_{g}\bigl([0,T];\R^{n}\bigr),
  \qquad \alpha:=\frac1p\in\Bigl(\frac13,\frac12\Bigr),
\]
which is geometric and \(\alpha\)-Hölder. In particular, \(\mathbf W\) has finite
\(p\)-variation: for every \(0\leq u<v\leq T\),
\[
  \|W\|_{p\text{-var};[u,v]}\leq\|W\|_{\alpha}\,(v-u)^{\alpha},
  \qquad
  \|\mathbb W\|_{\frac p2\text{-var};[u,v]}\leq\|\mathbb W\|_{2\alpha}\,(v-u)^{2\alpha},
\]
so that \(\mathbf W\in\mathcal C^{p\text{-var}}_{g}([0,T];\R^{n})\).

A deterministic realisation of $\mathbf W$ is denoted by
$\mathbf w$.
We consider the backward rough equation
\begin{equation}\label{eq:backward-rough}
-du_t
=
Lu_t\,dt
+\sum_{j=1}^n\Gamma_j u_t\,d\mathbf w_t^j,
\qquad
u_T=g.
\end{equation}
For a  test function $\varphi:\mathbb R^d\to\mathbb R$,
the operators are defined by
\[
L\varphi(x)
=
\frac12\operatorname{Tr}\!\left(
\sigma(x)\sigma(x)^\top D_x^2\varphi(x)
\right)
+b(x)\cdot D_x\varphi(x)
+c(x)\varphi(x),
\]
and
\[
\Gamma_j\varphi(x)
=
\beta_j(x)\cdot D_x\varphi(x)
+\gamma_j(x)\varphi(x),
\qquad j=1,\ldots,n.
\]
Here
\[
b,\beta_1,\ldots,\beta_n:\mathbb R^d\to\mathbb R^d,
\qquad
\sigma=(\sigma_1,\ldots,\sigma_m):
\mathbb R^d\to\mathbb R^{d\times m},
\]
and
\[
c,\gamma_1,\ldots,\gamma_n,g:\mathbb R^d\to\mathbb R.
\]
Throughout this article, we assume that
\[
b,\sigma_1,\ldots,\sigma_m,\beta_1,\ldots,\beta_n
\in C_b^\infty(\mathbb R^d;\mathbb R^d),
\qquad
c,\gamma_1,\ldots,\gamma_n,g
\in C_b^\infty(\mathbb R^d;\mathbb R).
\]
\medskip
\noindent -- {\it Pathwise Feynman--Kac formula.}

The temporal irregularity of $\mathbf w$ requires rough
integration, while a possible lack of spatial regularity
leads to the analytically weak formulation
\cite[Definitions~2.3 and~2.6]{DFS2017}:
\[
\langle u_t,\varphi\rangle
=
\langle g,\varphi\rangle
+\int_t^T\langle u_r,L^\ast\varphi\rangle\,dr
+\sum_{j=1}^n
\int_t^T\langle u_r,\Gamma_j^\ast\varphi\rangle
\,d\mathbf w_r^j,
\qquad
\varphi\in C_c^\infty(\mathbb R^d),
\]
where $L^\ast$ and $\Gamma_j^\ast$ are the formal adjoints.
The controlled-path structure of the integrands gives
meaning to the rough integrals.

Let $B$ be an auxiliary $m$-dimensional Brownian motion on an auxiliary probability
space $(\Omega_B,\mathcal{F}_B,\mathbb{P})$, and let
$X^{s,x,\mathbf{w}}$ solve
\begin{equation}\label{eq:mixed}
  \mathrm dX^{s,x,\mathbf w}_{r}
  =b\bigl(X^{s,x,\mathbf w}_{r}\bigr)\,\mathrm dr
   +\sum_{i=1}^{m}\sigma_{i}\bigl(X^{s,x,\mathbf w}_{r}\bigr)\,\mathrm dB^{i}_{r}
   +\sum_{j=1}^{n}\beta_{j}\bigl(X^{s,x,\mathbf w}_{r}\bigr)\,\mathrm d\mathbf w^{j}_{r},
  \qquad X^{s,x,\mathbf w}_{s}=x .
\end{equation}
The Brownian integral is understood in the Itô sense;
the construction of this mixed equation is given
in \cite{DOR2015}. Its Feynman--Kac representation is
\[
u(s,x;\mathbf w)
=
\mathbb E_B\!\left[
g(X_T^{s,x;\mathbf w})
\exp\!\left(
\int_s^T c(X_r^{s,x;\mathbf w})\,dr
+\sum_{j=1}^n
\int_s^T\gamma_j(X_r^{s,x;\mathbf w})
\,d\mathbf w_r^j
\right)
\right].
\]
\begin{remark*}
Theorem~2.8 in \cite{DFS2017} gives $u\in C_b^{0,4}$ under
finite differentiability assumptions. Since our coefficients
and terminal function $g$ belong to $C_b^\infty$, its
differentiation argument extends to every spatial order,
using \cite[Lemma~4.19]{DFS2017}. Hence, for each fixed
$\mathbf w$,
\[
u(\cdot,\cdot;\mathbf w)
\in\bigcap_{k\ge0}C_b^{0,k}([0,T]\times\mathbb R^d).
\]
\end{remark*}
When $\mathbf W$ is Brownian, we study the law of
$u(s,x;\mathbf W)$ and the existence of a density with respect to Lebesgue measure
using Malliavin calculus.

\medskip
\noindent -- {\it Malliavin calculus, Hörmander condition and the problems faced.}
We recall the following criterion, which underlies
Malliavin-calculus proofs of probability density with respect to Lebesgue measure for SDEs.

\medskip
\noindent
\textbf{Theorem (\cite[Theorem~6.7]{HairerASA}).}
\label{thm:kolchi}
\textit{
Let $F=(F^1,\ldots,F^N)$ be Malliavin smooth, and let
\[
\mathcal M_F
=
\bigl(\langle DF^i,DF^j\rangle_{\mathcal H}\bigr)_{i,j}.
\]
If $\mathcal M_F$ is almost surely invertible and
\[
\mathbb E\!\left[\|\mathcal M_F^{-1}\|^q\right]<\infty
\qquad\text{for every }q\geq1,
\]
then the law of $F$ has a  density with respect
to Lebesgue measure on $\mathbb R^N$.
}

This work aims to lay the groundwork for applying the preceding
theorem \ref{thm:kolchi} to determine conditions under which the Feynman--Kac functional
$u(s,x;\mathbf{W})$ admits a density with respect to Lebesgue measure. Before addressing this question, we must establish that
$u(s,x;\mathbf{W})$ is $\mathcal{F}_W$-measurable.
This is the purpose of Section~\ref{sec:mesurabilite}.

The natural directions for differentiation are those of the
Cameron--Martin space $\mathcal{H}$ associated with $W$.
Translations along these directions preserve the equivalence class
of the Gaussian measure: the original and translated measures have
the same null sets. This makes translation compatible with random
variables defined up to almost-sure equality. For Brownian motion,
\[
\mathcal{H}
=
\left\{
h:[0,T]\to\mathbb{R}^n:
h(0)=0,\;
h \text{ is absolutely continuous},\;
\dot h\in L^2([0,T];\mathbb{R}^n)
\right\}.
\]
For a general Gaussian process, $\mathcal{H}$ depends on its
covariance; see \cite[Section~3.2 and Theorem~3.44]{HairerASA}.

For a sufficiently regular functional $F$, differentiation along
$h\in\mathcal{H}$ takes the form
\[
D_hF
=
\left.\frac{d}{d\varepsilon}
F(W+\varepsilon h)\right|_{\varepsilon=0}
=
\langle DF,h\rangle_{\mathcal{H}}.
\]
When $F$ depends on the enhanced signal $\mathbf{W}$, the perturbation
is understood through rough path translation,
$T_{\varepsilon h}\mathbf{W}$ defined in the remark \ref{rem:translation}.

Our setting introduces an additional difficulty:
$u(s,x;\mathbf{W})$ is defined through an expectation over an auxiliary
Brownian motion $B$. There are therefore two probability spaces,
carrying different sources of randomness. For each fixed rough path
$\mathbf{w}$, the characteristic process $X^{s,x,\mathbf{w}}$ 
remains random with respect to $B$; after taking the expectation
$\mathbb{E}_B$, the resulting functional depends only on
$\mathbf{w}$. In particular, $u(s,x;\mathbf{W})$ is not directly
presented as the solution of an ordinary finite-dimensional SDE.

The first task is consequently to understand how differentiation
of the characteristic process passes through the terminal function,
the Feynman--Kac weight and the auxiliary expectation in the section \ref{sec:derv}.
To this end, we establish a version of the rough Gronwall lemma
with a controlled source term \ref{lem:gronwall-condition-initiale}, which in this case is 
the Cameron--Martin translations. This lemma is the key ingredient
in differentiating the characteristic process $X^{s,x,\mathbf{w}}$. Along the way, we use several
auxiliary inequalities, collected in Appendices \ref{sec:prem} and \ref{subsec:general}.
Combining these estimates allows us to establish the differentiability
and integrability properties of $u(s,x;\mathbf{W})$ stated in
Proposition~\ref{prop:dervu}.

As required by the density criterion, we must also establish that
$u(s,x;\mathbf{W})\in L^q(\Omega_W)$ for every $q\geq1$.
Its definition involves an expectation over the auxiliary probability
space $(\Omega_B,\mathcal{F}_B,\mathbb{P}_B)$ in the section \ref{sec:integra} , whose integrand contains
quantities that depend on $\mathbf{w}$ but are deterministic with
respect to the Brownian randomness. To control this dependence,
we derive an inequality that allows us to factor these quantities
out of the auxiliary expectation, as established in
Proposition~\ref{prop:integrabilite-omega-tilde}.
The resulting bounds are expressed in terms of quantities to which
Theorem~\ref{thm:Lyons-Catter} applies, yielding the desired
integrability result in Proposition~\ref{prop:integrabilite-Dhu}.

The $L^q$ estimates for the Malliavin derivatives, valid for every
$q\geq1$, will be used together with a suitable non-degeneracy condition
to establish inverse-moment estimates for the Malliavin covariance
matrix in the section \ref{sec:hormander}. We first give a more simple representation of the matrix
introduced in Definition~\ref{def:matrice-malliavin}, then use the
probabilistic tools collected in Section~\ref{subsec:outils}. Our approach follows Hairer's
proof \cite{HairerASA} of H\"ormander's theorem. Note that our proof of non-degeneracy uses neither the classical Norris
lemma~\cite{Norris1986} nor its rough path version
\cite[Section~6.4]{FrizHairer2020}. This is the main new point of the article: we
incorporate the Feynman--Kac weight into an additional coordinate \(y\), and express
the Malliavin matrix through the functionals
\(\mathcal Z_{\overline\Gamma_k}(r)=\E_B[(\overline\Gamma_kv)(r,\overline X_r)]\). At
\(r=s\), these functionals equal \(\eta\cdot\overline\beta_k(\overline x)\), where the last
component of \(\eta\) is \(u(s,x;\mathbf w)\) itself, which does not vanish as soon as
\(g\) has a sign. Non-degeneracy then reduces to a spanning condition on the vectors
\(\overline\beta_k(\overline x)\) at the single point \(\overline x\), with no Lie brackets.
Besides, we will give a remark \ref{rem:D1p-regularite} at the end about the regularity of this probability density.

The objective of this article is to find an analogous condition for which the Feynman--Kac functional has a probability density with respect to the Lebesgue measure.

\medskip
\noindent -- {\it The main result.}
\paragraph{Augmented system } ~\label{sec:setting}
For $z=(x,y)\in\mathbb R^d\times\mathbb R$, define
\begin{equation} 
\label{eq:sys}    
\overline b(x,y)
=
\begin{pmatrix}
b(x)\\ yc(x)
\end{pmatrix},
\qquad
\overline\sigma_i(x,y)
=
\begin{pmatrix}
\sigma_i(x)\\ 0
\end{pmatrix},
\qquad
\overline\beta_j(x,y)
=
\begin{pmatrix}
\beta_j(x)\\ y\gamma_j(x)
\end{pmatrix}.
\end{equation}
\begin{theorem}[Density of the Feynman--Kac functional]
\label{thm:densite-feynman-kac}
Let \(s\in[0,T)\), \(x\in\R^{d}\) and \(\overline x:=(x,1)\in\R^{d+1}\). Assume that
\[
  \mathrm{Span}\bigl\{\overline\beta_{j}(\overline x)\ :\ j\in\llbracket1,n\rrbracket\bigr\}=\R^{d+1}
\]
and that
\[
  g\geq c_{0}>0
  \qquad\text{or}\qquad
  g\leq -c_{0}<0
  \qquad\text{on }\R^{d}.
\]
Then the Feynman--Kac solution \(u(s,x;\mathbf W)\) has a probability density
with respect to Lebesgue measure on \(\R\).
\end{theorem}
Note that the spanning condition requires \(n\geq d+1\).
The organisation of this article has been already stated above.
\begin{remark*}
\label{rem:pvar-holder}
Throughout this article we work with the \(p\)-variation topology, with the
exception of Subsection~\ref{subsec:nondegenerescence}, where we work with the
\(\alpha\)-Hölder topology, \(\alpha=1/p\). This is consistent, since an
\(\alpha\)-Hölder rough path has finite \(p\)-variation.
\end{remark*}
\subsection*{Acknowledgements}
I would like to express my special thanks to Ismaël Bailleul for his
guidance, help and constant encouragement throughout this work
\section{Measurability of the Feynman--Kac functional}
\label{sec:mesurabilite}
Throughout this section, \((s,x)\in[0,T]\times\R^d\) is fixed, and we consider
\begin{equation}
\label{eq:def-Psi}
  \Psi_{s,x}:\ \mathcal C_g^{p\text{-var}}\bigl([0,T];\R^n\bigr)\longrightarrow\R,
  \qquad
  \Psi_{s,x}(\mathbf w):=u(s,x;\mathbf w).
\end{equation}

\paragraph{Notation.}
For a rough path \(\mathbf w=(w,\mathbb W)\) we denote by
\[
  \mathbf Z=(Z,\mathbb Z),\qquad Z_{t}:=(t,B_{t},w_{t}),
\]
the full driver, whose second level is
\[
  \mathbb Z_{u,v}=
  \begin{pmatrix}
    \tfrac12(v-u)^{2} & \int_{u}^{v}(r-u)\,\mathrm dB_{r} & \int_{u}^{v}(r-u)\,\mathrm dw_{r}\\[4pt]
    \int_{u}^{v}B_{u,r}\,\mathrm dr & \mathbb B_{u,v} & \int_{u}^{v}B_{u,r}\otimes\mathrm dw_{r}\\[4pt]
    \int_{u}^{v}w_{u,r}\,\mathrm dr & \int_{u}^{v}w_{u,r}\otimes\mathrm dB_{r} & \mathbb W_{u,v}
  \end{pmatrix},
  \qquad s\leq u<v\leq T.
\]
Here the \(B\otimes B\) block is the Stratonovich lift \(\mathbb B\) of \(B\), the cross integrals \(\int B\otimes\mathrm dw\) and
\(\int w\otimes\mathrm dB\) are well defined in the following way:
For a fixed path $w$, the integral
\[
\int_s^t w_{s,r}^{\,j}\,dB_r^i
\]
is understood in the It\^o sense, while the other cross integral
is defined by integration by parts:
\[
\int_s^t B_{s,r}^{\,i}\,dw_r^j
:=
B_{s,t}^{\,i}w_{s,t}^{\,j}
-
\int_s^t w_{s,r}^{\,j}\,dB_r^i.
\]
We set
\[
  \omega_{\mathbf Z}(u,v)
  :=\|Z\|_{p\text{-var};[u,v]}^{p}+\|\ZZ\|_{\frac p2\text{-var};[u,v]}^{p/2},
  \qquad s\leq u<v\leq T.
\]
To a sequence \((\mathbf w^{k})_{k\geq1}\) correspond \(\mathbf Z^{k}=(Z^{k},\mathbb Z^{k})\),
with \(Z^{k}_{t}=(t,B_{t},w^{k}_{t})\), and the controls \(\omega_{\mathbf Z^{k}}\).

\begin{lemma}[Comparison of controls]
\label{lem:comparaison-controles}
Let \((\mathbf w^{k})_{k\geq1}\) be a sequence of rough paths of finite
\(p\)-variation converging to \(\mathbf w\) in \(\rho_{p\text{-var};[s,T]}\). Then,
there exist \(C_p>0\) and \(k_0\in\N\) such that
\begin{equation}
\label{eq:comparaison-controles}
  \omega_{\mathbf Z^{k}}(u,v)\leq\tfrac12+C_p\,\omega_{\mathbf Z}(u,v),
  \qquad
  \forall k\geq k_0,\ \forall\,[u,v]\subseteq[s,T].
\end{equation}
\end{lemma}

\begin{proof}
Let \(\varepsilon>0\); there exists \(k_0\in\N\) such that
\(\rho_{p\text{-var};[s,T]}(\mathbf Z^{k},\mathbf Z)\leq\varepsilon\) for
\(k\geq k_0\). Then
\[
  \rho_{p\text{-var};[u,v]}\bigl(\mathbf Z^{k},\mathbf Z\bigr)\leq\varepsilon
  \qquad(\forall\,[u,v]\subseteq[s,T]),
\]
hence
\[
  \bigl\|Z^{k}-Z\bigr\|_{p\text{-var};[u,v]}\lesssim\varepsilon,
  \qquad
  \bigl\|\ZZ^{k}-\ZZ\bigr\|_{\frac p2\text{-var};[u,v]}\lesssim\varepsilon,
\]
which gives, by the triangle inequality,
\[
  \bigl\|Z^{k}\bigr\|_{p\text{-var};[u,v]}\leq\varepsilon+\|Z\|_{p\text{-var};[u,v]},
  \qquad
  \bigl\|\ZZ^{k}\bigr\|_{\frac p2\text{-var};[u,v]}\leq\varepsilon+\|\ZZ\|_{\frac p2\text{-var};[u,v]}.
\]
Using the convexity inequality \((a+b)^{q}\leq2^{q-1}(a^{q}+b^{q})\) for \(q\geq1\), we obtain
\[
  \bigl\|Z^{k}\bigr\|_{p\text{-var};[u,v]}^{p}\leq2^{p-1}\varepsilon^{p}+2^{p-1}\|Z\|_{p\text{-var};[u,v]}^{p},
\]
\[
  \bigl\|\ZZ^{k}\bigr\|_{\frac p2\text{-var};[u,v]}^{p/2}\leq2^{\frac p2-1}\varepsilon^{p/2}+2^{\frac p2-1}\|\ZZ\|_{\frac p2\text{-var};[u,v]}^{p/2}.
\]
Summing and setting \(C_p:=2^{p-1}\), we get
\[
  \omega_{\mathbf Z^{k}}(u,v)
  \leq
  \bigl(2^{p-1}\varepsilon^{p}+2^{\frac p2-1}\varepsilon^{p/2}\bigr)
  +C_p\,\omega_{\mathbf Z}(u,v).
\]
It then suffices to choose \(\varepsilon>0\) small enough so that
\(2^{p-1}\varepsilon^{p}+2^{\frac p2-1}\varepsilon^{p/2}\leq\tfrac12\), and
\(k_0\) associated with this \(\varepsilon\), to obtain
\eqref{eq:comparaison-controles}.
\end{proof}

\begin{lemma}[Local bound on the number of jumps]
\label{lem:N1-local}
Under the assumptions of Lemma~\ref{lem:comparaison-controles}, for all
\(k\geq k_0\) and all \([u,v]\subseteq[s,T]\),
\[
  N_{1,[u,v]}\bigl(\mathbf Z^{k}\bigr)\leq2\,C_p\,\omega_{\mathbf Z}(u,v).
\]
\end{lemma}

\begin{proof}
Set \(N:=N_{1,[u,v]}\bigl(\mathbf Z^{k}\bigr)\) and let
\(u=\tau_0<\tau_1<\cdots<\tau_N<\tau_{N+1}=v\) be the greedy times of
\(\omega_{\mathbf Z^{k}}\) on \([u,v]\) (see \eqref{eq:greedy-times}), with resolution \(1\),
so that \(\omega_{\mathbf Z^{k}}(\tau_i,\tau_{i+1})=1\) for \(i=0,\dots,N-1\). By
\eqref{eq:comparaison-controles}, we have
\[
  N=\sum_{i=0}^{N-1}\omega_{\mathbf Z^{k}}(\tau_i,\tau_{i+1})
   \leq\sum_{i=0}^{N-1}\Bigl(\tfrac12+C_p\,\omega_{\mathbf Z}(\tau_i,\tau_{i+1})\Bigr)
   =\frac N2+C_p\sum_{i=0}^{N-1}\omega_{\mathbf Z}(\tau_i,\tau_{i+1}).
\]
Since \(\omega_{\mathbf Z}\) is subadditive, we have
\(\sum_{i=0}^{N-1}\omega_{\mathbf Z}(\tau_i,\tau_{i+1})\leq\omega_{\mathbf Z}(u,v)\),
hence \(N\leq2C_p\,\omega_{\mathbf Z}(u,v)\), which concludes the proof.
\end{proof}

\begin{lemma}[Stability of the number of jumps along the sequence]
\label{lem:stabilite-N1}
Under the assumptions of Lemma~\ref{lem:comparaison-controles}, there exist
\(C_p'>0\) and \(k_0\in\N\) such that
\begin{equation}
\label{eq:stabilite-N1}
  N_{1,[s,T]}\bigl(\mathbf Z^{k}\bigr)
  \leq
  C_p'\Bigl(N_{1,[s,T]}\bigl(\mathbf Z\bigr)+1\Bigr),
  \qquad\forall k\geq k_0 .
\end{equation}
\end{lemma}

\begin{proof}
Set \(M:=N_{1,[s,T]}(\mathbf Z)\) and let
\[
  s=z_0<z_1<\cdots<z_M<z_{M+1}=T
\]
be the greedy partition of \(\omega_{\mathbf Z}\) on \([s,T]\), with resolution \(1\), so that
\begin{equation}
\label{eq:blocs-Z-petits}
  \omega_{\mathbf Z}(z_{i},z_{i+1})\leq1,\qquad \forall i\in\llbracket 0,M\rrbracket .
\end{equation}
Iterating Lemma~\ref{lem:concatenation-N} (Appendix~\ref{sec:prem}) over the \(M\)
interior points \(z_1,\dots,z_M\), we get
\[
  N_{1,[s,T]}\bigl(\mathbf Z^{k}\bigr)
  \leq
  \sum_{i=0}^{M}N_{1,[z_i,z_{i+1}]}\bigl(\mathbf Z^{k}\bigr)+M .
\]
Applying Lemma~\ref{lem:N1-local} on each \([z_i,z_{i+1}]\), then
\eqref{eq:blocs-Z-petits}, we obtain, for \(k\geq k_0\),
\[
  N_{1,[s,T]}\bigl(\mathbf Z^{k}\bigr)
  \leq
  2C_p\sum_{i=0}^{M}\omega_{\mathbf Z}(z_i,z_{i+1})+M
  \leq
  2C_p(M+1)+M
  \leq
  \bigl(2C_p+1\bigr)(M+1),
\]
which is \eqref{eq:stabilite-N1} with \(C_p':=2C_p+1\).
\end{proof}

\begin{proposition}[Measurability]
\label{prop:mesurabilite}
For all \((s,x)\in[0,T]\times\R^{d}\), the map
\(\Psi_{s,x}:\mathcal C_{g}^{p\text{-var}}([0,T];\R^{n})\to\R\)
defined in \eqref{eq:def-Psi} is continuous. Consequently, if
\(\mathbf W:\Omega\to\mathcal C_{g}^{p\text{-var}}([0,T];\R^{n})\) is a random rough path, then
\(\omega\mapsto u(s,x;\mathbf W(\omega))\) is a real random variable.
\end{proposition}

\begin{proof}
Let \((\mathbf w^{k})_{k\geq1}\) be a sequence such that
\(\rho_{p\text{-var};[s,T]}(\mathbf w^{k},\mathbf w)\to0\).

\medskip\noindent\textbf{Step 1.}
By continuity of the Lyons solution map and of the rough integral,
\[
  X_T^{s,x,\mathbf w^{k}}\longrightarrow X_T^{s,x,\mathbf w},
  \qquad
  I_{s,T}^{\mathbf w^{k}}\longrightarrow I_{s,T}^{\mathbf w},
\]
hence, \(g\) being continuous,
\begin{equation}
\label{eq:cv-integrande}
  g\bigl(X_T^{s,x,\mathbf w^{k}}\bigr)\exp\bigl(I_{s,T}^{\mathbf w^{k}}\bigr)
  \xrightarrow[\ k\to+\infty\ ]{}
  g\bigl(X_T^{s,x,\mathbf w}\bigr)\exp\bigl(I_{s,T}^{\mathbf w}\bigr).
\end{equation}
\medskip
\noindent\textbf{Step 2.} By Proposition \ref{prop:rough-integral-greedy}, there exists a constant \(C>0\),
depending only on \(\|\gamma_j\|_\infty\), \(\|D\gamma_j\|_\infty\),
\(\|D^2\gamma_j\|_\infty\) and on the vector fields \(V_\ell\), such that
\[
  \left|\int_s^T\gamma_j\bigl(X_a^{\mathbf w^k}\bigr)\,\mathrm d\mathbf w_a^{k,j}\right|
  \leq
  C\Bigl(N_{1,[s,T]}\bigl(\mathbf Z^k\bigr)+1\Bigr).
\]
Since \(|I_{s,T}^{\mathbf w^k}|\leq\|c\|_\infty(T-s)+\sum_{j=1}^n
\bigl|\int_s^T\gamma_j(X^{\mathbf w^k})\,\mathrm d\mathbf w^{k,j}\bigr|\), we deduce
\begin{equation}
\label{eq:I-vs-N1}
  \bigl|I_{s,T}^{\mathbf w^k}\bigr|
  \leq
  C_1\Bigl(N_{1,[s,T]}\bigl(\mathbf Z^k\bigr)+1\Bigr).
\end{equation}

\medskip
\noindent\textbf{Step 3.} Lemma~\ref{lem:stabilite-N1} applied to \eqref{eq:I-vs-N1} gives, for all
\(k\geq k_0\),
\[
  \bigl|I_{s,T}^{\mathbf w^k}\bigr|
  \leq
  C_2\Bigl(N_{1,[s,T]}\bigl(\mathbf Z\bigr)+1\Bigr),
  \qquad C_2:=C_1\bigl(C_p'+1\bigr),
\]
the right-hand side no longer depending on \(k\). Consequently,
\begin{equation}
\label{eq:domination}
  \Bigl|g\bigl(X_T^{s,x,\mathbf w^k}\bigr)\exp\bigl(I_{s,T}^{\mathbf w^k}\bigr)\Bigr|
  \leq
  \|g\|_\infty\exp\Bigl(C_2\bigl(N_{1,[s,T]}(\mathbf Z)+1\bigr)\Bigr)
  =:H(B),
  \qquad k\geq k_0 .
\end{equation}

\medskip
\noindent\textbf{Step 4.}
\(H\in L^1(\Omega_B)\) by Proposition~\ref{prop:integrabilite-omega-tilde} by taking $h=0$.

\medskip
\noindent\textbf{Step 5.}
From \eqref{eq:cv-integrande}, \eqref{eq:domination}, Step~4 and the dominated
convergence theorem, we deduce
\[
  \Psi_{s,x}(\mathbf w^k)\longrightarrow\Psi_{s,x}(\mathbf w),
\]
hence the result.
\end{proof}

\section{Differentiation in a Cameron--Martin direction}
\label{sec:derv}

The aim of this section is to differentiate the mixed characteristic
\(X^{s,x,\mathbf w}\), and then the Feynman--Kac functional, in a Cameron--Martin
direction. We fix \((s,x)\in[0,T]\times\R^d\), a deterministic realisation
\(\mathbf w\in\mathcal C_g^{p\text{-var}}([0,T];\R^n)\) and a direction
\(h=(h^1,\dots,h^n)\in\mathcal H\). For \(\varepsilon\in\R\), we denote by
\(\mathbf w^\varepsilon:=T_{\varepsilon h}\mathbf w\) the translation of
\(\mathbf w\) in the direction \(\varepsilon h\) (its definition is recalled in
Remark~\ref{rem:translation}), and we set
\[
  X_t^\varepsilon:=X_t^{s,x,\mathbf w^\varepsilon},
  \qquad
  X_t:=X_t^{s,x,\mathbf w}.
\]

The main result is twofold. We first show, in Proposition~\ref{prop:dervcar}, that
\(\varepsilon\mapsto X^{s,x,\mathbf w^\varepsilon}\) is differentiable at
\(\varepsilon=0\), its derivative being the process \(Z^h\) solving the linearised
equation
\[
  Z_t^h
  =
  \int_s^t Db(X_r)Z_r^h\,dr
  +\sum_{a=1}^m\int_s^t D\sigma_a(X_r)Z_r^h\,dB_r^a
  +\sum_{j=1}^n\int_s^t D\beta_j(X_r)Z_r^h\,d\mathbf w_r^j
  +\sum_{j=1}^n\int_s^t \beta_j(X_r)\,dh_r^j .
\]
We then deduce, in Proposition~\ref{prop:dervu}, that
\(\varepsilon\mapsto u(s,x;\mathbf w^\varepsilon)\) is also differentiable at
\(\varepsilon=0\).

\medskip
\noindent\textbf{Organisation of the section.}
The general estimates for rough differential equations that we need are collected
in Appendix~\ref{subsec:general}: concatenation inequalities for controlled paths
(Lemma~\ref{lem:chen}), an a priori estimate of \(X\) and of its controlled
remainder \(R^X\) (Lemma~\ref{lem:estimation-solution-reste}).
Subsection~\ref{subsec:gronwall} contains a rough Gronwall lemma for a linear
equation with controlled source (Lemma~\ref{lem:grownallth}) that is essential to prove the proposition \ref{prop:dervcar}, and the version with
non-zero initial condition (Corollary~\ref{lem:gronwall-condition-initiale})
provides an exponential control in terms of the number of greedy jumps of the
driver that will be used in the section \ref{sec:hormander}, precisely in the lemma ~\ref{lem:Z-pvar}. Subsection~\ref{subsec:translation} establishes the stability of the map
\(\mathbf w\mapsto X^{s,x,\mathbf w}\) under Cameron--Martin translations
(Lemmas~\ref{lem:cameron-martin} and~\ref{lem:estimation-variation}).
Subsection~\ref{subsec:derivation} finally proves Propositions~\ref{prop:dervcar}
and~\ref{prop:dervu}.

\begin{remark}[Convention on the symbol \(\lesssim\)]
\label{rem:notation}
We write \(x\lesssim y\) to indicate that there exists a constant \(C>0\) such that
\(x\leq Cy\). This notation is used only when \(C\) depends uniquely on upper bounds of
the vector fields and their derivatives, on the parameters \(n\), \(m\), \(p\), and
on the Cameron--Martin direction \(h\). The proof of
Proposition~\ref{prop:dervcar} is an exception to this convention; this point is
made precise there (Remark~\ref{rem:constante-C-preuve}).
\end{remark}
\subsection{Rough Gronwall lemma and variation estimates}
\label{subsec:gronwall}

Lemma~\ref{lem:grownallth} and its Corollary~\ref{lem:gronwall-condition-initiale}
are general results, used respectively in the proof of Proposition~\ref{prop:dervcar} (Lemma ~\ref{lem:Z-pvar}) in
Section~\ref{subsec:derivation} (\ref{sec:hormander}).

\begin{lemma}[Rough Gronwall lemma for a linear equation with controlled source]
\label{lem:grownallth}
Let \(\overline{\mathbf Z}\) be a driving rough path on \([0,T]\) above
\(\overline Z=(t,Z)\), and let \(0\leq a<b\leq T\). Let \(X\) solve
\(dX_t=b(X_t)\,dt+\sum_{j=1}^{m+n}V_j(X_t)\,d\mathbf Z_t^j\). Assume that, for all
\(u<v\) in \([a,b]\),
\begin{equation}
\label{eq:EDR-Delta}
  \Delta_v^\varepsilon-\Delta_u^\varepsilon
  =\int_u^v Db(X_r)\Delta_r^\varepsilon\,dr
   +\sum_{\ell=1}^{m+n}\int_u^v DV_\ell(X_r)\Delta_r^\varepsilon\,d\mathbf Z_r^\ell
   +\mathcal R_{u,v}^\varepsilon,
  \qquad \Delta_a^\varepsilon=0.
\end{equation}
Let \(N\geq m+n\) and let \(\widetilde Z=(\widetilde Z^{m+n+1},\dots,\widetilde Z^{N})\)
denote additional components of the driving path, by which the source term
\(\mathcal R^\varepsilon\) may be controlled. Together with \(\overline Z\) they
form a geometric rough path \(\widehat{\mathbf Z}\) of finite \(p\)-variation above
\(\widehat Z=(\overline Z,\widetilde Z)=(\widehat Z^0,\dots,\widehat Z^N)\), whose
restriction to the first \(1+m+n\) components is \(\overline{\mathbf Z}\); we denote
by \(\widehat\omega\) the control associated with \(\widehat{\mathbf Z}\), so that
\(\overline\omega\lesssim\widehat\omega\). (In the application, namely the proof of
Proposition~\ref{prop:dervcar}, \(\widetilde Z=h\) is the Cameron--Martin direction.)
Assume moreover that \(\mathcal R^\varepsilon\) is controlled by
\(\widehat{\mathbf Z}\), that is, there exist \((\mathcal R^\varepsilon)'\) and
\(\widetilde{\mathcal R}^\varepsilon\) such that
\begin{equation}
\label{eq:source-controlee}
  \mathcal R_{u,v}^{\varepsilon}
  =\bigl(\mathcal R^\varepsilon\bigr)_{u}^{\prime 0}(v-u)
   +\sum_{\ell=1}^{m+n}\bigl(\mathcal R^\varepsilon\bigr)_{u}^{\prime\ell}Z_{u,v}^{\ell}
   +\sum_{\ell=m+n+1}^{N}\bigl(\mathcal R^\varepsilon\bigr)_{u}^{\prime\ell}\widetilde Z_{u,v}^{\ell}
   +\widetilde{\mathcal R}_{u,v}^{\varepsilon},
\end{equation}
and that there exist constants \(\Lambda^\varepsilon,G^\varepsilon,M^\varepsilon
\geq0\) such that, for all \(u<v\) in \([a,b]\),
\begin{equation}
\label{eq:hyp-source}
  \|(\mathcal R^\varepsilon)'\|_{p\text{-var};[u,v]}^{p}
  +\|\mathcal R^\varepsilon\|_{p\text{-var};[u,v]}^{p}
  \leq\Lambda^\varepsilon\widehat\omega(u,v),
  \qquad
  \|\widetilde{\mathcal R}^\varepsilon\|_{\frac p2\text{-var};[u,v]}^{\frac p2}
  \leq G^\varepsilon\widehat\omega(u,v),
  \qquad
  \|(\mathcal R^\varepsilon)'\|_{\infty}\leq M^\varepsilon .
\end{equation}
Then there exist constants \(C_1,C_2,K,r>0\), independent of \(\overline{\mathbf Z}\),
of \(\widehat{\mathbf Z}\) and of \(\varepsilon\), such that
\begin{equation}
\label{eq:conclusion-gronwall}
  \|\Delta^\varepsilon\|_{p\text{-var};[a,b]}
  +\bigl\|R^{\Delta^\varepsilon}\bigr\|_{\frac p2\text{-var};[a,b]}
  \leq
  K\exp\!\left(\frac{\widehat\omega(a,b)}{\theta L}\right)
  \left[M^\varepsilon+(\Lambda^\varepsilon)^{1/p}+(G^\varepsilon)^{2/p}\right],
\end{equation}
with \(L=\widehat\omega(a,b)\) and
\(\theta=\min\bigl\{1,\bigl(L(2e^2C'')^p\bigr)^{-1}\bigr\}\), where
\[
  C''=C_2\left[C'\widehat\omega(a,b)^{1/p}+C\bigl(1+\widehat\omega(a,b)\bigr)\right],
  \qquad
  C'=C\,\widehat\omega(a,b)^{1/p},
\]
\[
  C=\bigl[1+\widehat\omega(a,b)^{1-\frac1p}\bigr]
    \left(1+\widehat\omega(a,b)^{1/p}+\widehat\omega(a,b)^{2/p}\right)
    \left(1+\widehat\omega(a,b)\right)(1+C_0),
\]
\[
  C_0:=\exp\!\bigl(2C_1\widehat\omega(a,b)\bigr)
       \left[1+\widehat\omega(a,b)^{1/p}\right]
       \left[1+\widehat\omega(a,b)^{1-\frac1p}\right]^2
       +\left[1+\widehat\omega(a,b)^{1-\frac1p}\right]^2.
\]
In particular, if \(\widehat\omega(a,b)\leq r\), then
\begin{equation}
\label{eq:conclusion-locale}
  \|\Delta^\varepsilon\|_{p\text{-var};[a,b]}
  +\bigl\|R^{\Delta^\varepsilon}\bigr\|_{\frac p2\text{-var};[a,b]}
  \leq
  K\left[M^\varepsilon+(\Lambda^\varepsilon)^{1/p}+(G^\varepsilon)^{2/p}\right].
\end{equation}
\end{lemma}

\begin{proof}
Recall that \(|\widehat Z_{u,v}^j|\leq\widehat\omega(u,v)^{1/p}\) and
\(|\widehat{\ZZ}_{u,v}^{i,j}|\leq\widehat\omega(u,v)^{2/p}\). In order to apply
Lemma~\ref{lem:gronwall-rugueux} to
\(\|\Delta^\varepsilon\|_{p\text{-var};[a,\cdot]}
+\|R^{\Delta^\varepsilon}\|_{\frac p2\text{-var};[a,\cdot]}\), we first bound
separately the increments of each of these two terms.

\medskip\noindent\textbf{Step 1 (increments of
\(\|\Delta^\varepsilon\|_{p\text{-var};[a,\cdot]}\)).}
\emph{Objective: establish the estimate}
\begin{equation*}
  \|\Delta^\varepsilon\|_{p\text{-var};[a,v]}-\|\Delta^\varepsilon\|_{p\text{-var};[a,u]}
  \lesssim
  C'\widehat\omega(u,v)^{1/p}
  \left(\|\Delta^\varepsilon\|_{p\text{-var};[a,v]}
        +\|R^{\Delta^\varepsilon}\|_{\frac p2\text{-var};[a,v]}
        +(\Lambda^\varepsilon)^{1/p}+M^\varepsilon\right),
\end{equation*}
\emph{that is \eqref{eq:step1-conclusion}.}

By \eqref{eq:EDR-Delta},
\begin{equation}
\label{eq:trois-termes}
  |\Delta_{u,v}^\varepsilon|
  \leq
  \left|\int_u^v Db(X_r)\Delta_r^\varepsilon\,dr\right|
  +\sum_{\ell=1}^{m+n}\left|\int_u^v DV_\ell(X_r)\Delta_r^\varepsilon\,d\mathbf Z_r^\ell\right|
  +|\mathcal R_{u,v}^\varepsilon| .
\end{equation}
The first term of \eqref{eq:trois-termes} is bounded directly:
\[
  \left|\int_u^v Db(X_r)\Delta_r^\varepsilon\,dr\right|
  \leq\|Db\|_\infty\int_u^v|\Delta_r^\varepsilon|\,dr
  \lesssim\|\Delta^\varepsilon\|_{p\text{-var};[a,v]}|v-u|
  \lesssim\widehat\omega(u,v)^{\frac1p}\|\Delta^\varepsilon\|_{p\text{-var};[a,v]},
\]
and the third term of \eqref{eq:trois-termes} by assumption \eqref{eq:hyp-source}:
\begin{equation}
\label{eq:terme-c}
  |\mathcal R_{u,v}^{\varepsilon}|\leq\bigl(\Lambda^\varepsilon\widehat\omega(u,v)\bigr)^{\frac1p}.
\end{equation}
For the second term of \eqref{eq:trois-termes}, we fix \(\ell\in\{1,\dots,m+n\}\) and
set
\[
  Y_r^{\varepsilon,\ell}:=DV_\ell(X_r)\Delta_r^\varepsilon ,
\]
so that this term is the rough integral of \(Y^{\varepsilon,\ell}\) against
\(\mathbf Z^\ell\). Proposition~\ref{prop:itegra} allows us to estimate it in the form
\begin{equation}
\label{eq:integrale-rugueuse-brute}
  \left|\int_u^v Y_r^{\varepsilon,\ell}\,d\mathbf Z_r^\ell\right|
  \leq
  |Y_u^{\varepsilon,\ell}||Z_{u,v}^{\ell}|
  +\sum_{j=0}^{N}|(Y^{\varepsilon,\ell})_u^{\prime j}||\widehat{\ZZ}_{u,v}^{j,\ell}|
  +\|Z\|_{p\text{-var};[u,v]}\|R^{Y^{\varepsilon,\ell}}\|_{\frac p2\text{-var};[u,v]}
  +\|\ZZ\|_{\frac p2\text{-var};[u,v]}\|(Y^{\varepsilon,\ell})'\|_{p\text{-var};[u,v]}.
\end{equation}
We must therefore first identify the controlled path \(Y^{\varepsilon,\ell}\), its
Gubinelli derivative and its remainder: this is the purpose of Steps~1.1 and~1.2.

\medskip\noindent\textbf{Step 1.1 (the controlled path \(Y^{\varepsilon,\ell}\), its
derivative and its remainder).}
\emph{Objective: identify \eqref{eq:Yprime} and \eqref{eq:RY}, in order to be able to
apply Proposition~\ref{prop:itegra}.}

Let \(u<v\) in \([a,b]\). Adding and subtracting the necessary terms,
\[
  Y_v^{\varepsilon,\ell}-Y_u^{\varepsilon,\ell}
  =\bigl(DV_\ell(X_v)-DV_\ell(X_u)\bigr)\Delta_u^\varepsilon
   +DV_\ell(X_u)\bigl(\Delta_v^\varepsilon-\Delta_u^\varepsilon\bigr)
   +\bigl(DV_\ell(X_v)-DV_\ell(X_u)\bigr)\bigl(\Delta_v^\varepsilon-\Delta_u^\varepsilon\bigr).
\]
We introduce the augmented driver \(\overline Z_t:=(t,Z_t)\in\R^{1+m+n}\) and the
fields \(\widehat V_0:=b\), \(\widehat V_j:=V_j\) for \(j=1,\dots,m+n\). Since \(X\)
solves \(dX_t=b(X_t)\,dt+\sum_jV_j(X_t)\,d\mathbf Z_t^j\), we can write
\[
  X_{u,v}=\sum_{j=0}^{m+n}\widehat V_j(X_u)\overline Z_{u,v}^j+R_{u,v}^X,
  \qquad
  R_{u,v}^X:=X_{u,v}-b(X_u)(v-u)-\sum_{j=1}^{m+n}V_j(X_u)Z_{u,v}^j,
\]
so that \(X\) is controlled by \(\overline Z=(t,Z)\), with derivative
\((X')_u^0=b(X_u)\) and \((X')_u^j=V_j(X_u)\), \(j=1,\dots,m+n\).

Applying Taylor's formula to \(DV_\ell\) and then replacing \(X_{u,v}\) by its
controlled expansion, we obtain, for every \(z\in\R^d\),
\begin{equation}
\label{eq:Taylor-DV}
  \bigl(DV_\ell(X_v)-DV_\ell(X_u)\bigr)z
  =\sum_{j=0}^{m+n}D^2V_\ell(X_u)\bigl[\widehat V_j(X_u),z\bigr]\overline Z_{u,v}^j
   +\widetilde R_{u,v}^{\ell}z ,
\end{equation}
where
\[
  \widetilde R_{u,v}^{\ell}z
  :=D^2V_\ell(X_u)[R_{u,v}^X,z]
    +\int_0^1(1-\lambda)D^3V_\ell(X_u+\lambda X_{u,v})[X_{u,v},X_{u,v},z]\,d\lambda .
\]
Consequently,
\begin{equation}
\label{eq:R thile}
  \|\widetilde R_{u,v}^{\ell}\|
  \lesssim\|R^X\|_{\frac p2\text{-var};[u,v]}+\|X\|_{p\text{-var};[u,v]}^2
  \lesssim C_0\,\widehat\omega(u,v)^{2/p},
\end{equation}
where we used \(\overline\omega(u,v)\lesssim\widehat\omega(u,v)\), and where the
constant \(C_0\), obtained from Lemma~\ref{lem:estimation-solution-reste}, with
\(C_1>0\) a constant depending only on the vector fields, on the numbers \(m,n\) and
on \(p\), is given by
\[
  C_0:=\exp\!\bigl(2C_1\widehat\omega(a,b)\bigr)
       \left[1+\widehat\omega(a,b)^{1/p}\right]
       \left[1+\widehat\omega(a,b)^{1-\frac1p}\right]^2
       +\left[1+\widehat\omega(a,b)^{1-\frac1p}\right]^2.
\]
The remainder of \(\Delta^\varepsilon\) with respect to \(\widehat Z\) is by definition
\[
  R_{u,v}^{\Delta^\varepsilon}
  :=\Delta_v^\varepsilon-\Delta_u^\varepsilon
    -\sum_{j=0}^{N}(\Delta^\varepsilon)_u^{\prime j}\widehat Z_{u,v}^j ,
  \qquad
  \bigl((\Delta^\varepsilon)'\bigr)_u^j
  =\bigl((\mathcal R^\varepsilon)'\bigr)_u^j
   +\mathbf 1_{\{0\leq j\leq m+n\}}D\widehat V_j(X_u)\Delta_u^\varepsilon .
\]
Applying \eqref{eq:Taylor-DV} first to \(z=\Delta_u^\varepsilon\), then expanding
\(DV_\ell(X_u)(\Delta_v^\varepsilon-\Delta_u^\varepsilon)\), and finally applying
\eqref{eq:Taylor-DV} to \(z=\Delta_v^\varepsilon-\Delta_u^\varepsilon\), and collecting
the terms proportional to \(\widehat Z_{u,v}^j\), we obtain the Gubinelli derivative
\begin{equation}
\label{eq:Yprime}
  (Y^{\varepsilon,\ell})_u^{\prime j}
  =\mathbf 1_{\{0\leq j\leq m+n\}}
   \left[D^2V_\ell(X_u)\bigl[\widehat V_j(X_u),\Delta_u^\varepsilon\bigr]
         +DV_\ell(X_u)D\widehat V_j(X_u)\Delta_u^\varepsilon\right]
   +DV_\ell(X_u)(\mathcal R^\varepsilon)_u^{\prime j},
\end{equation}
and the corresponding remainder
\begin{equation}
\label{eq:RY}
\begin{aligned}
  R_{u,v}^{Y^{\varepsilon,\ell}}
  ={}&\widetilde R_{u,v}^{\ell}\Delta_u^\varepsilon
   +DV_\ell(X_u)R_{u,v}^{\Delta^\varepsilon}+\left(\sum_{j=0}^{m+n}D^2V_\ell(X_u)\bigl[(X')_u^j,\cdot\bigr]\widehat Z_{u,v}^j
          +\widetilde R_{u,v}^{\ell}\right)
    \left(\sum_{j=0}^{N}(\Delta^\varepsilon)_u^{\prime j}\widehat Z_{u,v}^j
          +R_{u,v}^{\Delta^\varepsilon}\right).
\end{aligned}
\end{equation}

\medskip\noindent\textbf{Step 1.2 (bounds on \eqref{eq:Yprime} and \eqref{eq:RY}).}
\emph{Objective: bound the two quantities appearing on the right-hand side of
\eqref{eq:integrale-rugueuse-brute}.}

\noindent\emph{Bound on the remainder.} The delicate point is the estimate of the term
\(\sum_{j}\bigl((\mathcal R^\varepsilon)'\bigr)_u^j\widehat Z_{u,v}^j\). We separate
the directions \(0,\dots,m+n\) from the additional directions. On the one hand,
\[
  \left|\sum_{j=0}^{m+n}D\widehat V_j(X_u)\Delta_u^\varepsilon\widehat Z_{u,v}^j\right|
  \lesssim\widehat\omega(u,v)^{\frac1p}\|\Delta^\varepsilon\|_{p\text{-var};[a,u]} .
\]
On the other hand, the controlled expansion of \(\Delta^\varepsilon\) gives
\[
  \sum_{j=0}^{N}\bigl((\mathcal R^\varepsilon)'\bigr)_u^j\widehat Z_{u,v}^j
  =\Delta_{u,v}^\varepsilon
   -\sum_{j=0}^{m+n}D\widehat V_j(X_u)\Delta_u^\varepsilon\widehat Z_{u,v}^j
   -R_{u,v}^{\Delta^\varepsilon},
\]
hence
\[
  \left|\sum_{j=0}^{N}\bigl((\mathcal R^\varepsilon)'\bigr)_u^j\widehat Z_{u,v}^j\right|
  \leq
  \|\Delta^\varepsilon\|_{p\text{-var};[u,v]}
  +\|\Delta^\varepsilon\|_{p\text{-var};[a,u]}\widehat\omega(u,v)^{1/p}
  +\|R^{\Delta^\varepsilon}\|_{\frac p2\text{-var};[u,v]} .
\]
Since moreover, by \eqref{eq:R thile},
\[
  \left|\sum_{j=0}^{m+n}D^2V_\ell(X_u)\bigl[\widehat V_j(X_u),\cdot\bigr]\widehat Z_{u,v}^j
        +\widetilde R_{u,v}^{\ell}\right|
  \lesssim\widehat\omega(u,v)^{\frac1p}+C_0\widehat\omega(u,v)^{\frac2p},
\]
we obtain
\[
  \left|\sum_{j=0}^{N}(\Delta^\varepsilon)_u^{\prime j}\widehat Z_{u,v}^j
        +R_{u,v}^{\Delta^\varepsilon}\right|
  \lesssim
  \|\Delta^\varepsilon\|_{p\text{-var};[u,v]}
  +\|\Delta^\varepsilon\|_{p\text{-var};[a,u]}\widehat\omega(u,v)^{1/p}
  +\|R^{\Delta^\varepsilon}\|_{\frac p2\text{-var};[u,v]} .
\]
Plugging this into \eqref{eq:RY}, we get
\[
  \left|R_{u,v}^{Y^{\varepsilon,\ell}}\right|
  \lesssim
  C\left(\widehat\omega(u,v)^{2/p}\|\Delta^\varepsilon\|_{p\text{-var};[a,u]}
         +\|R^{\Delta^\varepsilon}\|_{\frac p2\text{-var};[u,v]}
         +\widehat\omega(u,v)^{1/p}\|\Delta^\varepsilon\|_{p\text{-var};[u,v]}\right),
\]
where \(C:=\bigl(1+\widehat\omega(a,b)^{1/p}+\widehat\omega(a,b)^{2/p}\bigr)(1+C_0)\).
Then, for every partition \((t_i)\) of \([u,v]\),
\begin{align*}
  \sum_{t_{i}\in[u,v]}\bigl|R^{Y^{\varepsilon,\ell}}_{t_{i},t_{i+1}}\bigr|^{\frac p2}
  \;\lesssim\;&
  \sum_{t_{i}\in[u,v]}C^{\frac p2}\Bigl(
     \widehat\omega(t_{i},t_{i+1})\,
     \bigl\|\Delta^{\varepsilon}\bigr\|^{\frac p2}_{p\text{-var};[a,t_{i}]}
   +\bigl\|R^{\Delta^{\varepsilon}}\bigr\|^{\frac p2}_{\frac p2\text{-var};[t_{i},t_{i+1}]}
   +\widehat\omega(t_{i},t_{i+1})^{\frac12}\,
    \bigl\|\Delta^{\varepsilon}\bigr\|^{\frac p2}_{p\text{-var};[t_{i},t_{i+1}]}
  \Bigr)
  \\
  \;\lesssim\;&
  C^{\frac p2}\,\bigl\|\Delta^{\varepsilon}\bigr\|^{\frac p2}_{p\text{-var};[a,v]}
  \sum_{t_{i}\in[u,v]}\widehat\omega(t_{i},t_{i+1})
  +C^{\frac p2}\sum_{t_{i}\in[u,v]}
    \bigl\|R^{\Delta^{\varepsilon}}\bigr\|^{\frac p2}_{\frac p2\text{-var};[t_{i},t_{i+1}]}
 \\
  &+C^{\frac p2}\Bigl(\sum_{t_{i}\in[u,v]}\widehat\omega(t_{i},t_{i+1})\Bigr)^{\frac12}
   \Bigl(\sum_{t_{i}\in[u,v]}
     \bigl\|\Delta^{\varepsilon}\bigr\|^{p}_{p\text{-var};[t_{i},t_{i+1}]}\Bigr)^{\frac12},
\end{align*}
where we used the Cauchy--Schwarz inequality in the last sum. Then, taking the power
\(\tfrac2p\) and using the subadditivity of \(\widehat\omega\), of
\(\|\Delta^{\varepsilon}\|^{p}_{p\text{-var}}\) and of
\(\|R^{\Delta^{\varepsilon}}\|^{\frac p2}_{\frac p2\text{-var}}\) (as functions of the
interval), we finally obtain
\begin{equation}
\label{eq:RY-bound}
  \|R^{Y^{\varepsilon,\ell}}\|_{\frac p2\text{-var};[u,v]}
  \lesssim
  C\left(\widehat\omega(u,v)^{\frac1p}\|\Delta^\varepsilon\|_{p\text{-var};[a,v]}
         +\|R^{\Delta^\varepsilon}\|_{\frac p2\text{-var};[u,v]}\right),
\end{equation}
up to replacing \(C\) by
\(\bigl(1+\widehat\omega(a,b)^{1/p}+\widehat\omega(a,b)^{2/p}\bigr)
\bigl(1+\widehat\omega(a,b)^{1/p}\bigr)(1+C_0)\).

\medskip
\noindent\emph{Bound on the derivative.} Set
\(A_{\ell,j}(x)z:=D^2V_\ell(x)[\widehat V_j(x),z]+DV_\ell(x)D\widehat V_j(x)z\), so
that \eqref{eq:Yprime} reads
\((Y^{\varepsilon,\ell})_u^{\prime j}
=\mathbf 1_{\{0\leq j\leq m+n\}}A_{\ell,j}(X_u)\Delta_u^\varepsilon
+DV_\ell(X_u)(\mathcal R^\varepsilon)_u^{\prime j}\). We then have
\begin{equation}
\label{eq:Yprime-sup}
  \left|(Y^{\varepsilon,\ell})_u^{\prime j}\right|
  \lesssim\|\Delta^\varepsilon\|_{p\text{-var};[a,u]}+M^\varepsilon .
\end{equation}
Moreover, for \(u<v\),
\[
\begin{aligned}
  (Y^{\varepsilon,\ell})_v^{\prime j}-(Y^{\varepsilon,\ell})_u^{\prime j}
  ={}&\mathbf 1_{\{0\leq j\leq m+n\}}
      \Bigl[\bigl(A_{\ell,j}(X_v)-A_{\ell,j}(X_u)\bigr)\Delta_v^\varepsilon
      +A_{\ell,j}(X_u)\bigl(\Delta_v^\varepsilon-\Delta_u^\varepsilon\bigr)\Bigr]\\
   &+\bigl(DV_\ell(X_v)-DV_\ell(X_u)\bigr)(\mathcal R^\varepsilon)_v^{\prime j}
   +DV_\ell(X_u)\bigl((\mathcal R^\varepsilon)_v^{\prime j}-(\mathcal R^\varepsilon)_u^{\prime j}\bigr),
\end{aligned}
\]
and, since the fields are \(C_b^3\),
\[
  \left|(Y^{\varepsilon,\ell})_v^{\prime j}-(Y^{\varepsilon,\ell})_u^{\prime j}\right|
  \lesssim
  |X_{u,v}||\Delta_v^\varepsilon|+|\Delta_{u,v}^\varepsilon|+|X_{u,v}|M^\varepsilon
  +\left|(\mathcal R^\varepsilon)_v^{\prime j}-(\mathcal R^\varepsilon)_u^{\prime j}\right|.
\]
Finally,
\begin{equation}
\label{eq:Yprime-pvar}
\begin{aligned}
  \|(Y^{\varepsilon,\ell})^{\prime j}\|_{p\text{-var};[u,v]}
  &\lesssim
  \widehat\omega(a,b)^{\frac1p}\left[1+\widehat\omega(a,b)^{1-\frac1p}\right]
  \left(\|\Delta^\varepsilon\|_{p\text{-var};[a,v]}+M^\varepsilon+(\Lambda^\varepsilon)^{\frac1p}\right)
  \lesssim
  C\left[\|\Delta^\varepsilon\|_{p\text{-var};[a,v]}+M^\varepsilon+(\Lambda^\varepsilon)^{\frac1p}\right],
\end{aligned}
\end{equation}
up to replacing \(C\) by \(\left[1+\widehat\omega(a,b)^{1-\frac1p}\right]
\bigl(1+\widehat\omega(a,b)^{1/p}+\widehat\omega(a,b)^{2/p}\bigr)
\bigl(1+\widehat\omega(a,b)^{1/p}\bigr)(1+C_0)\).

\medskip\noindent\textbf{Step 1.3 (insertion into the rough integral).}
\emph{Objective: insert \eqref{eq:RY-bound}, \eqref{eq:Yprime-sup} and
\eqref{eq:Yprime-pvar} into \eqref{eq:integrale-rugueuse-brute} in order to bound the
second term of \eqref{eq:trois-termes}.}

The first two terms of \eqref{eq:integrale-rugueuse-brute} give
\[
  |Y_u^{\varepsilon,\ell}||\widehat Z_{u,v}^{\ell}|
  +\sum_{j=0}^{N}|(Y^{\varepsilon,\ell})_u^{\prime j}||\widehat{\ZZ}_{u,v}^{j,\ell}|
  \lesssim
  \|\Delta^\varepsilon\|_{p\text{-var};[a,v]}\widehat\omega(u,v)^{\frac1p}
  +\left(\|\Delta^\varepsilon\|_{p\text{-var};[a,v]}+M^\varepsilon\right)\widehat\omega(u,v)^{\frac2p},
\]
while, thanks to \eqref{eq:RY-bound} and \eqref{eq:Yprime-pvar},
\begin{align*}
  &\|Z\|_{p\text{-var};[u,v]}\,\bigl\|R^{Y^{\varepsilon,\ell}}\bigr\|_{\frac p2\text{-var};[u,v]}
  +\|\ZZ\|_{\frac p2\text{-var};[u,v]}\,\bigl\|(Y^{\varepsilon,\ell})'\bigr\|_{p\text{-var};[u,v]}\\
  &\qquad\lesssim
  C\,\widehat\omega(u,v)^{\frac2p}
  \Bigl(\bigl\|\Delta^{\varepsilon}\bigr\|_{p\text{-var};[a,v]}
        +M^{\varepsilon}+(\Lambda^{\varepsilon})^{\frac1p}\Bigr)
  +C\,\widehat\omega(u,v)^{\frac1p}\,
   \bigl\|R^{\Delta^{\varepsilon}}\bigr\|_{\frac p2\text{-var};[u,v]} .
\end{align*}
Collecting terms, and since \(C\geq1\),
\begin{equation}
\label{eq:terme-b}
\begin{aligned}
  \left|\int_u^v DV_\ell(X_r)\Delta_r^\varepsilon\,d\mathbf Z_r^\ell\right|
  \lesssim{}&
  C\widehat\omega(u,v)^{\frac2p}
   \left(\|\Delta^\varepsilon\|_{p\text{-var};[a,v]}+M^\varepsilon+(\Lambda^\varepsilon)^{\frac1p}\right)+C\widehat\omega(u,v)^{\frac1p}
   \left(\|R^{\Delta^\varepsilon}\|_{\frac p2\text{-var};[u,v]}
         +\|\Delta^\varepsilon\|_{p\text{-var};[a,v]}\right).
\end{aligned}
\end{equation}

\medskip\noindent\textbf{Conclusion of Step 1.}
Inserting \eqref{eq:terme-b}, \eqref{eq:terme-c} and the bound on the first term
into \eqref{eq:trois-termes}, we obtain
\[
  |\Delta_{u,v}^{\varepsilon}|
  \lesssim
  C'\widehat\omega(u,v)^{\frac1p}
  \left[(\Lambda^\varepsilon)^{\frac1p}+M^\varepsilon
        +\|R^{\Delta^\varepsilon}\|_{\frac p2\text{-var};[a,v]}
        +\|\Delta^\varepsilon\|_{p\text{-var};[a,v]}\right],
\]
with \(C':=C\left(\widehat\omega(a,b)^{1/p}+1\right)\). Raising to the power \(p\),
summing over a partition of \([u,v]\), and then using the sub-additivity
\eqref{eq:recollement}, we get
\begin{equation}
\label{eq:step1-conclusion}
  \|\Delta^\varepsilon\|_{p\text{-var};[a,v]}-\|\Delta^\varepsilon\|_{p\text{-var};[a,u]}
  \lesssim
  C'\widehat\omega(u,v)^{1/p}
  \left(\|\Delta^\varepsilon\|_{p\text{-var};[a,v]}
        +\|R^{\Delta^\varepsilon}\|_{\frac p2\text{-var};[a,v]}
        +(\Lambda^\varepsilon)^{1/p}+M^\varepsilon\right).
\end{equation}

\medskip\noindent\textbf{Step 2 (increments of
\(\|R^{\Delta^\varepsilon}\|_{\frac p2\text{-var};[a,\cdot]}\)).}
\emph{Objective: establish \eqref{eq:step2-conclusion}, the analogue of
\eqref{eq:step1-conclusion} for the second term, namely
\(\|R^{\Delta^\varepsilon}\|_{\frac p2\text{-var};[a,\cdot]}\), of the quantity to which
the rough Gronwall lemma will be applied in Step~3.}

The estimates of Step~1 directly give
\[
\begin{aligned}
  \sum_{\ell=0}^{m+n}
  \left|\int_u^v D\widehat V_\ell(X_r)\Delta_r^\varepsilon\,d\widehat{\mathbf Z}_r^\ell
        -D\widehat V_\ell(X_u)\Delta_u^\varepsilon\widehat Z_{u,v}^{\ell}\right|
  \lesssim{}&
  C\widehat\omega(u,v)^{2/p}
   \left[\|\Delta^\varepsilon\|_{p\text{-var};[a,v]}+M^\varepsilon+(\Lambda^\varepsilon)^{1/p}\right]
   +C\widehat\omega(u,v)^{1/p}\|R^{\Delta^\varepsilon}\|_{\frac p2\text{-var};[u,v]} .
\end{aligned}
\]
Since
\[
  R_{u,v}^{\Delta^\varepsilon}
  =\sum_{\ell=0}^{m+n}
   \left(\int_u^v D\widehat V_\ell(X_r)\Delta_r^\varepsilon\,d\widehat{\mathbf Z}_r^\ell
         -D\widehat V_\ell(X_u)\Delta_u^\varepsilon\widehat Z_{u,v}^{\ell}\right)
   +\widetilde{\mathcal R}_{u,v}^{\varepsilon},
\]
and \(\|\widetilde{\mathcal R}^\varepsilon\|_{\frac p2\text{-var};[u,v]}^{\frac p2}
\leq G^\varepsilon\widehat\omega(u,v)\) by \eqref{eq:hyp-source}, we obtain
\[
  |R_{u,v}^{\Delta^\varepsilon}|
  \lesssim
  C\widehat\omega(u,v)^{2/p}
   \left[\|\Delta^\varepsilon\|_{p\text{-var};[a,v]}+M^\varepsilon
         +(\Lambda^\varepsilon)^{1/p}+(G^\varepsilon)^{2/p}\right]
  +C\widehat\omega(u,v)^{1/p}\|R^{\Delta^\varepsilon}\|_{\frac p2\text{-var};[u,v]} .
\]
Raising to the power \(p/2\), summing over a partition of \([u,v]\) and applying the
Cauchy--Schwarz inequality as in Step~1.2, we get
\[
  \sum_{t_i\in[u,v]}\widehat\omega(t_i,t_{i+1})^{1/2}
    \|R^{\Delta^\varepsilon}\|_{\frac p2\text{-var};[t_i,t_{i+1}]}^{p/2}
  \lesssim
  \widehat\omega(u,v)^{1/2}\|R^{\Delta^\varepsilon}\|_{\frac p2\text{-var};[u,v]}^{p/2}.
\]
On the other hand, \eqref{eq:recollement-reste} gives
\[
  \|R^{\Delta^\varepsilon}\|_{\frac p2\text{-var};[a,v]}
  -\|R^{\Delta^\varepsilon}\|_{\frac p2\text{-var};[a,u]}
  \leq
  \|R^{\Delta^\varepsilon}\|_{\frac p2\text{-var};[u,v]}
  +\|(\Delta^\varepsilon)'\|_{p\text{-var};[a,u]}\|\widehat Z\|_{p\text{-var};[u,v]} ,
\]
and, starting from
\((\Delta^\varepsilon)_u^{\prime k}=(\mathcal R^\varepsilon)_u^{\prime k}
+\mathbf 1_{\{0\leq k\leq m+n\}}D\widehat V_k(X_u)\Delta_u^\varepsilon\), we obtain
\begin{align*}
  \bigl|(\Delta^{\varepsilon})'^{\,\ell}_{v}-(\Delta^{\varepsilon})'^{\,\ell}_{u}\bigr|
  \;\leq\;&
  \bigl|(\mathcal R^{\varepsilon})'^{\,\ell}_{v}-(\mathcal R^{\varepsilon})'^{\,\ell}_{u}\bigr|
  +\bigl|\bigl(D\widehat V_{\ell}(X_{v})-D\widehat V_{\ell}(X_{u})\bigr)\Delta^{\varepsilon}_{v}\bigr|
  +\bigl|D\widehat V_{\ell}(X_{u})\bigl(\Delta^{\varepsilon}_{v}-\Delta^{\varepsilon}_{u}\bigr)\bigr|\\[6pt]
  \;\lesssim\;&
  (\Lambda^{\varepsilon})^{\frac1p}\,\widehat\omega(u,v)^{\frac1p}
  +\bigl|X_{u,v}\bigr|\,\bigl\|\Delta^{\varepsilon}\bigr\|_{p\text{-var};[a,v]}
  +\bigl\|\Delta^{\varepsilon}\bigr\|_{p\text{-var};[u,v]}\\[6pt]
  \;\lesssim\;&
  (\Lambda^{\varepsilon})^{\frac1p}\,\widehat\omega(u,v)^{\frac1p}
  +\Bigl(1+\widehat\omega(a,b)^{1-\frac1p}\Bigr)\,\widehat\omega(u,v)^{\frac1p}\,
   \bigl\|\Delta^{\varepsilon}\bigr\|_{p\text{-var};[a,v]}
  \\
  &+C'\,\widehat\omega(u,v)^{\frac1p}
   \Bigl[(\Lambda^{\varepsilon})^{\frac1p}+M^{\varepsilon}
        +\bigl\|\Delta^{\varepsilon}\bigr\|_{p\text{-var};[a,v]}
        +\bigl\|R^{\Delta^{\varepsilon}}\bigr\|_{\frac p2\text{-var};[a,v]}\Bigr]\\[6pt]
  \;\lesssim\;&
  C'\,\widehat\omega(u,v)^{\frac1p}
  \Bigl[(\Lambda^{\varepsilon})^{\frac1p}+M^{\varepsilon}
       +\bigl\|\Delta^{\varepsilon}\bigr\|_{p\text{-var};[a,v]}
       +\bigl\|R^{\Delta^{\varepsilon}}\bigr\|_{\frac p2\text{-var};[a,v]}\Bigr],
\end{align*}
hence
\[
  \|(\Delta^\varepsilon)'\|_{p\text{-var};[a,u]}
  \lesssim
  C'\widehat\omega(a,b)^{1/p}
  \left[(\Lambda^\varepsilon)^{1/p}+\|\Delta^\varepsilon\|_{p\text{-var};[a,v]}
        +M^\varepsilon+\|R^{\Delta^{\varepsilon}}\|_{\frac p2\text{-var};[a,v]}\right].
\]
Combining the last two estimates, we arrive at
\begin{equation}
\label{eq:step2-conclusion}
\begin{aligned}
  \left\|R^{\Delta^\varepsilon}\right\|_{\frac p2\text{-var};[a,v]}
  -\left\|R^{\Delta^\varepsilon}\right\|_{\frac p2\text{-var};[a,u]}
  \lesssim{}&
  \widehat\omega(u,v)^{\frac1p}
  \left[C'\widehat\omega(a,b)^{\frac1p}
        +C\left(1+\widehat\omega(a,b)^{\frac1p}\right)\right]
  \\
  &\times
  \left[(\Lambda^\varepsilon)^{\frac1p}+M^\varepsilon+(G^\varepsilon)^{\frac2p}
        +\|\Delta^\varepsilon\|_{p\text{-var};[a,v]}
        +\left\|R^{\Delta^\varepsilon}\right\|_{\frac p2\text{-var};[a,v]}\right].
\end{aligned}
\end{equation}

\medskip\noindent\textbf{Step 3 (application of the rough Gronwall lemma
(Lemma~\ref{lem:gronwall-rugueux})).}
\emph{Objective: combine \eqref{eq:step1-conclusion} and \eqref{eq:step2-conclusion}
in order to conclude by Lemma~\ref{lem:gronwall-rugueux}.}

For \(t\in[a,b]\), set
\[
  G_t:=\left\|R^{\Delta^\varepsilon}\right\|_{\frac p2\text{-var};[a,t]}
       +\|\Delta^\varepsilon\|_{p\text{-var};[a,t]}
       +M^\varepsilon+(\Lambda^\varepsilon)^{\frac1p}+(G^\varepsilon)^{\frac2p}.
\]
The estimates \eqref{eq:step1-conclusion} and \eqref{eq:step2-conclusion} show that
there exists a constant \(C_2>0\), independent of \(\varepsilon\) and of
\(\widehat\omega\), such that
\[
  \delta G_{u,v}
  \leq
  C_2\left[C'\widehat\omega(a,b)^{\frac1p}
           +C\left(1+\widehat\omega(a,b)^{\frac1p}\right)\right]
  \Bigl(\sup_{a\leq r\leq v}G_r\Bigr)\,\widehat\omega(u,v)^{\frac1p} .
\]
We then apply Lemma~\ref{lem:gronwall-rugueux} with \(\omega_1=\widehat\omega\),
\(\omega_2=0\), \(\kappa=p\) and \(L=\widehat\omega(a,b)\), which gives
\eqref{eq:conclusion-gronwall}. We deduce the existence of constants \(K,r>0\),
independent of \(\varepsilon\) and of \(\widehat\omega\), such that
\(\widehat\omega(a,b)\leq r\) implies \eqref{eq:conclusion-locale}.
\end{proof}

\begin{corollary}[Roughx Gronwall lemma with non-zero initial condition]
\label{lem:gronwall-condition-initiale}
Let \(\overline{\mathbf Z}=(t,\mathbf Z)\) be a driving rough path on \([0,T]\), with
associated control \(\overline\omega\), and let \(s\in[0,T)\). Let \(X\) be the
solution of \(dX_t=b(X_t)\,dt+\sum_{\ell=1}^{m+n}V_\ell(X_t)\,d\mathbf Z_t^\ell\). Assume
that \(\Delta^\varepsilon\) satisfies the homogeneous linear equation
\begin{equation}
\label{eq:Delta-homogene}
  \Delta_v^\varepsilon-\Delta_u^\varepsilon
  =\int_u^v Db(X_r)\Delta_r^\varepsilon\,dr
   +\sum_{\ell=1}^{m+n}\int_u^v DV_\ell(X_r)\Delta_r^\varepsilon\,d\mathbf Z_r^\ell,
  \qquad s\leq u<v\leq T,
\end{equation}
where \(\Delta_s^\varepsilon\) is not necessarily zero. Then, for every \(\alpha>0\),
there exists a constant \(C>0\), independent of \(\varepsilon\), such that
\begin{equation}
\label{eq:cor-gronwall-conclusion}
  \|\Delta^\varepsilon\|_{p\text{-var};[s,T]}
  +\|(\Delta^\varepsilon)'\|_{p\text{-var};[s,T]}
  +\|R^{\Delta^\varepsilon}\|_{\frac p2\text{-var};[s,T]}
  \lesssim
  |\Delta^\varepsilon_s|\exp\!\left(CN_\alpha\bigl(\overline{\mathbf Z};[s,T]\bigr)\right),
\end{equation}
where \(N_\alpha(\overline{\mathbf Z};[s,T]):=N_{\alpha,[s,T]}(\overline\omega)\) is the
number of greedy jumps of \(\overline\omega\) at resolution \(\alpha\) on \([s,T]\)
(Definition~\ref{def:controle-partition-gloutonne}).
\end{corollary}
\begin{proof}
\begin{remark*}
In this proof, the constant \(C\) has to be changed at each step. However, we keep the
same symbol in order to lighten the notation, and we recall that it will be used only
for constants which depend only on the upper bounds of the fields and of their
derivatives up to order~3, and on \(n\), \(m\) and \(p\). This repeated modification
affects neither the result nor the proof.
\end{remark*}
The local estimates are obtained by applying Lemma~\ref{lem:grownallth} on
subintervals \([a,b]\subseteq[s,T]\), in the notation of that lemma, with no
additional component (\(N=m+n\), so that \(\widehat{\mathbf Z}=\overline{\mathbf Z}\)
and \(\widehat\omega=\overline\omega\)); they are then glued together along a greedy
partition of \([s,T]\).

\medskip\noindent\textbf{Step 1 (reduction to a zero initial condition).}
Let \([a,b]\subseteq[s,T]\) and let \(u<v\) in \([a,b]\). Set
\(Y_t^\varepsilon:=\Delta_t^\varepsilon-\Delta_a^\varepsilon\), so that
\(Y_a^\varepsilon=0\); note that
\(\|Y^\varepsilon\|_{p\text{-var};[u,v]}=\|\Delta^\varepsilon\|_{p\text{-var};[u,v]}\)
and \(\|R^{Y^\varepsilon}\|_{\frac p2\text{-var};[u,v]}
=\|R^{\Delta^\varepsilon}\|_{\frac p2\text{-var};[u,v]}\). Equation
\eqref{eq:Delta-homogene} can be rewritten as
\begin{equation}
\label{eq:Y-avec-source}
  Y_{u,v}^\varepsilon
  =\int_u^v Db(X_r)Y_r^\varepsilon\,dr
   +\sum_{\ell=1}^{m+n}\int_u^v DV_\ell(X_r)Y_r^\varepsilon\,d\mathbf Z_r^\ell
   +\mathcal R_{u,v}^\varepsilon,
\end{equation}
with the source term
\[
  \mathcal R_{u,v}^\varepsilon
  :=\int_u^v Db(X_r)\Delta_a^\varepsilon\,dr
    +\sum_{\ell=1}^{m+n}\int_u^v DV_\ell(X_r)\Delta_a^\varepsilon\,d\mathbf Z_r^\ell .
\]

\medskip\noindent\textbf{Step 2 (verification of the assumptions of
Lemma~\ref{lem:grownallth}).}
For the augmented driver \(\overline Z=(t,Z)\), we define the Gubinelli derivative of
\(\mathcal R^\varepsilon\) by
\((\mathcal R^\varepsilon)'^{\,0}_u:=Db(X_u)\Delta_a^\varepsilon\) and
\((\mathcal R^\varepsilon)'^{\,\ell}_u:=DV_\ell(X_u)\Delta_a^\varepsilon\),
\(\ell\in\{1,\dots,m+n\}\).

\emph{Choice of \(M^\varepsilon\).} Since \(Db\) and the \(DV_\ell\) are bounded,
\(\|(\mathcal R^\varepsilon)'\|_\infty\leq C|\Delta_a^\varepsilon|\); we therefore take
\(M^\varepsilon=C|\Delta_a^\varepsilon|\). Moreover, for \(u<v\),
\(\bigl|(\mathcal R^\varepsilon)'^{\,\ell}_v-(\mathcal R^\varepsilon)'^{\,\ell}_u\bigr|
\leq\|D^2V_\ell\|_\infty|\Delta_a^\varepsilon||X_{u,v}|\), and
Lemma~\ref{lem:estimation-solution-reste} gives
\(|X_{u,v}|\leq\bigl(1+\overline\omega(a,b)^{1-\frac1p}\bigr)\overline\omega(u,v)^{1/p}\),
hence
\begin{equation}
\label{eq:cor-Rprime-pvar}
  \|(\mathcal R^\varepsilon)'\|_{p\text{-var};[u,v]}
  \leq
  C\left(1+\overline\omega(a,b)^{1-\frac1p}\right)|\Delta_a^\varepsilon|\,
  \widehat\omega(u,v)^{1/p}.
\end{equation}

\emph{Choice of \(\Lambda^\varepsilon\).} We have
\(\mathcal R_{u,v}^{\varepsilon}
=\bigl(\int_u^v Db(X_r)\,dr+\sum_\ell\int_u^v DV_\ell(X_r)\,d\mathbf Z_r^\ell\bigr)
\Delta_a^{\varepsilon}\), with
\(\bigl|\int_u^v Db(X_r)\,dr\bigr|\lesssim\overline\omega(u,v)^{1/p}\) and
\[
  \left|\int_u^v DV_{\ell}(X_r)\,d\mathbf Z_r^{\ell}\right|
  \lesssim\|Z\|_{p\text{-var};[u,v]}\vee\|Z\|_{p\text{-var};[u,v]}^{p}
  \lesssim\left(1+\overline\omega(a,b)^{1-\frac1p}\right)\overline\omega(u,v)^{1/p}.
\]
It follows, together with \eqref{eq:cor-Rprime-pvar}, that
\[
  \|(\mathcal R^\varepsilon)'\|_{p\text{-var};[u,v]}^p
  +\|\mathcal R^\varepsilon\|_{p\text{-var};[u,v]}^p
  \leq
  C\left(1+\overline\omega(a,b)^{1-\frac1p}\right)|\Delta_a^\varepsilon|^p\,
  \widehat\omega(u,v),
\]
and we may take
\(\Lambda^\varepsilon=C\bigl(1+\overline\omega(a,b)^{1-\frac1p}\bigr)
|\Delta_a^\varepsilon|^p\).

\emph{Choice of \(G^\varepsilon\).} The controlled remainder of
\(\mathcal R^\varepsilon\) is
\[
  \widetilde{\mathcal R}_{u,v}^{\varepsilon}
  :=\left[\int_u^v Db(X_r)\,dr-Db(X_u)(v-u)
          +\sum_{\ell=1}^{m+n}\left(\int_u^v DV_\ell(X_r)\,d\mathbf Z_r^\ell
                                    -DV_\ell(X_u)Z_{u,v}^\ell\right)\right]\Delta_a^\varepsilon .
\]
For the rough terms, we note that \(DV_\ell(X_\cdot)\Delta_a^\varepsilon\) is
controlled by \(\overline Z\), with derivative
\(D^2V_\ell(X_u)\bigl[\widehat V_j(X_u),\Delta_a^\varepsilon\bigr]\) and remainder
\[
  R_{u,v}^{DV_\ell}
  =D^2V_\ell(X_u)\bigl[R_{u,v}^{X},\Delta_a^\varepsilon\bigr]
   +\int_0^1(1-\lambda)D^3V_\ell(X_u+\lambda X_{u,v})
     \bigl[X_{u,v},X_{u,v},\Delta_a^\varepsilon\bigr]d\lambda ,
\]
which satisfies, setting \(\Omega:=\overline\omega(a,b)\) and
\(A_\Omega:=1+\Omega^{1-\frac1p}\), by Lemma~\ref{lem:estimation-solution-reste},
\[
  \left|R_{u,v}^{DV_\ell}\right|
  \lesssim\bigl(|R_{u,v}^{X}|+|X_{u,v}|^2\bigr)|\Delta_a^\varepsilon|
  \lesssim\left[\bigl(1+\Omega^{\frac1p}\bigr) \exp\bigl(C\overline\omega(a,b)\bigr)A_\Omega^2
                +\bigl(1+\Omega^{1-\frac1p}\bigr)^2\right]
          \overline\omega(u,v)^{\frac2p}|\Delta_a^\varepsilon| .
\]
Proposition~\ref{prop:itegra} then gives
\[
\begin{aligned}
  &\sum_{\ell=1}^{m+n}
  \left|\int_a^b DV_\ell(X_r)\Delta_a^\varepsilon\,d\mathbf Z_r^\ell
        -DV_\ell(X_a)\Delta_a^\varepsilon Z_{a,b}^\ell\right|\\
  &\qquad\lesssim
  \left[1+\Omega^{1-\frac1p}
        +\left(\bigl(1+\Omega^{\frac1p}\bigr)A_\Omega^2
               +\bigl(1+\Omega^{1-\frac1p}\bigr)^2\right)\Omega^{\frac1p}
         \exp\bigl(C\overline\omega(a,b)\bigr)\right]
  |\Delta_a^\varepsilon|\,\overline\omega(a,b)^{\frac2p},
\end{aligned}
\]
and we may therefore take
\[
  G^\varepsilon
  =C^{p/2}\left[1+\Omega^{1-\frac1p}
        +\left(\bigl(1+\Omega^{\frac1p}\bigr)A_\Omega^2
               +\bigl(1+\Omega^{1-\frac1p}\bigr)^2\right)\Omega^{\frac1p}
         \exp\bigl(C\overline\omega(a,b)\bigr)\right]^{p/2}
  |\Delta_a^\varepsilon|^{p/2}.
\]

\medskip\noindent\textbf{Step 3 (local estimate).}
Equation \eqref{eq:Y-avec-source} now has a zero initial condition and its source
term satisfies all the assumptions of Lemma~\ref{lem:grownallth}. For all \(a,b\)
such that \(\overline\omega(a,b)\leq r\), with \(r\) independent of \(\varepsilon\) and
of \(\overline Z\), we therefore obtain
\[
  \|\Delta^\varepsilon\|_{p\text{-var};[a,b]}
  +\|R^{\Delta^\varepsilon}\|_{\frac p2\text{-var};[a,b]}
  \leq
  C\left[M^\varepsilon+(\Lambda^\varepsilon)^{1/p}+(G^\varepsilon)^{2/p}\right]
  \lesssim
  C\left|\Delta_a^\varepsilon\right|,
\]
the last bound following from the expressions of \(M^\varepsilon\),
\(\Lambda^\varepsilon\) and \(G^\varepsilon\) obtained in Step~2.

\medskip\noindent\textbf{Step 4 (gluing on \([s,T]\) via the greedy partition).}
Assume first that \(\alpha\leq r\). Set
\(N:=N_{\alpha}\bigl(\overline{\mathbf Z};[s,T]\bigr)\) and consider the greedy
partition
\begin{equation}
\label{eq:partition-gloutonne}
  s=z_{0}<z_{1}<\cdots<z_{N+1}=T,
  \qquad
  \overline\omega(z_i,z_{i+1})\leq \alpha,\quad i=0,\dots,N .
\end{equation}
By Step~3, for each \(i\),
\begin{equation}
\label{eq:estimations-locales}
  \|\Delta^\varepsilon\|_{p\text{-var};[z_i,z_{i+1}]}\leq C|\Delta^\varepsilon_{z_i}|,
  \qquad
  \|R^{\Delta^\varepsilon}\|_{\frac p2\text{-var};[z_i,z_{i+1}]}\leq C|\Delta^\varepsilon_{z_i}| .
\end{equation}

\emph{Control of \(\Delta^\varepsilon\) at the nodes.} We have
\(|\Delta^\varepsilon_{z_{i+1}}|\leq\|\Delta^\varepsilon\|_{p\text{-var};[z_i,z_{i+1}]}
+|\Delta^\varepsilon_{z_i}|\leq(C+1)|\Delta^\varepsilon_{z_i}|\), hence, by induction,
\begin{equation}
\label{eq:controle-delta-noeuds}
  |\Delta^\varepsilon_{z_i}|\leq(C+1)^i|\Delta^\varepsilon_s|
  \leq|\Delta^\varepsilon_s|\exp\!\left(CN_{\alpha}\bigl(\overline{\mathbf Z};[s,T]\bigr)\right),
\end{equation}
and therefore, with \eqref{eq:estimations-locales},
\begin{equation}
\label{eq:controle-global-delta}
  \|\Delta^\varepsilon\|_{p\text{-var};[s,T]}
  \leq\sum_{i=0}^{N}\|\Delta^\varepsilon\|_{p\text{-var};[z_i,z_{i+1}]}
  \lesssim|\Delta^\varepsilon_s|\exp\!\left(CN_{\alpha}\bigl(\overline{\mathbf Z};[s,T]\bigr)\right).
\end{equation}

\emph{Control of the Gubinelli derivative.} For \(j\in\{0,\dots,m+n\}\), recall that
\((\Delta^\varepsilon)'^{\,j}_u=D\widehat V_j(X_u)\Delta^\varepsilon_u\); hence, for
\(u<v\) in \([z_i,z_{i+1}]\),
\[
  \left|(\Delta^\varepsilon)'^{\,j}_v-(\Delta^\varepsilon)'^{\,j}_u\right|
  \lesssim|X_v-X_u|\,|\Delta^\varepsilon_v|+|\Delta^\varepsilon_v-\Delta^\varepsilon_u| .
\]
With \(|X_v-X_u|\lesssim\overline\omega(u,v)^{\frac1p}\) (a consequence of
\eqref{eq:partition-gloutonne}), \eqref{eq:estimations-locales} and
\eqref{eq:controle-delta-noeuds}, we obtain
\[
  \|(\Delta^\varepsilon)'^{\,j}\|_{p\text{-var};[z_i,z_{i+1}]}
  \lesssim|\Delta^\varepsilon_s|\exp\bigl(CN_{\alpha}(\overline{\mathbf Z};[s,T])\bigr),
\]
and then, summing over the intervals of the partition,
\begin{equation}
\label{eq:derivee-globale}
  \|(\Delta^\varepsilon)'\|_{p\text{-var};[s,T]}
  \lesssim|\Delta^\varepsilon_s|\exp\!\left(CN_{\alpha}\bigl(\overline{\mathbf Z};[s,T]\bigr)\right).
\end{equation}

\emph{Global control of the remainder.} With \(N=N_{\alpha}(\overline{\mathbf Z};[s,T])\)
as above, set
\(u_i:=\|R^{\Delta^\varepsilon}\|_{\frac p2\text{-var};[s,z_i]}\), so that
\(u_0=0\) and \(u_{N+1}=\|R^{\Delta^\varepsilon}\|_{\frac p2\text{-var};[s,T]}\).

\smallskip
\noindent\emph{One induction step.} Lemma~\ref{lem:chen} applied to
\((s,z_i,z_{i+1})\) gives
\[
  u_{i+1}
  \leq
  u_i
  +\bigl\|R^{\Delta^\varepsilon}\bigr\|_{\frac p2\text{-var};[z_i,z_{i+1}]}
  +\bigl\|(\Delta^\varepsilon)'\bigr\|_{p\text{-var};[s,z_i]}
   \bigl\|\overline{\mathbf Z}\bigr\|_{p\text{-var};[z_i,z_{i+1}]} .
\]
The last two terms are bounded separately:
\[
  \bigl\|R^{\Delta^\varepsilon}\bigr\|_{\frac p2\text{-var};[z_i,z_{i+1}]}\leq
  C\,\bigl|\Delta^\varepsilon_{z_i}\bigr|
  \leq
  C\,\bigl|\Delta^\varepsilon_{s}\bigr|\exp\bigl(CN\bigr),
\]
\[
  \bigl\|(\Delta^\varepsilon)'\bigr\|_{p\text{-var};[s,z_i]}
  \bigl\|\overline{\mathbf Z}\bigr\|_{p\text{-var};[z_i,z_{i+1}]}
  \leq
  \alpha^{1/p}\,\bigl\|(\Delta^\varepsilon)'\bigr\|_{p\text{-var};[s,T]}
  \leq
  C\,\bigl|\Delta^\varepsilon_{s}\bigr|\exp\bigl(CN\bigr).
\]
Hence, for every \(i=0,\dots,N\),
\[
  u_{i+1}\leq u_i+C\,\bigl|\Delta^\varepsilon_{s}\bigr|\exp\bigl(CN\bigr).
\]

\smallskip
\noindent\emph{Summation.} The \(N+1\) steps give
\[
  \bigl\|R^{\Delta^\varepsilon}\bigr\|_{\frac p2\text{-var};[s,T]}
  =u_{N+1}
  \leq
  C\,(N+1)\,\bigl|\Delta^\varepsilon_{s}\bigr|\exp\bigl(CN\bigr),
\]
and since \(N+1\leq e^{N+1}\), we conclude
\begin{equation*}
  \bigl\|R^{\Delta^\varepsilon}\bigr\|_{\frac p2\text{-var};[s,T]}
  \leq
  C\,\bigl|\Delta^\varepsilon_{s}\bigr|
  \exp\bigl(C\,N_{\alpha}(\overline{\mathbf Z};[s,T])\bigr).
\end{equation*}
Together with \eqref{eq:controle-global-delta} and \eqref{eq:derivee-globale}, this
proves \eqref{eq:cor-gronwall-conclusion} when \(\alpha\leq r\).

Finally, if \(\alpha>r\), we apply the result obtained for the resolution \(r\) and
change the resolution: by Lemma~\ref{lem:N-change-resolution} (with
\(r\leq\alpha\)),
\(N_{r,[s,T]}(\overline\omega)\leq\frac{\alpha}{r}\bigl(2N_{\alpha,[s,T]}(\overline\omega)+1\bigr)\),
hence
\(\exp\bigl(CN_r(\overline{\mathbf Z};[s,T])\bigr)
\leq e^{C\alpha/r}\exp\bigl(\tfrac{2C\alpha}{r}N_\alpha(\overline{\mathbf Z};[s,T])\bigr)\),
which is \eqref{eq:cor-gronwall-conclusion} with a constant depending on \(\alpha\).
\end{proof}


\subsection{Translation in a Cameron--Martin direction}
\label{subsec:translation}

In this subsection we compare \(X=X^{s,x,\mathbf w}\) with
\(X^{\varepsilon}=X^{s,x,T_{\varepsilon h}\mathbf w}\), uniformly in
\(\varepsilon\in[-1,1]\). Lemma~\ref{lem:cameron-martin} gives
\(\|X-X^{\varepsilon}\|_{\infty;[s,T]}\lesssim|\varepsilon|\exp\bigl(C\,N_{1,[s,T]}(\tomega)\bigr)\),
and Lemma~\ref{lem:estimation-variation} provides the corresponding \(p\)-variation
bounds for the solutions and their remainders. The key point is a control \(\tomega\)
which dominates both drivers uniformly in \(\varepsilon\), and whose number of greedy
jumps is integrable (Section~\ref{sec:integra}). These estimates are used in
Subsection~\ref{subsec:derivation}.

\begin{remark}[Translation of a rough path]
\label{rem:translation}
Let \(\mathbf w=(w,\mathbb W)\in\mathcal C_g^{p\text{-var}}([0,T];\R^n)\) and
\(h\in C^{1\text{-var}}([0,T];\R^n)\). Since \(h\) has finite \(1\)-variation and
\(\frac1p+1>1\), the integrals below are well defined as Young integrals, and we define the
\emph{translated rough path} \(T_h\mathbf w\) by
\[
  (T_h\mathbf w)_{u,v}
  :=\Bigl(w_{u,v}+h_{u,v},\
  \mathbb W_{u,v}+\int_u^v h_{u,r}\otimes dw_r+\int_u^v w_{u,r}\otimes dh_r
  +\int_u^v h_{u,r}\otimes dh_r\Bigr),
  \qquad 0\leq u\leq v\leq T.
\]
It is again a geometric \(p\)-rough path. For \(\varepsilon\in[-1,1]\) we write
\(\mathbf w^{\varepsilon}=(w^{\varepsilon},\mathbb W^{\varepsilon}):=T_{\varepsilon h}\mathbf w\),
so that \(w^{\varepsilon}=w+\varepsilon h\). 
\end{remark}

Let \(h\in C^{1\text{-var}}([0,T];\R^n)\), \(\varepsilon\in[-1,1]\), and let
\(\mathbf w^{\varepsilon}:=T_{\varepsilon h}\mathbf w\) be as in
Remark~\ref{rem:translation}. By \cite{DiehlOberhauserRiedel2015} (see also
\cite{FrizHairer2020}), the mixed equations
\[
  X_t=x+\int_s^t b(X_r)\,dr+\sum_{i=1}^{m}\int_s^t\sigma_i(X_r)\,dB_r^i
      +\sum_{j=1}^{n}\int_s^t\beta_j(X_r)\,d\mathbf w_r^j,
\]
\[
  X_t^\varepsilon=x+\int_s^t b(X_r^\varepsilon)\,dr
      +\sum_{i=1}^{m}\int_s^t\sigma_i(X_r^\varepsilon)\,dB_r^i
      +\sum_{j=1}^{n}\int_s^t\beta_j(X_r^\varepsilon)\,d\mathbf w_r^{\varepsilon,j}
\]
have unique solutions. Let
\[
  \overline Z_t:=(t,B_t)\in\R^{1+m}
\]
be the time-augmented Brownian motion, lifted with the Stratonovich lift of \(B\). Since \(X\) is the solution of an RDE
driven by the joint lift of \((\overline Z,w)\) (and \(X^{\varepsilon}\) of
\((\overline Z,w^{\varepsilon})\)), we need joint rough paths; we consider
\[
  \mathbf Z^0=(Z^0,\ZZ^0),\quad Z^0:=(\overline Z,w),
  \qquad
  \mathbf Z^\varepsilon=(Z^\varepsilon,\ZZ^\varepsilon),\quad Z^\varepsilon:=(\overline Z,w^\varepsilon).
\]
Then \(X\) is controlled by \(\mathbf Z^0\) and \(X^\varepsilon\) by
\(\mathbf Z^\varepsilon\), with Gubinelli derivatives
\[
  (X')^0=b(X),\quad (X')^i=\sigma_i(X)\ (1\leq i\leq m),\quad
  (X')^{m+j}=\beta_j(X)\ (1\leq j\leq n),
\]
and similarly for \(X^\varepsilon\).

\medskip
\noindent\textbf{Comparison of the drivers.}
At the first level, \(Z_{u,v}^\varepsilon-Z_{u,v}^0=\varepsilon(0,h_{u,v})\), hence
\begin{equation}
\label{eq:first-level}
  \|Z^\varepsilon-Z^0\|_{p\text{-var};[u,v]}\leq|\varepsilon|\,\|h\|_{1\text{-var};[u,v]}.
\end{equation}
At the second level, we write the joint lift in block form:
\[
  \ZZ_{u,v}^0=
  \begin{pmatrix}
    \overline{\ZZ}_{u,v} & \displaystyle\int_u^v\overline Z_{u,r}\otimes dw_r\\[1.1ex]
    \displaystyle\int_u^v w_{u,r}\otimes d\overline Z_r & \bbW_{u,v}^0
  \end{pmatrix},
  \qquad
  \ZZ_{u,v}^\varepsilon=
  \begin{pmatrix}
    \overline{\ZZ}_{u,v} & \displaystyle\int_u^v\overline Z_{u,r}\otimes d(w_r+\varepsilon h_r)\\[1.1ex]
    \displaystyle\int_u^v (w_{u,r}+\varepsilon h_{u,r})\otimes d\overline Z_r & \bbW_{u,v}^\varepsilon
  \end{pmatrix}.
\]
The definition of the translation (Remark~\ref{rem:translation}) gives
\[
  \bbW_{u,v}^\varepsilon-\bbW_{u,v}^0
  =\varepsilon\int_u^v h_{u,r}\otimes dw_r
   +\varepsilon\int_u^v w_{u,r}\otimes dh_r
   +\varepsilon^2\int_u^v h_{u,r}\otimes dh_r .
\]
Since \(h\) has finite variation, the cross integrals are Young integrals; Young's
inequality and \(|\varepsilon|\leq1\) then imply
\begin{equation}
\label{eq:second-level}
  \|\ZZ^\varepsilon-\ZZ^0\|_{\frac p2\text{-var};[u,v]}
  \lesssim
  |\varepsilon|\Bigl(\|h\|_{1\text{-var};[u,v]}\|\overline Z\|_{p\text{-var};[u,v]}
                     +\|h\|_{1\text{-var};[u,v]}^2\Bigr).
\end{equation}

\paragraph{The control \(\widetilde\omega\).}
We now introduce a single control \(\tomega\) which dominates the controls of
\(\mathbf Z^0\) and of \(\mathbf Z^{\varepsilon}\) for all \(|\varepsilon|\leq1\). Let
\[
  \omega_{\mathbf B}(u,v):=\|B\|_{p\text{-var};[u,v]}^{p}
    +\|\mathbb B\|_{\frac p2\text{-var};[u,v]}^{p/2},
  \qquad
  \omega_{\mathbf w}(u,v):=\|w\|_{p\text{-var};[u,v]}^{p}
    +\|\mathbb W\|_{\frac p2\text{-var};[u,v]}^{p/2},
\]
and set
\begin{equation}
\label{eq:68}
\begin{aligned}
  \widetilde\omega(u,v):={}&\omega_{\mathbf B}(u,v)+\omega_{\mathbf w}(u,v)+|v-u|
   +\bigl\|\ZZ^{w,B}\bigr\|^{\frac p2}_{\frac p2\text{-var};[u,v]}
   +\bigl\|\ZZ^{B,w}\bigr\|^{\frac p2}_{\frac p2\text{-var};[u,v]}\\
  &+\bigl\|\ZZ^{1}\bigr\|^{\frac p2}_{\frac p2\text{-var};[u,v]}
   +\bigl\|\ZZ^{2}\bigr\|^{\frac p2}_{\frac p2\text{-var};[u,v]}
   +\bigl\|\ZZ^{3}\bigr\|^{\frac p2}_{\frac p2\text{-var};[u,v]}
   +\bigl\|\ZZ^{4}\bigr\|^{\frac p2}_{\frac p2\text{-var};[u,v]},
\end{aligned}
\end{equation}
with
\[
  \ZZ^{w,B}_{u,v}=\int_{u}^{v}w_{u,r}\otimes\mathrm dB_{r},
  \qquad
  \ZZ^{B,w}_{u,v}=B_{u,v}\otimes w_{u,v}-\bigl(\ZZ^{w,B}_{u,v}\bigr)^{\top},
\]
\begin{align*}
  \ZZ^{1}_{u,v}&=\int_{u}^{v}B_{u,r}\otimes\mathrm dr,
  &
  \ZZ^{2}_{u,v}&
   =(v-u)\,B_{u,v}-\bigl(\ZZ^{1}_{u,v}\bigr)^{\top},\\[6pt]
  \ZZ^{3}_{u,v}&=\int_{u}^{v}w_{u,r}\otimes\mathrm dr,
  &
  \ZZ^{4}_{u,v}&
   =(v-u)\,w_{u,v}-\bigl(\ZZ^{3}_{u,v}\bigr)^{\top}.
\end{align*}
We first observe that
\[
  \bigl\|Z^{0}\bigr\|_{p\text{-var};[u,v]}\lesssim\widetilde\omega(u,v)^{1/p}
  \qquad\text{and}\qquad
  \bigl\|\mathbb Z^{0}\bigr\|_{\frac p2\text{-var};[u,v]}\lesssim\widetilde\omega(u,v)^{2/p}.
\]
Next, by \eqref{eq:first-level} and \eqref{eq:second-level}, we have
\[
  \bigl\|Z^{\varepsilon}-Z^{0}\bigr\|_{p\text{-var};[u,v]}
  \leq|\varepsilon|\,\|h\|_{1\text{-var};[u,v]}
  \lesssim|\varepsilon|\,\|h\|_{1\text{-var};[u,v]}^{1/p}
  \lesssim|\varepsilon|\,\widetilde\omega(u,v)^{1/p},
\]
\[
  \bigl\|\mathbb Z^{\varepsilon}-\mathbb Z^{0}\bigr\|_{\frac p2\text{-var};[u,v]}
  \lesssim|\varepsilon|\Bigl(\|h\|_{1\text{-var};[u,v]}\bigl\|Z^{0}\bigr\|_{p\text{-var};[u,v]}
                           +\|h\|_{1\text{-var};[u,v]}^{2}\Bigr)
  \lesssim|\varepsilon|\,\widetilde\omega(u,v)^{2/p},
\]
hence, putting these together,
\[
\begin{aligned}
  \bigl\|Z^{0}-Z^{\varepsilon}\bigr\|_{p\text{-var};[u,v]}
  +\bigl\|\mathbb Z^{0}-\mathbb Z^{\varepsilon}\bigr\|_{\frac p2\text{-var};[u,v]}
  &\lesssim|\varepsilon|\Bigl[\|h\|_{1\text{-var};[u,v]}
        +\|h\|_{1\text{-var};[u,v]}^{2}
        +\|h\|_{1\text{-var};[u,v]}\|Z\|_{p\text{-var};[u,v]}\Bigr]\\
  &\lesssim|\varepsilon|\,\widetilde\omega(u,v)^{2/p}.
\end{aligned}
\]
Finally, by the triangle inequality,
\[
  \bigl\|Z^{\varepsilon}\bigr\|_{p\text{-var};[u,v]}
  \leq\bigl\|Z^{\varepsilon}-Z^{0}\bigr\|_{p\text{-var};[u,v]}
     +\bigl\|Z^{0}\bigr\|_{p\text{-var};[u,v]}
  \lesssim\widetilde\omega(u,v)^{1/p},
\]
\[
  \bigl\|\mathbb Z^{\varepsilon}\bigr\|_{\frac p2\text{-var};[u,v]}
  \leq\bigl\|\mathbb Z^{\varepsilon}-\mathbb Z^{0}\bigr\|_{\frac p2\text{-var};[u,v]}
     +\bigl\|\mathbb Z^{0}\bigr\|_{\frac p2\text{-var};[u,v]}
  \lesssim\widetilde\omega(u,v)^{2/p}.
\]

\begin{lemma}[Uniform estimate under a Cameron--Martin translation]
\label{lem:cameron-martin}
Under the above assumptions, there exists a constant \(C\geq1\), depending only on
\(p\) and on the vector fields, and independent of \(\varepsilon\in[-1,1]\), such that
\begin{equation}
\label{eq:estimation-cameron-martin}
  \bigl\|X-X^{\varepsilon}\bigr\|_{\infty;[s,T]}
  \leq
  C\,|\varepsilon|\,\exp\Bigl(C\,N_{1,[s,T]}\bigl(\tomega\bigr)\Bigr).
\end{equation}
\end{lemma}

\begin{proof}
Throughout the proof, \(C\) denotes a constant of the stated type, which may change
from line to line.

\medskip
\noindent\textbf{Step 1 (Domination of the controls).}
The above estimates provide a constant \(C''\geq1\), uniform in
\(\varepsilon\in[-1,1]\), such that
\begin{equation}
\label{eq:cm-controles-domines}
  \omega_{\mathbf Z^{0}}(u,v)\leq C''\,\tomega(u,v),
  \qquad
  \omega_{\mathbf Z^{\varepsilon}}(u,v)\leq C''\,\tomega(u,v),
  \qquad [u,v]\subseteq[s,T].
\end{equation}
Since Theorem~\ref{thm:lipschitz-locale} holds for \emph{every} resolution
\(\alpha>0\), we apply it with the resolution
\begin{equation}
\label{eq:cm-choix-alpha}
  \alpha:=C''.
\end{equation}

\medskip
\noindent\textbf{Step 2 (Application of Theorem~\ref{thm:lipschitz-locale}).}
Both equations are driven by the same vector fields, so that the term
\(|V^{1}-V^{2}|_{\mathrm{Lip}^{\gamma-1}}\) vanishes; moreover
\(X_s=X_s^{\varepsilon}=x\). With the choice \eqref{eq:cm-choix-alpha},
Theorem~\ref{thm:lipschitz-locale} reduces to
\begin{equation}
\label{eq:cm-etape2}
  \bigl\|X-X^{\varepsilon}\bigr\|_{\infty;[s,T]}
  \leq
  C\,\rho_{p\text{-var};[s,T]}\bigl(\mathbf Z^{0},\mathbf Z^{\varepsilon}\bigr)
  \exp\Bigl(C\bigl(N_{C'',[s,T]}(\mathbf Z^{0})
                  +N_{C'',[s,T]}(\mathbf Z^{\varepsilon})\bigr)\Bigr).
\end{equation}

\medskip
\noindent\textbf{Step 3 (From the resolution \(C''\) to the resolution \(1\)).}
By \eqref{eq:cm-controles-domines}, the hypothesis of Lemma~\ref{lem:w1vsw2} holds with
\(\omega_1:=\omega_{\mathbf Z^{0}}\) (resp.\ \(\omega_1:=\omega_{\mathbf Z^{\varepsilon}}\)),
\(\omega_2:=\tomega\) and the constant \(C''\). Lemma~\ref{lem:w1vsw2}, applied with the
resolution \(1\) for \(\tomega\), hence with the resolution \(C''\cdot1=\alpha\) of
Step~1 for \(\omega_{\mathbf Z^{0}}\) and \(\omega_{\mathbf Z^{\varepsilon}}\), gives
\begin{equation*}
  N_{C'',[s,T]}\bigl(\mathbf Z^{0}\bigr)\leq N_{1,[s,T]}\bigl(\tomega\bigr),
  \qquad
  N_{C'',[s,T]}\bigl(\mathbf Z^{\varepsilon}\bigr)\leq N_{1,[s,T]}\bigl(\tomega\bigr),
\end{equation*}
hence
\begin{equation}
\label{eq:cm-exponentielle}
  \exp\Bigl(C\bigl(N_{C'',[s,T]}(\mathbf Z^{0})
                  +N_{C'',[s,T]}(\mathbf Z^{\varepsilon})\bigr)\Bigr)
  \leq
  \exp\Bigl(C\,N_{1,[s,T]}\bigl(\tomega\bigr)\Bigr).
\end{equation}

\medskip
\noindent\textbf{Step 4 (The prefactor).}
By definition of the distance between rough paths and by the above estimates of the
differences,
\begin{equation}
\label{eq:cm-prefacteur}
  \rho_{p\text{-var};[s,T]}\bigl(\mathbf Z^{0},\mathbf Z^{\varepsilon}\bigr)
  =\bigl\|Z^{0}-Z^{\varepsilon}\bigr\|_{p\text{-var};[s,T]}
   +\bigl\|\ZZ^{0}-\ZZ^{\varepsilon}\bigr\|_{\frac p2\text{-var};[s,T]}
  \leq
  C\,|\varepsilon|\,\tomega(s,T)^{2/p}.
\end{equation}
Lemma~\ref{lem:omega-vs-Nalpha} with the resolution \(1\) gives
\(\tomega(s,T)\leq2\bigl(N_{1,[s,T]}(\tomega)+1\bigr)^{p}\), hence
\begin{equation}
\label{eq:cm-polynome}
  \tomega(s,T)^{2/p}
  \leq
  C\Bigl(N_{1,[s,T]}(\tomega)+1\Bigr)^{2}
  \leq
  C\exp\Bigl(C\,N_{1,[s,T]}\bigl(\tomega\bigr)\Bigr),
\end{equation}
the polynomial factor being absorbed by the exponential.

\medskip
\noindent\textbf{Step 5 (Conclusion).}
Inserting \eqref{eq:cm-exponentielle}, \eqref{eq:cm-prefacteur} and
\eqref{eq:cm-polynome} into \eqref{eq:cm-etape2}, we obtain
\eqref{eq:estimation-cameron-martin}.
\end{proof}

\medskip
\noindent\textbf{Estimates in \(p\)-variation.}
The estimates preceding Lemma~\ref{lem:cameron-martin} show that \(\mathbf Z^{0}\),
\(\mathbf Z^{\varepsilon}\) and \(\tomega\) satisfy the hypotheses
\eqref{eq:ev-hyp1}--\eqref{eq:ev-hyp4} of Lemma~\ref{lem:estimation-variation}, with a
constant independent of \(\varepsilon\in[-1,1]\). By
Lemma~\ref{lem:estimation-variation} applied with
\(V:=(b,\sigma_1,\dots,\sigma_m,\beta_1,\dots,\beta_n)\), the drivers \(\mathbf Z^{0}\),
\(\mathbf Z^{\varepsilon}\) and the control \(\tomega\), there exists a constant
\(C_0\), independent of \(\varepsilon\), such that, for every \([u,v]\subseteq[s,T]\),
\[
  \bigl\|X-X^{\varepsilon}\bigr\|_{p\text{-var};[u,v]}
  +\bigl\|X'-(X^{\varepsilon})'\bigr\|_{p\text{-var};[u,v]}
  \lesssim
  |\varepsilon|\,\tomega(u,v)^{1/p}
  \exp\Bigl(C_0\,N_{1,[s,T]}(\tomega)\Bigr),
\]
\[
  \bigl\|R^{X}-R^{X^{\varepsilon}}\bigr\|_{\frac p2\text{-var};[u,v]}
  \lesssim
  |\varepsilon|\,\tomega(u,v)^{2/p}
  \exp\Bigl(C_0\,N_{1,[s,T]}(\tomega)\Bigr),
\]
and, for every \(\psi\in C_b^{3}\),
\[
  \left\|\int_s^{\,\cdot}\psi(X_r^{\varepsilon})\,d\mathbf Z_r^{\varepsilon}
        -\int_s^{\,\cdot}\psi(X_r)\,d\mathbf Z_r^{0}\right\|_{p\text{-var};[s,T]}
  \lesssim
  |\varepsilon|\exp\Bigl(C_0\,N_{1,[s,T]}(\tomega)\Bigr).
\]
\subsection{Derivative of the characteristic and of the Feynman--Kac functional}
\label{subsec:derivation}

\begin{proposition}[Cameron--Martin derivative of the characteristic]
\label{prop:dervcar}
Let \(h=(h^1,\dots,h^n)\in\mathcal H\) be a Cameron--Martin direction. For \(\varepsilon\in\R\), set
\(\mathbf w^\varepsilon:=T_{\varepsilon h}\mathbf w\) (Remark~\ref{rem:translation}),
\(X_t^\varepsilon:=X_t^{s,x,\mathbf w^\varepsilon}\) and
\(X_t:=X_t^{s,x,\mathbf w}\). Then the map
\(\varepsilon\mapsto X^{s,x,T_{\varepsilon h}\mathbf w}\) is differentiable at
\(\varepsilon=0\), and its derivative is the process \(Z^h\) defined by
\begin{equation}
\label{eq:Zh-def}
  Z_t^h
  =\int_s^t Db(X_r)Z_r^h\,dr
   +\sum_{a=1}^m\int_s^t D\sigma_a(X_r)Z_r^h\,dB_r^a
   +\sum_{j=1}^n\int_s^t D\beta_j(X_r)Z_r^h\,d\mathbf w_r^j
   +\sum_{j=1}^n\int_s^t\beta_j(X_r)\,dh_r^j .
\end{equation}
Moreover, if \(J_{t,r}\) denotes the linearised flow associated with \(X\), then
\begin{equation}
\label{eq:Zh-flot}
  Z_t^h=\sum_{j=1}^n\int_s^t J_{t,r}\,\beta_j(X_r)\,dh_r^j .
\end{equation}
\end{proposition}

\begin{proof}
\emph{Outline of the proof.} Set
\[
  Y^{\varepsilon}:=\frac{X^{\varepsilon}-X}{\varepsilon},
  \qquad
  \Delta^{\varepsilon}:=Y^{\varepsilon}-Z^{h}.
\]
The main goal is to obtain sufficient conditions to apply
Lemma~\ref{lem:grownallth}. Recall that this lemma gives, for the solution \(\Delta^\varepsilon\)
of a linear equation of the form \eqref{eq:EDR-Delta} with zero initial condition and with a
source term \(\mathcal R^\varepsilon\) controlled by \(\widehat{\mathbf Z}\) as in
\eqref{eq:source-controlee}, an estimate \eqref{eq:conclusion-gronwall} of
\(\|\Delta^\varepsilon\|_{p\text{-var}}+\|R^{\Delta^\varepsilon}\|_{\frac p2\text{-var}}\) in terms of the
constants \(\Lambda^\varepsilon\), \(G^\varepsilon\), \(M^\varepsilon\) bounding the source in
\eqref{eq:hyp-source}. The proof proceeds in four steps.
\begin{enumerate}[label=\textbf{Step \arabic*.},leftmargin=*,itemsep=1pt]
    \item Use Taylor's formula to define \(\rho_i^{\varepsilon}\) as a path controlled by
    \(\widehat{\mathbf Z}=(t,B,\mathbf w,h)\), write \(Y^{\varepsilon}\) as a path controlled by
    \(\widehat{\mathbf Z}\), and derive estimates on \(Y^{\varepsilon}\) and \(R^{Y^{\varepsilon}}\).
    \item Show that the source term \(\mathcal R^{\varepsilon}\) is a path controlled by
    \(\widehat{\mathbf Z}\), and identify its Gubinelli derivative
    \((\mathcal R^{\varepsilon})'\) and its remainder
    \(\widetilde{\mathcal R}^{\varepsilon}\).
    \item Show that \(M^{\varepsilon}\lesssim|\varepsilon|\),
    \(\Lambda^{\varepsilon}\lesssim|\varepsilon|^{p}\) and
    \(G^{\varepsilon}\lesssim|\varepsilon|^{p/2}\).
    \item Since \(\Delta^\varepsilon\) solves the linear equation \eqref{eq:Delta-equation} with a
    source term of order \(\varepsilon\), Lemma~\ref{lem:grownallth} gives
    \(\|\Delta^{\varepsilon}\|_{p\text{-var};[s,T]}\lesssim|\varepsilon|\to0\). Hence the
    difference quotient \(Y^\varepsilon\) converges to \(Z^h\) in \(p\)-variation, which is the
    differentiability at \(\varepsilon=0\) with derivative \(Z^h\) solving \eqref{eq:Zh-def};
    the representation \eqref{eq:Zh-flot} then follows by variation of constants.
\end{enumerate}

\medskip
\noindent\textbf{Setting up.}
Let \(\varepsilon\in(-1,1)\). Set
\[
  Y_t^\varepsilon:=\frac{X_t^\varepsilon-X_t}{\varepsilon}.
\]
We obtain
\begin{multline*}
  Y_t^\varepsilon
  =\int_s^t\frac{b(X_r^\varepsilon)-b(X_r)}{\varepsilon}\,dr
   +\sum_{a=1}^m\int_s^t\frac{\sigma_a(X_r^\varepsilon)-\sigma_a(X_r)}{\varepsilon}\,dB_r^a
   +\sum_{j=1}^n\frac1\varepsilon
    \left[\int_s^t\beta_j(X_r^\varepsilon)\,d\mathbf w_r^{\varepsilon,j}
          -\int_s^t\beta_j(X_r)\,d\mathbf w_r^j\right].
\end{multline*}
Since \(\mathbf w^\varepsilon=T_{\varepsilon h}\mathbf w\) and our rough path is geometric,
\begin{equation*}
  \frac1\varepsilon\left[\int_s^t\beta_j(X_r^\varepsilon)\,d\mathbf w_r^{\varepsilon,j}
                         -\int_s^t\beta_j(X_r)\,d\mathbf w_r^j\right]
  =\int_s^t\frac{\beta_j(X_r^\varepsilon)-\beta_j(X_r)}{\varepsilon}\,d\mathbf w_r^j
   +\int_s^t\beta_j(X_r^\varepsilon)\,dh_r^j .
\end{equation*}
By Taylor's formula, we write
\[
\begin{aligned}
  \frac{b(X_r^\varepsilon)-b(X_r)}{\varepsilon}&=Db(X_r)Y_r^\varepsilon+\rho_{b,r}^\varepsilon,
  \qquad
  \frac{\sigma_a(X_r^\varepsilon)-\sigma_a(X_r)}{\varepsilon}=D\sigma_a(X_r)Y_r^\varepsilon+\rho_{\sigma_a,r}^\varepsilon,\\
  \frac{\beta_j(X_r^\varepsilon)-\beta_j(X_r)}{\varepsilon}&=D\beta_j(X_r)Y_r^\varepsilon+\rho_{\beta_j,r}^\varepsilon .
\end{aligned}
\]
Substituting, we get
\begin{multline*}
  Y_t^\varepsilon
  =\int_s^t Db(X_r)Y_r^\varepsilon\,dr
   +\sum_{a=1}^m\int_s^t D\sigma_a(X_r)Y_r^\varepsilon\,dB_r^a
   +\sum_{j=1}^n\int_s^t D\beta_j(X_r)Y_r^\varepsilon\,d\mathbf w_r^j
   +\sum_{j=1}^n\int_s^t\beta_j(X_r)\,dh_r^j
   +\mathcal R_t^\varepsilon,
\end{multline*}
where the source term is given by
\begin{equation}
\label{eq:Repsi}
  \mathcal R_t^\varepsilon
  :=\sum_{i=0}^{m+n}\int_s^t\rho_i^\varepsilon(r)\,d\widehat{\mathbf Z}_r^i
    +\sum_{j=1}^n\int_s^t\bigl(\beta_j(X_r^\varepsilon)-\beta_j(X_r)\bigr)\,dh_r^j .
\end{equation}
\begin{remark*}
The rough integral is a linear operation only when both integrands are controlled by the
same rough path; this is the purpose of Step~2.1.
\end{remark*}
Subtracting \eqref{eq:Zh-def}, we henceforth work with
\begin{equation}
\label{eq:Delta-equation}
  \Delta_t^\varepsilon
  =\int_s^t Db(X_r)\Delta_r^\varepsilon\,dr
   +\sum_{a=1}^m\int_s^t D\sigma_a(X_r)\Delta_r^\varepsilon\,dB_r^a
   +\sum_{j=1}^n\int_s^t D\beta_j(X_r)\Delta_r^\varepsilon\,d\mathbf w_r^j
   +\mathcal R_t^\varepsilon,
  \qquad
  \Delta_t^\varepsilon:=Y_t^\varepsilon-Z_t^h,\quad\Delta_s^\varepsilon=0 .
\end{equation}
Here
\begin{equation}
\label{eq:rho-def}
  \rho_i^\varepsilon(r)
  :=\frac{V_i(X_r^\varepsilon)-V_i(X_r)}{\varepsilon}-DV_i(X_r)Y_r^\varepsilon,
  \qquad i=0,\dots,m+n,
\end{equation}
where we have set \(V_0:=b\), \(V_a:=\sigma_a\ (1\leq a\leq m)\),
\(V_{m+j}:=\beta_j\ (1\leq j\leq n)\), and
\(\widehat Z^0_t:=t\), \(\widehat Z^a_t:=B^a_t\), \(\widehat Z^{m+j}_t:=w^j_t\),
\(\widehat Z^{m+n+k}_t:=h^k_t\ (1\leq k\leq n)\).
We shall show in Step~2 that \(\rho_i^\varepsilon\) is a path controlled by
\(\widehat{\mathbf Z}\); this is needed in order to apply Lemma~\ref{lem:grownallth} to
\eqref{eq:Delta-equation}.

\medskip\noindent\textbf{Step 1 (preliminaries).}
\emph{Goal: put \(\mathcal R^\varepsilon\) in a position to be treated as a controlled
source term. We write \(\rho_i^\varepsilon\) explicitly in the form
\(\rho_i^\varepsilon(r)=F_i^\varepsilon(X_r,Y_r^\varepsilon)\) with
\(F_i^\varepsilon\) of order \(\varepsilon\), we construct the augmented driver
\(\widehat{\mathbf Z}\), we write \(Y^\varepsilon\) as a path controlled by
\(\widehat{\mathbf Z}\), and we recall the a priori estimates on
\(Y^\varepsilon\) and \(R^{Y^\varepsilon}\).}

\smallskip\noindent\emph{Step 1.1 (explicit form of \(\rho_i^\varepsilon\)).}
We write \(X_r^\varepsilon-X_r=\varepsilon Y_r^\varepsilon\). By
\eqref{eq:rho-def},
\[
\begin{aligned}
  \rho_i^\varepsilon(r)
  &=\int_0^1\Bigl(DV_i\bigl(X_r+\theta(X_r^\varepsilon-X_r)\bigr)-DV_i(X_r)\Bigr)Y_r^\varepsilon\,d\theta\\
  &=\varepsilon\int_0^1\!\!\int_0^1\theta\,
    D^2V_i\bigl(X_r+\lambda\theta\varepsilon Y_r^\varepsilon\bigr)[Y_r^\varepsilon,Y_r^\varepsilon]\,d\lambda\,d\theta .
\end{aligned}
\]
Now, by the change of variables \(\eta=\lambda\theta\), we have the identity
\[
  \int_0^1\!\!\int_0^1\theta\,D^2V_i\bigl(X_r+\lambda\theta\varepsilon Y_r^\varepsilon\bigr)
    [Y_r^\varepsilon,Y_r^\varepsilon]\,d\lambda\,d\theta
  =\int_0^1(1-\eta)\,D^2V_i\bigl(X_r+\eta\varepsilon Y_r^\varepsilon\bigr)
    [Y_r^\varepsilon,Y_r^\varepsilon]\,d\eta ,
\]
so that
\begin{equation}
\label{eq:rho-explicite}
  \rho_i^\varepsilon(r)
  =\varepsilon\int_0^1(1-\theta)\,D^2V_i\bigl(X_r+\theta\varepsilon Y_r^\varepsilon\bigr)
    [Y_r^\varepsilon,Y_r^\varepsilon]\,d\theta .
\end{equation}
We may therefore set
\begin{equation}
\label{eq:F-def}
  F_i^\varepsilon(x,y):=\varepsilon\int_0^1(1-\theta)\,D^2V_i(x+\theta\varepsilon y)[y,y]\,d\theta,
  \qquad\text{so that}\qquad
  \rho_i^\varepsilon(r)=F_i^\varepsilon(X_r,Y_r^\varepsilon).
\end{equation}

\smallskip\noindent\emph{Step 1.2 (the augmented driver \(\widehat{\mathbf Z}\)).}
We introduce
\[
  \widehat Z_t=(t,B_t,w_t,h_t)=(\overline Z_t,h_t),
  \qquad
  \overline Z_t=(t,B_t,w_t),
\]
that is, \(\widehat Z_t^0=t\), \(\widehat Z_t^a=B_t^a\ (1\leq a\leq m)\),
\(\widehat Z_t^{m+j}=w_t^j\) and \(\widehat Z_t^{m+n+j}=h_t^j\ (1\leq j\leq n)\), and
we associate with it the fields \(\widehat V_0=b\), \(\widehat V_a=\sigma_a\),
\(\widehat V_{m+j}=\beta_j\). We work with the control \(\widehat\omega\) associated
with \(\widehat{\mathbf Z}\), introduced in Lemma~\ref{lem:grownallth}.
We may take
\(\widehat\omega(u,v):=\widetilde\omega(u,v)+\|h\|_{1\text{-var};[u,v]}\), with \(\widetilde\omega\) as in
\eqref{eq:68}: this is a control (sum of a control and of an additive function), and it controls
\(\widehat{\mathbf Z}\) up to a constant depending only on \(\|h\|_{1\text{-var};[s,T]}\), since
\(\widehat{\mathbf Z}\) only adds to \(\mathbf Z^0\) the bounded-variation component \(h\), whose
iterated integrals are Young integrals bounded by
\(\|h\|_{1\text{-var};[u,v]}\bigl(\|Z^0\|_{p\text{-var};[u,v]}+\|h\|_{1\text{-var};[u,v]}\bigr)\).
In particular, for all \([u,v]\subseteq[s,T]\),
\begin{equation}
\label{eq:h-controle}
  \|h\|_{1\text{-var};[u,v]}
  \leq\|h\|_{1\text{-var};[s,T]}^{1-\frac1p}\,\|h\|_{1\text{-var};[u,v]}^{\frac1p}
  \lesssim\widehat\omega(u,v)^{1/p}.
\end{equation}

\smallskip\noindent\emph{Step 1.3 (\(Y^\varepsilon\) as a path controlled by
\(\widehat{\mathbf Z}\)).}
We write \(X\) in the form
\(X_{u,v}=\sum_{k=0}^{m+n}\widehat V_k(X_u)\widehat Z^k_{u,v}+R^X_{u,v}\), and, for
\(X^\varepsilon\), since \(w^\varepsilon=w+\varepsilon h\),
\[
  X^\varepsilon_{u,v}
  =\sum_{k=0}^{m+n}\widehat V_k(X_u^\varepsilon)\widehat Z^k_{u,v}
   +\varepsilon\sum_{j=1}^{n}\beta_j(X_u^\varepsilon)\widehat Z^{m+n+j}_{u,v}
   +R^{X^\varepsilon}_{u,v}.
\]
Subtracting and dividing by \(\varepsilon\), then using
\(\bigl(\widehat V_k(X_u^\varepsilon)-\widehat V_k(X_u)\bigr)/\varepsilon
=D\widehat V_k(X_u)Y_u^\varepsilon+\rho_k^\varepsilon(u)\), we obtain the controlled
expansion of \(Y^\varepsilon\) with respect to \(\widehat Z=(t,B,w,h)\):
\[
  Y^\varepsilon_{u,v}
  =\sum_{k=0}^{m+n}\bigl(D\widehat V_k(X_u)Y_u^\varepsilon+\rho_k^\varepsilon(u)\bigr)\widehat Z^k_{u,v}
   +\sum_{j=1}^{n}\beta_j(X_u^\varepsilon)\widehat Z^{m+n+j}_{u,v}
   +R^{Y^\varepsilon}_{u,v},
  \qquad
  R^{Y^\varepsilon}_{u,v}:=\frac{R^{X^\varepsilon}_{u,v}-R^X_{u,v}}{\varepsilon}.
\]
Thus the Gubinelli derivative of \(Y^\varepsilon\) with respect to
\(\widehat{\mathbf Z}\) is
\begin{equation}
\label{eq:Yeps-prime}
  (Y^\varepsilon)'^{\,k}_u=D\widehat V_k(X_u)Y_u^\varepsilon+\rho_k^\varepsilon(u),
  \quad 0\leq k\leq m+n,
  \qquad
  (Y^\varepsilon)'^{\,m+n+j}_u=\beta_j(X_u^\varepsilon),
  \quad 1\leq j\leq n .
\end{equation}
Since the fields and their derivatives are bounded, and since
\(|\rho_k^\varepsilon|\lesssim|\varepsilon|\|Y^\varepsilon\|_\infty^2\) by
\eqref{eq:rho-explicite}, we get
\begin{equation*}
  \|(Y^\varepsilon)'\|_{\infty}\lesssim1+\|Y^\varepsilon\|_{\infty}+|\varepsilon|\|Y^\varepsilon\|_{\infty}^2 .
\end{equation*}
Thus \(X\) and \(Y^\varepsilon\) are both controlled by \(\widehat{\mathbf Z}\):
\begin{equation}
\label{eq:X-Yeps-controles}
  X_{u,v}=\sum_{k=0}^{m+2n}(X')^k_u\widehat Z^k_{u,v}+R^X_{u,v},
  \qquad
  Y^\varepsilon_{u,v}=\sum_{k=0}^{m+2n}(Y^\varepsilon)'^{\,k}_u\widehat Z^k_{u,v}+R^{Y^\varepsilon}_{u,v},
\end{equation}
with the convention \((X')^\ell_u=0\) for \(m+n+1\leq\ell\leq m+2n\).

\smallskip\noindent\emph{Step 1.4 (a priori estimates on \(Y^\varepsilon\) and
\(R^{Y^\varepsilon}\)).}
Before determining the constants \(\Lambda^\varepsilon\), \(G^\varepsilon\) and
\(M^\varepsilon\), we use Lemma~\ref{lem:estimation-variation}, more precisely
\eqref{eq:ev-conclusion} and \eqref{eq:ev-conclusion2} (recall \(\widetilde\omega\leq\widehat\omega\)), which give, for all
\([u,v]\subseteq[s,T]\),
\[
\begin{aligned}
  \|X-X^\varepsilon\|_{p\text{-var};[u,v]}
  &\lesssim
  |\varepsilon|\,\widehat\omega(u,v)^{1/p}\exp\bigl(CN_{1,[s,T]}(\widehat\omega)\bigr),\\
  \|R^X-R^{X^\varepsilon}\|_{\frac p2\text{-var};[u,v]}
  &\lesssim
  |\varepsilon|\,\widehat\omega(u,v)^{2/p}\exp\bigl(CN_{1,[s,T]}(\widehat\omega)\bigr).
\end{aligned}
\]
Consequently, dividing by \(\varepsilon\),
\begin{equation}
\label{eq:Yeps-apriori}
  \|Y^\varepsilon\|_{p\text{-var};[u,v]}
  \lesssim
  \widehat\omega(u,v)^{1/p}\exp\bigl(CN_{1,[s,T]}(\widehat\omega)\bigr),
\end{equation}
\begin{equation}
\label{eq:RYeps-apriori}
  \|R^{Y^\varepsilon}\|_{\frac p2\text{-var};[u,v]}
  \lesssim
  \widehat\omega(u,v)^{2/p}\exp\bigl(CN_{1,[s,T]}(\widehat\omega)\bigr).
\end{equation}
\begin{remark}[On the constant \(C\) in this proof]
\label{rem:constante-C-preuve}
As announced in Remark~\ref{rem:notation}, the present
proof is an exception to the general convention on the symbol \(\lesssim\):
the implicit constants also absorb the factor
\(\exp\bigl(CN_{1,[s,T]}(\widehat\omega)\bigr)\) appearing in
\eqref{eq:Yeps-apriori}. This absorption is legitimate because this factor is independent of
\(\varepsilon\): only the behaviour as \(\varepsilon\to0\) of the
quantities \(M^\varepsilon,\Lambda^\varepsilon,G^\varepsilon\) matters here, and a bounded factor
independent of \(\varepsilon\) affects neither Steps~3 and~4 nor the conclusion. Likewise, by
Lemma~\ref{lem:cameron-martin}, we may write \(\|Y^\varepsilon\|_{\infty}\lesssim1\).
\end{remark}

\medskip\noindent\textbf{Step 2 (\(\mathcal R^\varepsilon\) as a controlled path).}
\emph{Goal: identify explicitly \((\mathcal R^\varepsilon)'\) and
\(\widetilde{\mathcal R}^\varepsilon\) in the controlled decomposition
\eqref{eq:source-controlee} of Lemma~\ref{lem:grownallth}, in the present situation.}

\smallskip\noindent\emph{Step 2.1 (\(\rho_i^\varepsilon\) as a controlled path).}
Recall \eqref{eq:F-def}: \(\rho_i^\varepsilon(r)=F_i^\varepsilon(X_r,Y_r^\varepsilon)\).
Applying Taylor's formula to \((x,y)\mapsto F_i^\varepsilon(x,y)\), then inserting the
controlled expansions \eqref{eq:X-Yeps-controles} of \(X\) and of \(Y^\varepsilon\),
we get
\[
  \rho_i^\varepsilon(v)-\rho_i^\varepsilon(u)
  =\sum_{k=0}^{m+2n}
   \Bigl(D_xF_i^\varepsilon(X_u,Y_u^\varepsilon)(X')^k_u
         +D_yF_i^\varepsilon(X_u,Y_u^\varepsilon)(Y^\varepsilon)'^{\,k}_u\Bigr)\widehat Z^k_{u,v}
   +R^{\rho_i^\varepsilon}_{u,v}.
\]
Hence \(\rho_i^\varepsilon\) is controlled by \(\widehat{\mathbf Z}\), with Gubinelli
derivative
\begin{equation}
\label{eq:rho-prime}
  (\rho_i^\varepsilon)'^{\,k}_u
  =D_xF_i^\varepsilon(X_u,Y_u^\varepsilon)(X')^k_u
   +D_yF_i^\varepsilon(X_u,Y_u^\varepsilon)(Y^\varepsilon)'^{\,k}_u,
  \qquad k=0,\dots,m+2n,
\end{equation}
and remainder
\begin{multline*}
  R^{\rho_i^\varepsilon}_{u,v}
  =D_xF_i^\varepsilon(X_u,Y_u^\varepsilon)R^X_{u,v}
   +D_yF_i^\varepsilon(X_u,Y_u^\varepsilon)R^{Y^\varepsilon}_{u,v}\\
   +\int_0^1(1-\theta)D^2F_i^\varepsilon\bigl(X_u+\theta X_{u,v},Y_u^\varepsilon+\theta Y^\varepsilon_{u,v}\bigr)
     \bigl[(X_{u,v},Y^\varepsilon_{u,v}),(X_{u,v},Y^\varepsilon_{u,v})\bigr]\,d\theta .
\end{multline*}

\smallskip\noindent\emph{Step 2.2 (bounds on the controlled terms of \(\rho_i^\varepsilon\)).}
Since \(F_i^\varepsilon\) is of order \(\varepsilon\), we have
\begin{equation}
\label{eq:F-derivees}
  \|D_xF_i^\varepsilon(x,y)\|\lesssim|\varepsilon|\,|y|^2,
  \qquad
  \|D_yF_i^\varepsilon(x,y)\|\lesssim|\varepsilon|\bigl(|y|+|y|^2\bigr),
  \qquad
  \|D^2F_i^\varepsilon(x,y)\|\lesssim|\varepsilon|\bigl(1+|y|+|y|^2\bigr).
\end{equation}
Consequently,
\[
  \|R^{\rho_i^\varepsilon}\|_{\frac p2\text{-var};[u,v]}
  \lesssim
  |\varepsilon|\|R^X\|_{\frac p2\text{-var};[u,v]}
  +|\varepsilon|\|R^{Y^\varepsilon}\|_{\frac p2\text{-var};[u,v]}
  +|\varepsilon|\Bigl(\|X\|_{p\text{-var};[u,v]}^2+\|Y^\varepsilon\|_{p\text{-var};[u,v]}^2\Bigr),
\]
whence, using Lemma~\ref{lem:estimation-solution-reste},
\eqref{eq:Yeps-apriori} and \eqref{eq:RYeps-apriori},
\begin{equation}
\label{eq:Rrho-final}
  \|R^{\rho_i^\varepsilon}\|_{\frac p2\text{-var};[u,v]}\lesssim|\varepsilon|\,\widehat\omega(u,v)^{2/p}.
\end{equation}
We now estimate the \(p\)-variation of \(\rho_i^\varepsilon\). Decomposing
\(\rho_i^\varepsilon(v)-\rho_i^\varepsilon(u)
=\bigl[F_i^\varepsilon(X_v,Y_v^\varepsilon)-F_i^\varepsilon(X_u,Y_v^\varepsilon)\bigr]
+\bigl[F_i^\varepsilon(X_u,Y_v^\varepsilon)-F_i^\varepsilon(X_u,Y_u^\varepsilon)\bigr]\)
and using \eqref{eq:F-derivees}, we obtain
\[
  \|\rho_i^\varepsilon\|_{p\text{-var};[u,v]}
  \lesssim
  |\varepsilon|\left[\|Y^\varepsilon\|_{\infty}^2\|X\|_{p\text{-var};[u,v]}
                     +\bigl(\|Y^\varepsilon\|_{\infty}+\|Y^\varepsilon\|_{\infty}^2\bigr)
                      \|Y^\varepsilon\|_{p\text{-var};[u,v]}\right]
  \lesssim|\varepsilon |,
\]
and, since \(\|Y^\varepsilon\|_{p\text{-var};[u,v]}\lesssim\widehat\omega(u,v)^{1/p}\)
and \(\|X\|_{p\text{-var};[u,v]}\lesssim\widehat\omega(u,v)^{1/p}\), the
quantitative form
\begin{equation}
\label{eq:rho-pvar-omega}
  \|\rho_i^\varepsilon\|_{p\text{-var};[u,v]}\lesssim|\varepsilon|\,\widehat\omega(u,v)^{1/p}.
\end{equation}
Finally, by \eqref{eq:rho-prime} and \eqref{eq:F-derivees},
\begin{equation}
\label{eq:rhoprime-sup}
  \|(\rho_i^\varepsilon)'\|_{\infty}\lesssim|\varepsilon|,
\end{equation}
and, expanding \((\rho_i^\varepsilon)'^{\,k}_v-(\rho_i^\varepsilon)'^{\,k}_u\) and
bounding each term with \eqref{eq:F-derivees}, we obtain the two
bounds
\begin{equation}
\label{eq:rhoprime-pvar}
  \|(\rho_i^\varepsilon)'\|_{p\text{-var};[u,v]}\lesssim|\varepsilon|
  \qquad\text{and}\qquad
  \|(\rho_i^\varepsilon)'\|_{p\text{-var};[u,v]}\lesssim|\varepsilon|\,\widehat\omega(u,v)^{1/p},
\end{equation}
the second one following from \(\|(Y^\varepsilon)'\|_{p\text{-var};[u,v]}\lesssim\widehat\omega(u,v)^{1/p}\). This
last estimate is indeed a consequence of \eqref{eq:Yeps-prime}: for
\(0\leq k\leq m+n\),
\[
  \bigl|(Y^\varepsilon)'^{\,k}_v-(Y^\varepsilon)'^{\,k}_u\bigr|
  \lesssim
  \|X\|_{p\text{-var};[u,v]}\|Y^\varepsilon\|_{\infty}+\|Y^\varepsilon\|_{p\text{-var};[u,v]}+\|\rho_i^\varepsilon\|_{p\text{-var};[u,v]},
\]
and, for \(1\leq j\leq n\), writing \(X^\varepsilon_{u,v}=\varepsilon Y^\varepsilon_{u,v}+X_{u,v}\),
\(\bigl|(Y^\varepsilon)'^{\,m+n+j}_v-(Y^\varepsilon)'^{\,m+n+j}_u\bigr|
\lesssim|\varepsilon|\|Y^\varepsilon\|_{p\text{-var};[u,v]}+\|X\|_{p\text{-var};[u,v]}\).

\smallskip\noindent\emph{Step 2.3 (controlled decomposition of \(\mathcal R^\varepsilon\)).}
We have
\[
  \mathcal R^\varepsilon_{u,v}
  =\sum_{i=0}^{m+2n}\int_u^v\rho_i^\varepsilon(r)\,d\widehat{\mathbf Z}_r^i
   +\sum_{j=1}^{n}\int_u^v\bigl(\beta_j(X_r^\varepsilon)-\beta_j(X_r)\bigr)\,dh_r^j .
\]
Since \(\widehat Z^{m+n+j}=h^j\) for \(1\leq j\leq n\), we obtain
\[
  \mathcal R^\varepsilon_{u,v}
  =\sum_{i=0}^{m+n}\rho_i^\varepsilon(u)\widehat Z^i_{u,v}
   +\sum_{j=1}^{n}\Bigl[\beta_j(X_u^\varepsilon)-\beta_j(X_u)\Bigr]
    \widehat Z^{m+n+j}_{u,v}
   +\widetilde{\mathcal R}^\varepsilon_{u,v},
\]
whence the Gubinelli derivative
\[
  (\mathcal R^\varepsilon)'^{\,i}_u=\rho_i^\varepsilon(u),\quad 0\leq i\leq m+n,
  \qquad
  (\mathcal R^\varepsilon)'^{\,m+n+j}_u
  =\beta_j(X_u^\varepsilon)-\beta_j(X_u),\quad 1\leq j\leq n,
\]
and the controlled remainder
\begin{equation}
\label{eq:sourcetilde}
\begin{aligned}
  \widetilde{\mathcal R}^\varepsilon_{u,v}
  ={}&\sum_{i=0}^{m+n}\left(\int_u^v\rho_i^\varepsilon(r)\,d\widehat{\mathbf Z}_r^i
                          -\rho_i^\varepsilon(u)\widehat Z^i_{u,v}\right)+\sum_{j=1}^{n}\left(\int_u^v\bigl(\beta_j(X_r^\varepsilon)-\beta_j(X_r)\bigr)dh_r^j
                        -\bigl(\beta_j(X_u^\varepsilon)-\beta_j(X_u)\bigr)h^j_{u,v}\right).
\end{aligned}
\end{equation}
In order to apply Lemma~\ref{lem:grownallth}, it remains to bound the three quantities
\(\|(\mathcal R^\varepsilon)'\|_{\infty}\),
\(\|\mathcal R^\varepsilon\|^p_{p\text{-var}}+\|(\mathcal R^\varepsilon)'\|^p_{p\text{-var}}\)
and \(\|\widetilde{\mathcal R}^\varepsilon\|^{p/2}_{\frac p2\text{-var}}\): this is
the purpose of Step~3.

\medskip\noindent\textbf{Step 3 (determination of \(M^\varepsilon\), \(\Lambda^\varepsilon\)
and \(G^\varepsilon\)).}
\emph{Goal: establish the three bounds \eqref{eq:hyp-source} with
\(M^\varepsilon\lesssim|\varepsilon|\), \(\Lambda^\varepsilon\lesssim|\varepsilon|^p\) and
\(G^\varepsilon\lesssim|\varepsilon|^{p/2}\); it is the decay in \(\varepsilon\)
of these three constants that will yield \(\Delta^\varepsilon\to0\) in Step~4.}

\smallskip\noindent\emph{Step 3.1 (the constant \(M^\varepsilon\)).}
For \(0\leq j\leq m+n\), we have \((\mathcal R^\varepsilon)'^{\,j}_u=\rho_j^\varepsilon(u)\),
hence \(\bigl|(\mathcal R^\varepsilon)'^{\,j}_u\bigr|\lesssim|\varepsilon|\|Y^\varepsilon\|_{\infty}^2\)
by \eqref{eq:rho-explicite}. For \(m+n+1\leq j\leq m+2n\), we write
\(j=m+n+k\) with \(1\leq k\leq n\); then
\[
  \bigl|(\mathcal R^\varepsilon)'^{\,j}_u\bigr|
  \leq|\rho_j^\varepsilon(u)|+\bigl|\beta_k(X_u^\varepsilon)-\beta_k(X_u)\bigr|
  \lesssim|\varepsilon|\|Y^\varepsilon\|_{\infty}^2+|X_u^\varepsilon-X_u|
  \lesssim|\varepsilon|\bigl(\|Y^\varepsilon\|_{\infty}+\|Y^\varepsilon\|_{\infty}^2\bigr).
\]
We deduce \(\|(\mathcal R^\varepsilon)'\|_{\infty}\lesssim|\varepsilon|\), that is,
\begin{equation}
\label{eq:M-eps}
  M^\varepsilon\lesssim|\varepsilon| .
\end{equation}

\smallskip\noindent\emph{Step 3.2 (the constant \(\Lambda^\varepsilon\)).}
We first estimate \(\int_u^v\rho_i^\varepsilon(r)\,d\widehat{\mathbf Z}_r^i\). By
Proposition~\ref{prop:itegra},
\begin{multline*}
  \left|\int_{u}^{v}\rho^{\varepsilon}_{i}(r)\,d\widehat{\mathbf Z}^{\,i}_{r}\right|
  \leq
  \bigl|\rho^{\varepsilon}_{i}(u)\bigr|\,\bigl|\widehat Z^{\,i}_{u,v}\bigr|
  +\sum_{k=0}^{m+2n}\bigl|(\rho^{\varepsilon}_{i})^{\prime k}_u\,\widehat{\ZZ}^{\,ki}_{u,v}\bigr|
  +\Bigl(\bigl\|\widehat Z\bigr\|_{p\text{-var};[u,v]}\bigl\|R^{\rho^{\varepsilon}_{i}}\bigr\|_{\frac p2\text{-var};[u,v]}
        +\bigl\|\widehat{\ZZ}\bigr\|_{\frac p2\text{-var};[u,v]}\bigl\|(\rho^{\varepsilon}_{i})'\bigr\|_{p\text{-var};[u,v]}\Bigr),
\end{multline*}
with, by \eqref{eq:Rrho-final} and \eqref{eq:rhoprime-pvar},
\[
  \bigl\|\widehat Z\bigr\|_{p\text{-var};[u,v]}\bigl\|R^{\rho^{\varepsilon}_{i}}\bigr\|_{\frac p2\text{-var};[u,v]}
  +\bigl\|\widehat{\ZZ}\bigr\|_{\frac p2\text{-var};[u,v]}\bigl\|(\rho^{\varepsilon}_{i})'\bigr\|_{p\text{-var};[u,v]}
  \lesssim|\varepsilon|\,\widehat\omega(u,v)^{3/p},
\]
and, by \eqref{eq:rho-pvar-omega} and \eqref{eq:rhoprime-sup},
\(\bigl|\rho_i^\varepsilon(u)\widehat Z^i_{u,v}\bigr|
+\sum_k\bigl|(\rho_i^\varepsilon)'^{\,k}_u\widehat{\ZZ}^{k,i}_{u,v}\bigr|
\lesssim|\varepsilon|\widehat\omega(u,v)^{1/p}+|\varepsilon|\widehat\omega(u,v)^{2/p}\).
Therefore
\[
  \left|\int_u^v\rho_i^\varepsilon(r)\,d\widehat{\mathbf Z}_r^i\right|
  \lesssim|\varepsilon|\,\widehat\omega(u,v)^{1/p}.
\]
On the other hand, since \(h\in\mathcal H\), Young's inequality
gives
\[
  \left|\int_u^v\bigl(\beta_j(X_r^\varepsilon)-\beta_j(X_r)\bigr)dh_r^j\right|
  \lesssim
  \|D\beta_j\|_{\infty}\Bigl(\sup_{r\in[u,v]}|X_r^\varepsilon-X_r|\Bigr)\|h^j\|_{1\text{-var};[u,v]}
  \lesssim|\varepsilon|\,\widehat\omega(u,v)^{1/p}.
\]
Substituting these two estimates into \eqref{eq:Repsi}, we obtain
\(\|\mathcal R^\varepsilon\|^p_{p\text{-var};[u,v]}\lesssim|\varepsilon|^p\widehat\omega(u,v)\).
Finally, for \(0\leq j\leq m+n\),
\(\bigl|(\mathcal R^\varepsilon)'^{\,j}_v-(\mathcal R^\varepsilon)'^{\,j}_u\bigr|
=\bigl|\rho_j^\varepsilon(v)-\rho_j^\varepsilon(u)\bigr|
\lesssim|\varepsilon|\widehat\omega(u,v)^{1/p}\) by \eqref{eq:rho-pvar-omega}, and for
\(m+n+1\leq j\leq m+2n\),
\[
  \bigl|(\mathcal R^\varepsilon)'^{\,j}_v-(\mathcal R^\varepsilon)'^{\,j}_u\bigr|
  \leq\bigl|\rho_j^\varepsilon(v)-\rho_j^\varepsilon(u)\bigr|
      +\bigl|\beta_j(X_v^\varepsilon)-\beta_j(X_v)-\beta_j(X_u^\varepsilon)+\beta_j(X_u)\bigr|
  \lesssim|\varepsilon|\,\widehat\omega(u,v)^{1/p}.
\]
We deduce
\begin{equation}
\label{eq:Lambda-eps}
  \Lambda^\varepsilon\lesssim|\varepsilon|^p .
\end{equation}

\smallskip\noindent\emph{Step 3.3 (the constant \(G^\varepsilon\)).}
We start from the decomposition \eqref{eq:sourcetilde} and estimate separately the two
sums appearing in it.

\emph{(a) The \(dh\) term.} For every \(j\),
\begin{multline*}
  \left|\int_u^v\bigl(\beta_j(X_r^\varepsilon)-\beta_j(X_r)\bigr)dh_r^j
        -\bigl(\beta_j(X_u^\varepsilon)-\beta_j(X_u)\bigr)h^j_{u,v}\right|
  \lesssim
  \sup_{r\in[u,v]}\bigl|\beta_j(X_r^\varepsilon)-\beta_j(X_r)-\beta_j(X_u^\varepsilon)+\beta_j(X_u)\bigr|
  \,\|h^j\|_{1\text{-var};[u,v]},
\end{multline*}
and, for every \(r\in[u,v]\), decomposing the expression inside the absolute value
by means of Taylor's formula,
\begin{multline*}
  \bigl|\beta_j(X_r^\varepsilon)-\beta_j(X_r)-\beta_j(X_u^\varepsilon)+\beta_j(X_u)\bigr|
  \lesssim
  |\varepsilon|\left[\|X\|_{p\text{-var};[u,v]}\|Y^\varepsilon\|_{\infty;[u,v]}
                   +\|Y^\varepsilon\|_{p\text{-var};[u,v]}
                   +\|\rho_{m+j}^\varepsilon\|_{p\text{-var};[u,v]}\right]
  \lesssim|\varepsilon|\,\widehat\omega(u,v)^{1/p}.
\end{multline*}
With \eqref{eq:h-controle}, we get
\begin{equation}
\label{eq:Rtilde-h-final}
  \left|\int_u^v\bigl(\beta_j(X_r^\varepsilon)-\beta_j(X_r)\bigr)dh_r^j
        -\bigl(\beta_j(X_u^\varepsilon)-\beta_j(X_u)\bigr)h^j_{u,v}\right|
  \lesssim|\varepsilon|\,\widehat\omega(u,v)^{2/p}.
\end{equation}

\emph{(b) The \(d\widehat{\mathbf Z}\) term.} Since \(\rho_i^\varepsilon\) is controlled by
\(\widehat{\mathbf Z}\) (Step~2.1), the standard estimate of the rough integral
(Proposition~\ref{prop:itegra}) and the bounds \eqref{eq:Rrho-final},
\eqref{eq:rhoprime-sup} and \eqref{eq:rhoprime-pvar} give
\begin{equation}
\label{eq:Rtilde-Z-final}
  \left|\int_u^v\rho_i^\varepsilon(r)\,d\widehat{\mathbf Z}_r^i-\rho_i^\varepsilon(u)\widehat Z^i_{u,v}\right|
  \lesssim|\varepsilon|\,\widehat\omega(u,v)^{2/p}.
\end{equation}

\emph{(c) Conclusion.} Combining \eqref{eq:Rtilde-h-final} and
\eqref{eq:Rtilde-Z-final}, and summing over the corresponding indices, we get
\[
  \|\widetilde{\mathcal R}^\varepsilon\|_{\frac p2\text{-var};[u,v]}
  \lesssim|\varepsilon|\,\widehat\omega(u,v)^{2/p},
\]
that is,
\begin{equation}
\label{eq:G-eps}
  G^\varepsilon\lesssim|\varepsilon|^{p/2}.
\end{equation}

\medskip\noindent\textbf{Step 4 (conclusion).}
\emph{Goal: conclude that \(\Delta^\varepsilon\to0\) uniformly on \([s,T]\), which
establishes the claimed differentiability, then obtain the representation
\eqref{eq:Zh-flot} by the variation of constants formula.}

The three hypotheses \eqref{eq:hyp-source} of Lemma~\ref{lem:grownallth} are
satisfied by \(\mathcal R^\varepsilon\), with the constants \eqref{eq:M-eps},
\eqref{eq:Lambda-eps} and \eqref{eq:G-eps}. Since \(\Delta_s^\varepsilon=0\), this lemma,
applied to \eqref{eq:Delta-equation}, gives
\[
  \|\Delta^\varepsilon\|_{p\text{-var};[s,T]}
  \lesssim M^\varepsilon+(\Lambda^\varepsilon)^{1/p}+(G^\varepsilon)^{2/p}
  \lesssim|\varepsilon|
  \xrightarrow[\varepsilon\to0]{}0 .
\]
Since \(\Delta_s^\varepsilon=0\), we have
\(\|\Delta^\varepsilon\|_{\infty;[s,T]}\leq\|\Delta^\varepsilon\|_{p\text{-var};[s,T]}\),
and consequently
\[
  \frac{X^{s,x,\mathbf w^\varepsilon}-X^{s,x,\mathbf w}}{\varepsilon}
  \longrightarrow Z^h
  \qquad\text{in }C([s,T];\R^d).
\]
The map \(\varepsilon\mapsto X^{s,x,T_{\varepsilon h}\mathbf w}\) is therefore
differentiable at \(\varepsilon=0\), with derivative \(Z^h\).

Finally, the linearised flow \(J_{t,r}\) satisfies
\[
  dJ_{t,r}=Db(X_t)J_{t,r}\,dt+\sum_{a=1}^m D\sigma_a(X_t)J_{t,r}\,dB_t^a
           +\sum_{j=1}^n D\beta_j(X_t)J_{t,r}\,d\mathbf w_t^j,
  \qquad J_{r,r}=\Id .
\]
By the variation of constants formula for linear rough equations, the
solution of the inhomogeneous equation \eqref{eq:Zh-def} is given by
\(Z_t^h=\sum_{j=1}^n\int_s^t J_{t,r}\beta_j(X_r)\,dh_r^j\), which is exactly
\eqref{eq:Zh-flot}.
\end{proof}

\begin{lemma}[Uniform domination of \(A^{\varepsilon}_{s,x,\mathbf w}\)]
\label{lem:domination-A}
With the previous notation, let
\[
  A^{\varepsilon}_{s,x,\mathbf w}
  :=\frac{g\bigl(X^{\varepsilon}_T\bigr)-g\bigl(X_T\bigr)}{\varepsilon}\,e^{I^{\varepsilon}_{s,T}}
   +g\bigl(X_T\bigr)\,\frac{e^{I^{\varepsilon}_{s,T}}-e^{I^{\mathbf w}_{s,T}}}{\varepsilon}.
\]
There exists \(C>0\), independent of \(\varepsilon\in[-1,1]\setminus\{0\}\),
such that
\begin{equation*}
  \bigl|A^{\varepsilon}_{s,x,\mathbf w}\bigr|
  \;\lesssim\;\exp\Bigl(C\,N_{1,[s,T]}(\widetilde\omega)\Bigr).
\end{equation*}
\end{lemma}

\begin{proof}
Set \(Q^{\varepsilon}:=\bigl(I^{\varepsilon}_{s,T}-I^{\mathbf w}_{s,T}\bigr)/\varepsilon\).

\medskip
\noindent\emph{The first term.} By Lemma~\ref{lem:cameron-martin},
\begin{equation}
\label{eq:dom-g}
  \left|\frac{g\bigl(X^{\varepsilon}_T\bigr)-g\bigl(X_T\bigr)}{\varepsilon}\right|
  \;\lesssim\;\left|\frac{X^{\varepsilon}_T-X_T}{\varepsilon}\right|
  \;\lesssim\;\exp\Bigl(C\,N_{1,[s,T]}(\widetilde\omega)\Bigr).
\end{equation}

\medskip
\noindent\emph{The second term.} We have
\begin{equation}
\label{eq:dom-Q}
\begin{aligned}
  \bigl|Q^{\varepsilon}\bigr|
  \leq{}&\left|\int_s^{T}\frac{c\bigl(X^{\varepsilon}_r\bigr)-c\bigl(X_r\bigr)}{\varepsilon}\,\mathrm dr\right|+\sum_{j=1}^{n}\frac1{|\varepsilon|}\left|\int_s^{T}\gamma_j\bigl(X^{\varepsilon}_r\bigr)\,\mathrm d\mathbf w^{\varepsilon,j}_r
        -\int_s^{T}\gamma_j\bigl(X_r\bigr)\,\mathrm d\mathbf w^{j}_r\right|.
\end{aligned}
\end{equation}
On the one hand,
\(\bigl|\int_s^{T}\frac{c(X^{\varepsilon}_r)-c(X_r)}{\varepsilon}\mathrm dr\bigr|
\lesssim\int_s^{T}\bigl|\frac{X^{\varepsilon}_r-X_r}{\varepsilon}\bigr|\mathrm dr
\lesssim\exp\bigl(C\,N_{1,[s,T]}(\widetilde\omega)\bigr)\).
On the other hand, \eqref{eq:ev-conclusion-integrale} of Lemma~\ref{lem:estimation-variation} gives
\begin{equation}
\label{eq:dom-recombinaison}
\sum_{j=1}^{n}\frac1{|\varepsilon|}\left|\int_s^{T}\gamma_j\bigl(X^{\varepsilon}_r\bigr)\,\mathrm d\mathbf w^{\varepsilon,j}_r
        -\int_s^{T}\gamma_j\bigl(X_r\bigr)\,\mathrm d\mathbf w^{j}_r\right|
  \lesssim\exp\Bigl(C\,N_{1,[s,T]}(\widetilde\omega)\Bigr),
\end{equation}
whence \(\bigl|Q^{\varepsilon}\bigr|\lesssim\exp\bigl(C\,N_{1,[s,T]}(\widetilde\omega)\bigr)\).

\medskip
\noindent\emph{The exponential.} By the mean value inequality
applied to \(x\mapsto e^{x}\),
\begin{equation}
\label{eq:dom-exp}
  \left|\frac{e^{I^{\varepsilon}_{s,T}}-e^{I^{\mathbf w}_{s,T}}}{\varepsilon}\right|
  \leq e^{\,\bigl|I^{\varepsilon}_{s,T}\bigr|+\bigl|I^{\mathbf w}_{s,T}\bigr|}\,\bigl|Q^{\varepsilon}\bigr|,
\end{equation}
with
\[
  \bigl|I^{\varepsilon}_{s,T}\bigr|
  \leq\left|\int_s^{T}c\bigl(X^{\varepsilon}_r\bigr)\mathrm dr\right|
   +\left|\sum_{j=1}^{n}\int_s^{T}\gamma_j\bigl(X^{\varepsilon}_r\bigr)\,\mathrm d\mathbf w^{\varepsilon,j}_r\right|
  \lesssim1+N_{1,[s,T]}(\widetilde\omega),
\]
and similarly \(\bigl|I^{\mathbf w}_{s,T}\bigr|\lesssim1+N_{1,[s,T]}(\widetilde\omega)\).

\medskip
\noindent\emph{Conclusion.} Combining \eqref{eq:dom-g}, \eqref{eq:dom-Q},
\eqref{eq:dom-recombinaison} and \eqref{eq:dom-exp}, and since \(g\) is bounded,
\[
  \bigl|A^{\varepsilon}_{s,x,\mathbf w}\bigr|
  \lesssim\exp\Bigl(C\,N_{1,[s,T]}(\widetilde\omega)\Bigr).
  \qedhere
\]
\end{proof}

\begin{proposition}[Directional derivative of the Feynman--Kac functional]
\label{prop:dervu}
Let \(h=(h^1,\dots,h^n)\in\mathcal H\) be a Cameron--Martin direction. For \(\varepsilon\in\R\), set
\(\mathbf w^\varepsilon:=T_{\varepsilon h}\mathbf w\) (Remark~\ref{rem:translation}),
\(X_t^\varepsilon:=X_t^{s,x,\mathbf w^\varepsilon}\) and
\(X_t:=X_t^{s,x,\mathbf w}\). Then the map
\(\varepsilon\mapsto u(s,x;\mathbf w^\varepsilon)\) is differentiable at \(\varepsilon=0\), and its
derivative in the direction \(h\) is given by
\begin{equation*}
  D_hu(s,x;\mathbf w)
  =\E_B\!\left[e^{I_{s,T}^{\mathbf w}}
    \Bigl(Dg(X_T)\cdot Z_T^h+g(X_T)\,D_hI_{s,T}^{\mathbf w}\Bigr)\right],
\end{equation*}
where \(Z^h\) is the Cameron--Martin derivative of the characteristic
(Proposition~\ref{prop:dervcar}), and
\begin{equation*}
  D_hI_{s,T}^{\mathbf w}
  =\int_s^T Dc(X_r)\cdot Z_r^h\,dr
   +\sum_{j=1}^n\int_s^T D\gamma_j(X_r)\cdot Z_r^h\,d\mathbf w_r^j
   +\sum_{j=1}^n\int_s^T\gamma_j(X_r)\,dh_r^j .
\end{equation*}
\end{proposition}

\begin{proof}
We write
\(u(s,x;\mathbf w^\varepsilon)=\E_B\bigl[g(X_T^\varepsilon)e^{I_{s,T}^\varepsilon}\bigr]\)
and \(u(s,x;\mathbf w)=\E_B\bigl[g(X_T)e^{I_{s,T}^{\mathbf w}}\bigr]\). Thus
\[
  \frac{u(s,x;\mathbf w^\varepsilon)-u(s,x;\mathbf w)}{\varepsilon}
  =\E_B\bigl[A_{s,x,\mathbf w}^\varepsilon\bigr],
  \qquad
  A_{s,x,\mathbf w}^\varepsilon
  :=\frac{g(X_T^\varepsilon)-g(X_T)}{\varepsilon}e^{I_{s,T}^\varepsilon}
    +g(X_T)\frac{e^{I_{s,T}^\varepsilon}-e^{I_{s,T}^{\mathbf w}}}{\varepsilon}.
\]
The proof splits into two steps, which correspond to the two hypotheses of the
dominated convergence theorem.

\medskip\noindent\textbf{Step 1 (pointwise convergence).}
Since \(g\in C_b^1\),
\[
  \frac{g(X_T^\varepsilon)-g(X_T)}{\varepsilon}
  =\int_0^1 Dg\bigl(X_T+\theta(X_T^\varepsilon-X_T)\bigr)Y_T^\varepsilon\,d\theta
  \xrightarrow[\varepsilon\to0]{}Dg(X_T)Z_T^h ,
\]
and, similarly, for \(c\) and \(\gamma_j\),
\[
  \frac{c(X_r^\varepsilon)-c(X_r)}{\varepsilon}\xrightarrow[\varepsilon\to0]{}Dc(X_r)Z_r^h,
  \qquad
  \frac{\gamma_j(X_r^\varepsilon)-\gamma_j(X_r)}{\varepsilon}\xrightarrow[\varepsilon\to0]{}D\gamma_j(X_r)\cdot Z_r^h .
\]
By continuity of the rough integral,
\[
\begin{aligned}
  \frac{I_{s,T}^\varepsilon-I_{s,T}^{\mathbf w}}{\varepsilon}
  &=\int_s^T\frac{c(X_r^\varepsilon)-c(X_r)}{\varepsilon}\,dr
    +\sum_{j=1}^n\int_s^T\frac{\gamma_j(X_r^\varepsilon)-\gamma_j(X_r)}{\varepsilon}\,d\mathbf w_r^j
    +\sum_{j=1}^n\int_s^T\gamma_j(X_r^\varepsilon)\,dh_r^j\\
  &\xrightarrow[\varepsilon\to0]{}
    \int_s^T Dc(X_r)Z_r^h\,dr
    +\sum_{j=1}^n\int_s^T D\gamma_j(X_r)Z_r^h\,d\mathbf w_r^j
    +\sum_{j=1}^n\int_s^T\gamma_j(X_r)\,dh_r^j
  =D_hI_{s,T}^{\mathbf w}.
\end{aligned}
\]
By the mean value theorem, there exists \(\theta_\varepsilon\in(0,1)\) such
that
\[
  \frac{e^{I_{s,T}^\varepsilon}-e^{I_{s,T}^{\mathbf w}}}{\varepsilon}
  =e^{\,I_{s,T}^{\mathbf w}+\theta_\varepsilon(I_{s,T}^\varepsilon-I_{s,T}^{\mathbf w})}
   \cdot\frac{I_{s,T}^\varepsilon-I_{s,T}^{\mathbf w}}{\varepsilon}
  \xrightarrow[\varepsilon\to0]{}e^{I_{s,T}^{\mathbf w}}D_hI_{s,T}^{\mathbf w}.
\]
We deduce the pointwise convergence
\[
  A_{s,x,\mathbf w}^\varepsilon
  \xrightarrow[\varepsilon\to0]{}
  e^{I_{s,T}^{\mathbf w}}\Bigl(Dg(X_T)Z_T^h+g(X_T)D_hI_{s,T}^{\mathbf w}\Bigr).
\]

\medskip\noindent\textbf{Step 2 (domination).}
By Lemma~\ref{lem:domination-A},
\(
  \bigl|A_{s,x,\mathbf w}^\varepsilon\bigr|
  \lesssim\exp\bigl(CN_{1,[s,T]}(\widetilde\omega)\bigr)
\),
which is integrable by Proposition~\ref{prop:integrabilite-omega-tilde}.
The result follows by dominated convergence.
\end{proof}
\section{Integrability of the Malliavin derivative}
\label{sec:integra}
In this section we study the integrability of the directional Malliavin
derivative of the functional \(u(s,x;\mathbf W)\) with respect to the outer
random rough path \(\mathbf W\): for every direction
\(h\in\mathcal H_{\mathbf W}\), we show that
\[
  D_hu(s,x;\mathbf W)\in L^q(\Omega_{\mathbf W}),\qquad q\geq1 .
\]

\medskip
\noindent\textbf{Organisation of the section.}
Corollary~\ref{cor:GRR-controle} gives the Kolmogorov--GRR criterion in
\(q\)-variation with respect to a control, with a constant independent of the
order of the moment; we apply it to Brownian motion
(Lemma~\ref{lem:moment-increments-B}, Corollary~\ref{cor:moments-B-pvar}).
Lemma~\ref{lem:controle-terme-mixte} establishes the \emph{local} exponential
integrability of \(N_{1}(\omega_{\mathrm{mix}})\), uniformly in \(\mathbf w\), and
Corollary~\ref{cor:globalisation-omega-mix} globalises it to \([s,T]\) by
cutting along the deterministic greedy partition of \(\omega_{0}\).
Proposition~\ref{prop:integrabilite-omega-tilde} glues together the blocks of
\(\widetilde\omega\), and Proposition~\ref{prop:integrabilite-Dhu} concludes.

\begin{remark*}
\label{rem:constante-universelle}
To keep the notation light, \(C\) always denotes a universal constant, whose
value may change from line to line, but which does not affect the proofs.
\end{remark*}

\begin{corollary}[{\cite[Corollary~54]{FrizVictoir2007gauss}}]
\label{cor:GRR-controle}
Let \(\omega\) be a control on \(I\), \(A=(A_{u,v})_{u\leq v}\) continuous,
\(r\geq1\) and \(\tfrac1q\in\bigl[0,\tfrac1r\bigr)\). There exist
\(m_{0}=\tfrac12\bigl(\tfrac1r-\tfrac1q\bigr)^{-1}\) and \(C=C(r,q)\),
\emph{independent of \(m\) and \(M\)}, such that for all \(m\geq m_{0}\) and
\(M>0\),
\[
  \bigl(\mathbb E\bigl[|A_{u,v}|^{m}\bigr]\bigr)^{1/m}\leq M\,\omega(u,v)^{1/r},
  \quad u\leq v\ \text{in }I
  \qquad\Longrightarrow\qquad
  \Bigl(\mathbb E\Bigl[\|A\|^{m}_{q\text{-var};I}\Bigr]\Bigr)^{1/m}
  \leq C\,M\,\omega(I)^{1/r}.
\]
\end{corollary}

\begin{remark*}
There are two differences with the original statement, both contained in its
proof.
\emph{(i)} The factor \(\omega(I)^{1/r}\) is absorbed there by the
normalisation \(\omega(I)=1\), ``at the price of replacing \(M\) by
\(M\omega(0,1)^{1/r}\)''.
\end{remark*}

\begin{lemma}
\label{lem:moment-increments-B}
For every \(m\geq1\) and all \(u\leq v\),
\[
  \bigl\|\,|B_{u,v}|\,\bigr\|_{L^{m}(\mathbb P)}\ \leq\ \sqrt{2d}\,\sqrt m\,(v-u)^{1/2}.
\]
\end{lemma}

\begin{proof}
Since \(B_{u,v}\sim\mathcal N\bigl(0,(v-u)I_{d}\bigr)\), we have
\(|B_{u,v}|\overset{d}{=}(v-u)^{1/2}|G|\) with \(G\sim\mathcal N(0,I_{d})\).
For \(m\geq2\), the triangle inequality in \(L^{m/2}\) gives
\[
  \bigl\||G|\bigr\|_{L^{m}}^{2}=\bigl\||G|^{2}\bigr\|_{L^{m/2}}
  \leq\sum_{i=1}^{d}\bigl\|G_{i}^{2}\bigr\|_{L^{m/2}}=d\,\|G_{1}\|_{L^{m}}^{2}.
\]
Moreover, \(x^{m/2}\leq(2m)^{m/2}e^{-m/2}e^{x/4}\) for \(x\geq0\)
(maximisation of \(x\mapsto x^{a}e^{-x}\)), whence, since
\(\mathbb E\bigl[e^{G_{1}^{2}/4}\bigr]=\sqrt2\),
\[
  \mathbb E|G_{1}|^{m}\leq\sqrt2\,(2m/e)^{m/2},
  \qquad\text{that is,}\qquad
  \|G_{1}\|_{L^{m}}\leq\sqrt{2m}.
\]
The case \(m\in[1,2)\) follows from \(\|\cdot\|_{L^{m}}\leq\|\cdot\|_{L^{2}}\).
\end{proof}

\begin{corollary}
\label{cor:moments-B-pvar}
Let \(B\) be a standard \(d\)-dimensional Brownian motion.
There exists \(C=C(p,d)\) such that, for all \(u\leq v\) and every \(k\geq1\),
\begin{equation}
\label{eq:moments-B-pvar}
  \Bigl(\mathbb E_{B}\Bigl[\|B\|^{kp}_{p\text{-var};[u,v]}\Bigr]\Bigr)^{1/k}
  \ \leq\ C(p,d)\,k^{p/2}\,(v-u)^{p/2}.
\end{equation}
\end{corollary}

\begin{proof}
We apply Corollary~\ref{cor:GRR-controle} with \(\omega(u,v)=v-u\),
\(1/r=1/2\) and \(q=p\), so that \(1/q\in\bigl[0,\tfrac12\bigr)\), for which
\(m_{0}=\tfrac12\bigl(\tfrac12-\tfrac1p\bigr)^{-1}=\tfrac{p}{p-2}\).
By Lemma~\ref{lem:moment-increments-B}, for \(m\geq m_0\),
\[
  \Bigl\|\,\|B\|_{p\text{-var};[u,v]}\Bigr\|_{L^{m}}
  \ \leq\ C(p)\,\sqrt{2d}\,\sqrt m\,(v-u)^{1/2}.
\]
With \(m=kp\), raising to the power \(p\),
\[
  \Bigl(\mathbb E_{B}\Bigl[\|B\|^{kp}_{p\text{-var};[u,v]}\Bigr]\Bigr)^{1/k}
  =\Bigl\|\,\|B\|_{p\text{-var};[u,v]}\Bigr\|^{p}_{L^{kp}}
  \leq C(p)^{p}\,(2d\,kp)^{p/2}\,(v-u)^{p/2},
\]
which is \eqref{eq:moments-B-pvar}. If \(kp<m_{0}\), the monotonicity of
\(m\mapsto\|\cdot\|_{L^{m}}\) and \(k^{p/2}\geq1\) allow us to conclude from
the case \(m=m_{0}\).
\end{proof}

\begin{lemma}[Control of the mixed term]
\label{lem:controle-terme-mixte}
Let \((\Omega_B,\mathcal F_B,\mathbb P_B)\) be a probability space carrying a
Brownian motion \(B\) with values in \(\R^{d}\), endowed with its Stratonovich
lift \(\mathbf B=(B,\mathbb B)\). Fix a \emph{deterministic} geometric rough path
\[
  \mathbf w=(w,\mathbb W)\in\mathcal C^{p\text{-var}}\bigl([s,T],\R^{d}\bigr),
\]
and consider the joint rough path \(\mathbf Z=(Z,\ZZ)\), \(Z=(B,w)\),
whose second level is written in block form as
\begin{equation*}
  \ZZ=
  \begin{pmatrix}
    \mathbb B & \ZZ^{B,w}\\[2pt]
    \ZZ^{w,B} & \mathbb W
  \end{pmatrix}.
\end{equation*}
For \(s\leq u<v\leq T\), set
\begin{align}
\label{eq:def-omega-mix}
  \omega_{\mathrm{mix}}(u,v)
  &:=\bigl\|\ZZ^{B,w}\bigr\|^{p/2}_{\frac p2\text{-var};[u,v]}
    +\bigl\|\ZZ^{w,B}\bigr\|^{p/2}_{\frac p2\text{-var};[u,v]},\\[4pt]
  \omega_{0}(u,v)
  &:=\|w\|^{p}_{p\text{-var};[u,v]}+(v-u). \nonumber
\end{align}
Then \(\omega_{\mathrm{mix}}\) and \(\omega_{0}\) are controls, and for every
\(\lambda>0\) there exist two constants \(C_{\lambda}>0\) and
\(C'_{\lambda}>0\), depending only on \(\lambda\), \(p\) and \(d\) (in
particular independent of the deterministic rough path
\(\mathbf w=(w,\mathbb W)\)), such that
\begin{equation}
\label{eq:conclusion-lemme-mixte}
  \omega_{0}(u,v)\leq C_{\lambda}
  \qquad\Longrightarrow\qquad
  \E_B\Bigl[\exp\bigl(\lambda\,N_{1,[u,v]}(\omega_{\mathrm{mix}})\bigr)\Bigr]
  \leq C'_{\lambda}.
\end{equation}
\end{lemma}

\begin{proof}
Throughout the proof, \(C\) denotes a constant depending only on \(p\) and
\(d\), which may change from line to line.

\medskip\noindent\textbf{Step 1 (moments of \(\ZZ^{w,B}_{u,v}\)).}
For \(u<v\) in \([s,T]\), the cross block is
\[
  \ZZ^{w,B}_{u,v}:=\int_{u}^{v}w_{u,r}\otimes\mathrm dB_{r}.
\]
By the Burkholder--Davis--Gundy inequality, there exists \(C>0\) such that,
for every \(k\geq2\),
\[
  \Bigl(\E_B\bigl[\bigl|\ZZ^{w,B}_{u,v}\bigr|^{k}\bigr]\Bigr)^{1/k}
  \leq C\sqrt k\left(\int_{u}^{v}|w_{u,r}|^{2}\,\mathrm dr\right)^{1/2}
  \leq C\sqrt k\,\|w\|_{p\text{-var};[u,v]}\,|v-u|^{1/2}.
\]
Setting \(\theta:=\frac1p+\frac12\), we obtain
\begin{equation*}
  \Bigl(\E_B\bigl[\bigl|\ZZ^{w,B}_{u,v}\bigr|^{k}\bigr]\Bigr)^{1/k}
  \leq C\,k^{1/2}\,\omega_{0}(u,v)^{\theta},
  \qquad k\geq1,\quad s\leq u\leq v\leq T .
\end{equation*}

\medskip\noindent\textbf{Step 2 (\(\tfrac p2\)-variation of \(\ZZ^{w,B}\)).}
We apply Corollary~\ref{cor:GRR-controle} in \(\tfrac p2\)-variation, that is,
with \(1/r=\theta\) and \(q=\tfrac p2\), for which
\[
  m_{0}=\frac12\Bigl(\theta-\frac2p\Bigr)^{-1}
       =\frac12\Bigl(\frac12-\frac1p\Bigr)^{-1}
       =\frac{p}{p-2}.
\]
For each \(m\geq m_{0}\), we take \(m=k\tfrac p2\); the constraint
\(m\geq m_{0}\) reads \(k\geq\tfrac{2}{p-2}\), and raising to the power
\(p/2\), we get
\begin{equation*}
  \Bigl(\mathbb E_{B}\Bigl[\bigl\|\mathbb Z^{w,B}\bigr\|^{k\frac p2}_{\frac p2\text{-var};[u,v]}\Bigr]\Bigr)^{1/k}
  \leq C\,k^{\frac p4}\,\omega_{0}(u,v)^{\frac{p\theta}{2}},
  \qquad k\geq\frac{2}{p-2}.
\end{equation*}
For \(k<k_{0}:=\dfrac{2}{p-2}\), by the monotonicity of
\(m\mapsto\|\cdot\|_{L^{m}}\),
\begin{align*}
  \Bigl(\mathbb E_{B}\Bigl[\bigl\|\mathbb Z^{w,B}\bigr\|^{k\frac p2}_{\frac p2\text{-var};[u,v]}\Bigr]\Bigr)^{1/k}
  &=\Bigl(\bigl\|\,\|\mathbb Z^{w,B}\|_{\frac p2\text{-var};[u,v]}\bigr\|_{L^{k\frac p2}}\Bigr)^{\frac p2}
  \leq\Bigl(\mathbb E_{B}\Bigl[\bigl\|\mathbb Z^{w,B}\bigr\|^{k_{0}\frac p2}_{\frac p2\text{-var};[u,v]}\Bigr]\Bigr)^{1/k_{0}}\\
  &\leq C\,k_{0}^{\,p/4}\;\omega_{0}(u,v)^{\frac{p\theta}{2}} .
\end{align*}

\medskip\noindent\textbf{Step 3 (exponential integrability for \(\ZZ^{w,B}\)).}
Set
\(
  \overline\omega(u,v):=\bigl\|\mathbb Z^{w,B}\bigr\|^{p/2}_{\frac p2\text{-var};[u,v]},
\)
which is a control. Moreover,
\[
  N_{1,[u,v]}(\overline\omega)\ \leq\ \overline\omega(u,v)
  =\bigl\|\mathbb Z^{w,B}\bigr\|^{p/2}_{\frac p2\text{-var};[u,v]} .
\]
By Step~2, for every \(k\geq1\),
\begin{equation}
\label{eq:moments-N1}
  \mathbb E_{B}\Bigl[\bigl(N_{1,[u,v]}(\overline\omega)\bigr)^{k}\Bigr]
  \ \leq\ \mathbb E_{B}\Bigl[\bigl\|\mathbb Z^{w,B}\bigr\|^{k\frac p2}_{\frac p2\text{-var};[u,v]}\Bigr]
  \ \leq\ C^{k}\,k^{\frac{kp}{4}}\,\omega_{0}(u,v)^{\frac{p+2}{4}k},
\end{equation}
where the case \(k<k_{0}\) is covered up to enlarging \(C\).

Expanding the exponential and inserting \eqref{eq:moments-N1},
\[
  \mathbb E_{B}\Bigl[\exp\bigl(\lambda N_{1,[u,v]}(\overline\omega)\bigr)\Bigr]
  =\sum_{k=0}^{\infty}\frac{\lambda^{k}}{k!}\,
   \mathbb E_{B}\Bigl[\bigl(N_{1,[u,v]}(\overline\omega)\bigr)^{k}\Bigr]
  \leq\sum_{k=0}^{\infty}\frac{(C\lambda)^{k}}{k!}\,k^{\frac{kp}{4}}\,
   \omega_{0}(u,v)^{\frac{p+2}{4}k}.
\]
By Stirling's formula,
\[
  \frac{k^{k\frac p4}}{k!}
  \ \underset{k\to\infty}{\sim}\
  \frac{e^{k}\,k^{k\frac p4}}{\sqrt{2\pi k}\;k^{k}}
  \ =\ \frac{e^{k}\,k^{k\left(\frac p4-1\right)}}{\sqrt{2\pi k}} .
\]
Hence, since \(1-\frac p4>0\) (because \(p<4\)),
\[
  \frac{k^{\frac{kp}{4}}}{k!}\ \leq\ Ce^{k}.
\]
Consequently,
\[
  \mathbb E_{B}\Bigl[\exp\bigl(\lambda N_{1,[u,v]}(\overline\omega)\bigr)\Bigr]
  \ \leq\ C\sum_{k=0}^{\infty}
  \Bigl(C\,e\,\lambda\,\omega_{0}(u,v)^{\frac{p+2}{4}}\Bigr)^{k}.
\]
We then choose \(u,v\) such that
\(C\,e\,\lambda\,\omega_{0}(u,v)^{\frac{p+2}{4}}\leq\tfrac12\), that is,
\[
  \omega_{0}(u,v)\ \leq\ C_{\lambda}:=\bigl(2Ce\lambda\bigr)^{-\frac{4}{p+2}} .
\]
We deduce that
\begin{equation*}
  \omega_{0}(u,v)\leq C_{\lambda}
  \qquad\Longrightarrow\qquad
  \mathbb E_{B}\Bigl[\exp\bigl(\lambda N_{1,[u,v]}(\overline\omega)\bigr)\Bigr]
  \ \leq\ \sum_{k=0}^{\infty}2^{-k}C=2C=:C'_{\lambda}.
\end{equation*}

\medskip\noindent\textbf{Step 4 (the block \(\ZZ^{B,w}\)).}
Since the rough path \(\mathbf Z\) is geometric, the relation
\(\ZZ+\ZZ^{\top}=Z\otimes Z\) holds, hence
\begin{equation*}
  \ZZ^{B,w}_{u,v}+\bigl(\ZZ^{w,B}_{u,v}\bigr)^{\top}=B_{u,v}\otimes w_{u,v},
  \qquad\text{that is,}\qquad
  \ZZ^{B,w}_{u,v}=B_{u,v}\otimes w_{u,v}-\bigl(\ZZ^{w,B}_{u,v}\bigr)^{\top}.
\end{equation*}
The triangle inequality for the \(\tfrac p2\)-variation gives
\[
  \bigl\|\ZZ^{B,w}\bigr\|_{\frac p2\text{-var};[u,v]}
  \leq\bigl\|\ZZ^{w,B}\bigr\|_{\frac p2\text{-var};[u,v]}
     +\bigl\|B\otimes w\bigr\|_{\frac p2\text{-var};[u,v]} .
\]
For the second term, the Cauchy--Schwarz inequality gives
\[
  \bigl\|B\otimes w\bigr\|_{\frac p2\text{-var};[u,v]}
  \leq\|B\|_{p\text{-var};[u,v]}\,\|w\|_{p\text{-var};[u,v]} .
\]
Raising to the power \(k\tfrac p2\) and using
\((x+y)^{m}\leq2^{m-1}(x^{m}+y^{m})\) with \(m=k\tfrac p2\geq1\),
\[
  \bigl\|\ZZ^{B,w}\bigr\|^{k\frac p2}_{\frac p2\text{-var};[u,v]}
  \leq2^{\frac{kp}2-1}\left(
      \bigl\|\ZZ^{w,B}\bigr\|^{k\frac p2}_{\frac p2\text{-var};[u,v]}
     +\|w\|^{k\frac p2}_{p\text{-var};[u,v]}\,
      \|B\|^{k\frac p2}_{p\text{-var};[u,v]}\right).
\]
Taking expectations, \(w\) being deterministic, we get
\begin{equation*}
  \E_B\Bigl[\bigl\|\ZZ^{B,w}\bigr\|^{k\frac p2}_{\frac p2\text{-var};[u,v]}\Bigr]
  \leq2^{\frac{kp}2-1}\Bigl(
      \underbrace{\E_B\bigl[\|\ZZ^{w,B}\|^{k\frac p2}_{\frac p2\text{-var};[u,v]}\bigr]}_{=:A_k}
     +\|w\|^{k\frac p2}_{p\text{-var};[u,v]}\,
      \underbrace{\E_B\bigl[\|B\|^{k\frac p2}_{p\text{-var};[u,v]}\bigr]}_{=:B_k}\Bigr).
\end{equation*}
We estimate the factors. By Step~2,
\[
  A_k\leq\Bigl(C\,k^{p/4}\,\omega_{0}(u,v)^{\frac{p+2}4}\Bigr)^{k}.
\]
By Corollary~\ref{cor:moments-B-pvar},
\[
  \Bigl(\mathbb E_{B}\Bigl[\|B\|^{k\frac p2}_{p\text{-var};[u,v]}\Bigr]\Bigr)^{1/k}
  \ \leq\ C\,k^{p/4}\,(v-u)^{p/4}.
\]
Moreover,
\[
  \|w\|^{p/2}_{p\text{-var};[u,v]}\leq\omega_{0}(u,v)^{1/2},
  \qquad
  (v-u)^{p/4}\leq\omega_{0}(u,v)^{p/4}.
\]
Taking the product,
\[
  \|w\|^{k\frac p2}_{p\text{-var};[u,v]}\;B_{k}
  \ \leq\ C^{k}\,\omega_{0}(u,v)^{\frac k2}\,k^{\frac{kp}{4}}\,\omega_{0}(u,v)^{\frac{kp}{4}}
  \ \leq\ k^{k\frac p4}\Bigl(C\,\omega_{0}(u,v)^{\frac{p+2}{4}}\Bigr)^{k}.
\]
We deduce that
\[
  \mathbb E_{B}\Bigl[\bigl\|\mathbb Z^{B,w}\bigr\|^{k\frac p2}_{\frac p2\text{-var};[u,v]}\Bigr]
  \ \leq\ 2^{\frac{kp}{2}}\,C^{k}\,k^{k\frac p4}\,\omega_{0}(u,v)^{\frac{p+2}{4}k}
  \ \leq\ \Bigl(C\,\omega_{0}(u,v)^{\frac{p+2}{4}}\Bigr)^{k}\,k^{k\frac p4}.
\]
Therefore, by the same argument as in Step~3,
\[
  \forall\lambda>0,\ \exists\,C_{\lambda}>0,\ \exists\,C'_{\lambda}>0:\qquad
  \omega_{0}(u,v)\leq C_{\lambda}
  \ \Longrightarrow\
  \mathbb E_{B}\Bigl[\exp\Bigl(\lambda\,N_{1,[u,v]}\bigl(\|\mathbb Z^{B,w}\|^{\frac p2}_{\frac p2\text{-var}}\bigr)\Bigr)\Bigr]
  \ <\ C'_{\lambda}.
\]

\medskip\noindent\textbf{Step 5 (gluing the two blocks).}
By definition \eqref{eq:def-omega-mix}, \(\omega_{\mathrm{mix}}\) is the sum of
the two controls \(\|\ZZ^{B,w}\|^{p/2}_{\frac p2\text{-var}}\) and
\(\|\ZZ^{w,B}\|^{p/2}_{\frac p2\text{-var}}\). Lemma~\ref{lem:N-somme-controles}
gives
\begin{equation*}
  N_{1,[u,v]}(\omega_{\mathrm{mix}})
  \leq2N_{1,[u,v]}\bigl(\|\ZZ^{B,w}\|^{p/2}_{\frac p2\text{-var}}\bigr)
     +2N_{1,[u,v]}\bigl(\|\ZZ^{w,B}\|^{p/2}_{\frac p2\text{-var}}\bigr)+2 .
\end{equation*}
Multiplying by \(\lambda\), exponentiating and then applying the
Cauchy--Schwarz inequality,
\begin{align*}
  \E_B\Bigl[\exp\bigl(\lambda N_{1,[u,v]}(\omega_{\mathrm{mix}})\bigr)\Bigr]
  &\leq e^{2\lambda}\,
    \E_B\Bigl[
      e^{2\lambda N_{1,[u,v]}(\|\ZZ^{B,w}\|^{p/2})}\,
      e^{2\lambda N_{1,[u,v]}(\|\ZZ^{w,B}\|^{p/2})}\Bigr]\\
  &\leq e^{2\lambda}
    \Bigl(\E_B\bigl[e^{4\lambda N_{1,[u,v]}(\|\ZZ^{B,w}\|^{p/2})}\bigr]\Bigr)^{1/2}
    \Bigl(\E_B\bigl[e^{4\lambda N_{1,[u,v]}(\|\ZZ^{w,B}\|^{p/2})}\bigr]\Bigr)^{1/2}.
\end{align*}
Hence, by Steps~3 and~4 applied with \(4\lambda\) in place of \(\lambda\), the
condition \(\omega_{0}(u,v)\leq C_{\lambda}\) implies
\[
  \E_B\bigl[\exp\bigl(\lambda N_{1,[u,v]}(\omega_{\mathrm{mix}})\bigr)\bigr]\leq C'_{\lambda},
\]
which is \eqref{eq:conclusion-lemme-mixte}. All the constants above depend only
on \(\lambda\), \(p\) and \(d\): the rough path \(\mathbf w\) enters only through
\(\omega_{0}\), and its second level \(\mathbb W\) does not enter at all.
\end{proof}

\begin{corollary}[Globalisation]
\label{cor:globalisation-omega-mix}
Let \(\mathbf w=(w,\mathbb W)\) be as in Lemma~\ref{lem:controle-terme-mixte},
and set \(\omega_{\mathbf W}(u,v):=\vvvert\mathbf w\vvvert^{p}_{p\text{-var};[u,v]}\)
(the control of the realisation \(\mathbf W=\mathbf w\)).
For every \(\lambda>0\) there exists \(C'_{\lambda}>0\), depending only on
\(\lambda\), \(p\), \(d\) and \(T-s\), such that
\begin{equation}
\label{eq:conclusion-corollaire}
  \E_B\Bigl[\exp\bigl(\lambda\,N_{1,[s,T]}(\omega_{\mathrm{mix}})\bigr)\Bigr]
  \;\leq\;
  \exp\Bigl(C'_{\lambda}\bigl(N_{1,[s,T]}(\omega_{\mathbf W})+1\bigr)\Bigr).
\end{equation}
\end{corollary}

\begin{proof}
Fix \(\lambda>0\) and let \(C_{\lambda}>0\) be the constant given by
Lemma~\ref{lem:controle-terme-mixte}, which we may assume \(\leq1\).

\medskip\noindent\textbf{Step 1 (a deterministic partition adapted to \(\omega_{0}\)).}
Set
\[
  N:=N_{C_{\lambda},[s,T]}(\omega_{0}),
  \qquad
  \omega_{0}(u,v)=\|w\|^{p}_{p\text{-var};[u,v]}+(v-u),
\]
and let
\begin{equation}
\label{eq:partition-gloutonne-F}
  s=z_{0}<z_{1}<\cdots<z_{N}<z_{N+1}=T
\end{equation}
be the greedy partition of \(\omega_{0}\) on \([s,T]\) at resolution
\(C_{\lambda}\), so that
\begin{equation}
\label{eq:blocs-admissibles}
  \omega_{0}(z_{i},z_{i+1})\leq C_{\lambda},
  \qquad i=0,\dots,N .
\end{equation}

\medskip\noindent\textbf{Step 2 (independence of the Brownian increments).}
For \(z_{i}\leq u\leq v\leq z_{i+1}\),
\[
  \ZZ^{w,B}_{u,v}=\int_{u}^{v}w_{u,r}\otimes\mathrm dB_{r},
  \qquad
  \ZZ^{B,w}_{u,v}=B_{u,v}\otimes w_{u,v}-\bigl(\ZZ^{w,B}_{u,v}\bigr)^{\top},
\]
and \(w\) is deterministic: the random variable
\(N_{1,[z_{i},z_{i+1}]}(\omega_{\mathrm{mix}})\) is therefore
\(\sigma\bigl(B_{r}-B_{z_{i}}:\ r\in[z_{i},z_{i+1}]\bigr)\)-measurable. Since the
blocks of \eqref{eq:partition-gloutonne-F} are deterministic and disjoint, these
\(N+1\) variables are \emph{independent}, whence
\begin{equation}
\label{eq:produit-esperances}
  \E_B\left[\prod_{i=0}^{N}
    \exp\bigl(\lambda N_{1,[z_{i},z_{i+1}]}(\omega_{\mathrm{mix}})\bigr)\right]
  =\prod_{i=0}^{N}
    \E_B\Bigl[\exp\bigl(\lambda N_{1,[z_{i},z_{i+1}]}(\omega_{\mathrm{mix}})\bigr)\Bigr].
\end{equation}

\medskip\noindent\textbf{Step 3 (the local lemma on each block).}
By \eqref{eq:blocs-admissibles}, Lemma~\ref{lem:controle-terme-mixte} applies
on each \([z_{i},z_{i+1}]\) and gives
\[
  \E_B\Bigl[\exp\bigl(\lambda N_{1,[z_{i},z_{i+1}]}(\omega_{\mathrm{mix}})\bigr)\Bigr]
  \leq C'_{\lambda,\mathrm{loc}},
  \qquad i=0,\dots,N,
\]
where \(C'_{\lambda,\mathrm{loc}}\) denotes the constant of the local lemma,
which we may assume \(\geq1\). Together with \eqref{eq:produit-esperances},
\begin{equation}
\label{eq:produit-borne}
  \E_B\left[\prod_{i=0}^{N}
    \exp\bigl(\lambda N_{1,[z_{i},z_{i+1}]}(\omega_{\mathrm{mix}})\bigr)\right]
  \leq\bigl(C'_{\lambda,\mathrm{loc}}\bigr)^{N+1}.
\end{equation}

\medskip\noindent\textbf{Step 4 (gluing \(N_{1}\) along the partition).}
Lemma~\ref{lem:concatenation-N}, namely
\(N_{1,[a,c]}(\omega)\leq N_{1,[a,b]}(\omega)+N_{1,[b,c]}(\omega)+1\), iterated
over the \(N\) interior cutting points \(z_{1},\dots,z_{N}\), gives
\begin{equation}
\label{eq:sousadditivite-iteree}
  N_{1,[s,T]}(\omega_{\mathrm{mix}})
  \leq\sum_{i=0}^{N}N_{1,[z_{i},z_{i+1}]}(\omega_{\mathrm{mix}})+N .
\end{equation}

\medskip\noindent\textbf{Step 5 (probabilistic conclusion).}
Exponentiating \eqref{eq:sousadditivite-iteree} and then inserting
\eqref{eq:produit-borne},
\begin{align}
  \E_B\Bigl[\exp\bigl(\lambda N_{1,[s,T]}(\omega_{\mathrm{mix}})\bigr)\Bigr]
  &\leq e^{\lambda N}\,
   \E_B\left[\prod_{i=0}^{N}
     \exp\bigl(\lambda N_{1,[z_{i},z_{i+1}]}(\omega_{\mathrm{mix}})\bigr)\right]
   \notag\\
  &\leq e^{\lambda N}\bigl(C'_{\lambda,\mathrm{loc}}\bigr)^{N+1}
   =C'_{\lambda,\mathrm{loc}}\,
    \exp\Bigl(\bigl(\lambda+\log C'_{\lambda,\mathrm{loc}}\bigr)N\Bigr). \label{eq:conclusion-etape5}
\end{align}

\medskip\noindent\textbf{Step 6 (bounding \(N\) by \(N_{1,[s,T]}(\omega_{\mathbf W})\)).}
Write \(\omega_{0}=\omega_{w}+\mathrm{Leb}\) with
\(\omega_{w}(u,v):=\|w\|^{p}_{p\text{-var};[u,v]}\) and
\(\mathrm{Leb}(u,v):=v-u\). We obtain by using \ref{lem:N-somme-controles}:
\begin{equation}
\label{eq:N-decompose}
  N=N_{C_{\lambda},[s,T]}(\omega_{0})
  \leq N_{C_{\lambda}/2,[s,T]}(\omega_{w})
      +N_{C_{\lambda}/2,[s,T]}(\mathrm{Leb})+2.
\end{equation}
The second term is explicit:
\begin{equation*}
  N_{C_{\lambda}/2,[s,T]}(\mathrm{Leb})\leq\frac{2(T-s)}{C_{\lambda}} .
\end{equation*}
For the first one, by Lemma~\ref{lem:w1vsw2}, \(\omega_{w}\leq\omega_{\mathbf W}\)
implies \(N_{\alpha}(\omega_{w})\leq N_{\alpha}(\omega_{\mathbf W})\) for every
\(\alpha>0\); then Lemma~\ref{lem:N-change-resolution},
\(N_{\alpha,[s,t]}(\omega)\leq\frac{\beta}{\alpha}\bigl(2N_{\beta,[s,t]}(\omega)+1\bigr)\)
for \(0<\alpha\leq\beta\), applied with \(\alpha=C_{\lambda}/2\) and
\(\beta=1\), gives
\begin{equation}
\label{eq:N-w-vers-N-W}
  N_{C_{\lambda}/2,[s,T]}(\omega_{w})
  \leq N_{C_{\lambda}/2,[s,T]}(\omega_{\mathbf W})
  \leq\frac{2}{C_{\lambda}}\Bigl(2N_{1,[s,T]}(\omega_{\mathbf W})+1\Bigr).
\end{equation}
Combining \eqref{eq:N-decompose}--\eqref{eq:N-w-vers-N-W},
\begin{equation}
\label{eq:N-final}
\begin{aligned}
  N&\leq\frac{4}{C_{\lambda}}\,N_{1,[s,T]}(\omega_{\mathbf W})
       +\frac{2\bigl(1+T-s\bigr)}{C_{\lambda}}+2
  \leq A_{\lambda}\Bigl(N_{1,[s,T]}(\omega_{\mathbf W})+1\Bigr),\\
  A_{\lambda}&:=\frac{2}{C_{\lambda}}\max\bigl(2,\,1+T-s\bigr)+2.
\end{aligned}
\end{equation}
Inserting \eqref{eq:N-final} into \eqref{eq:conclusion-etape5}, we obtain
\eqref{eq:conclusion-corollaire} with
\[
  C'_{\lambda}:=\bigl(\lambda+\log C'_{\lambda,\mathrm{loc}}\bigr)A_{\lambda}
                +\log C'_{\lambda,\mathrm{loc}} .
\]
The additive constant \(2\) in \eqref{eq:N-decompose} only modifies
\(A_{\lambda}\), hence \(C'_{\lambda}\), and the conclusion
\eqref{eq:conclusion-corollaire} is unchanged.
\end{proof}

\begin{proposition}
\label{prop:integrabilite-omega-tilde}
Consider \(\widetilde\omega\) defined in~\eqref{eq:68}. For every
\(\lambda>0\) there exists \(C_{\lambda}>0\) such that
\begin{equation}
\label{eq:conclusion-prop-omega-tilde}
  \E_B\Bigl[\exp\bigl(\lambda N_{1,[s,T]}(\widetilde\omega)\bigr)\Bigr]
  \ \leq\ C_{\lambda}\,\exp\Bigl(C_{\lambda}\,N_{1,[s,T]}(\omega_{\mathbf W})\Bigr).
\end{equation}
\end{proposition}

\begin{proof}
Recall that
\begin{align*}
  \widetilde\omega(u,v)
  ={}&\omega_{B}(u,v)+\omega_{\mathbf W}(u,v)+\omega_{\mathrm{mix}}(u,v)+|v-u|+\bigl\|\ZZ^{1}\bigr\|^{p/2}_{\frac p2\text{-var};[u,v]}
      +\bigl\|\ZZ^{2}\bigr\|^{p/2}_{\frac p2\text{-var};[u,v]}
      +\bigl\|\ZZ^{3}\bigr\|^{p/2}_{\frac p2\text{-var};[u,v]}
      +\bigl\|\ZZ^{4}\bigr\|^{p/2}_{\frac p2\text{-var};[u,v]} .
\end{align*}

\medskip
\noindent We have \(\ZZ^{1}_{u,v}=\displaystyle\int_{u}^{v}B_{u,r}\otimes\mathrm dr\).
By Cauchy--Schwarz,
\[
  \bigl\|\ZZ^{1}\bigr\|^{p/2}_{\frac p2\text{-var};[u,v]}
  \leq\|B\|^{p/2}_{p\text{-var};[u,v]}\,|v-u|^{p/2}
  \leq\frac12\Bigl(\|B\|^{p}_{p\text{-var};[u,v]}+|v-u|^{p}\Bigr),
\]
so that
\[
  \bigl\|\ZZ^{1}\bigr\|^{p/2}_{\frac p2\text{-var};[u,v]}
  \leq\frac12\Bigl(\omega_{B}(u,v)+(T-s)^{p-1}(v-u)\Bigr).
\]

\medskip
\noindent From \(\ZZ^{2}_{u,v}=B_{u,v}(v-u)-\displaystyle\int_{u}^{v}B_{u,r}\,\mathrm dr\) we get
\[
  \bigl\|\ZZ^{2}\bigr\|^{p/2}_{\frac p2\text{-var};[u,v]}
  \leq\omega_{B}(u,v)+(T-s)^{p-1}(v-u).
\]

\medskip
\noindent Similarly, we obtain
\[
  \bigl\|\ZZ^{3}\bigr\|^{p/2}_{\frac p2\text{-var};[u,v]}
  \leq\frac12\Bigl(\omega_{w}(u,v)+(T-s)^{p-1}(v-u)\Bigr),
  \qquad
  \bigl\|\ZZ^{4}\bigr\|^{p/2}_{\frac p2\text{-var};[u,v]}
  \leq\omega_{\mathbf W}(u,v)+(T-s)^{p-1}(v-u).
\]

\medskip
\noindent Therefore,
\begin{equation}
\label{eq:omega-tilde-majore}
  \widetilde\omega(u,v)
  \leq\frac52\,\omega_{B}(u,v)+\frac52\,\omega_{\mathbf W}(u,v)+\omega_{\mathrm{mix}}(u,v)
      +\bigl(1+3(T-s)^{p-1}\bigr)|v-u| .
\end{equation}

\medskip
\noindent By Lemma~\ref{lem:w1vsw2} and \eqref{eq:omega-tilde-majore},
with \(\mathrm{Leb}(u,v):=v-u\) as in the proof of
Corollary~\ref{cor:globalisation-omega-mix},
\[
  N_{1,[s,T]}(\widetilde\omega)
  \leq N_{1,[s,T]}\Bigl(\tfrac52\omega_{B}+\tfrac52\omega_{\mathbf W}+\omega_{\mathrm{mix}}
       +\bigl(1+3(T-s)^{p-1}\bigr)\mathrm{Leb}\Bigr),
\]
and, using Lemma~\ref{lem:N-somme-controles},
\[
  N_{1,[s,T]}(\widetilde\omega)
  \leq C\Bigl(N_{1,[s,T]}\bigl(\tfrac52\omega_{B}\bigr)
      +N_{1,[s,T]}\bigl(\tfrac52\omega_{\mathbf W}\bigr)
      +N_{1,[s,T]}\bigl(\omega_{\mathrm{mix}}\bigr)
      +N_{1,[s,T]}\Bigl(\bigl(1+3(T-s)^{p-1}\bigr)\mathrm{Leb}\Bigr)+1\Bigr).
\]
Then, by Lemma~\ref{lem:scaling-Nalpha},
\[
  N_{1,[s,T]}(\widetilde\omega)
  \leq C\Bigl(N_{\frac25,[s,T]}(\omega_{B})
      +N_{\frac25,[s,T]}(\omega_{\mathbf W})
      +N_{\frac25,[s,T]}(\omega_{\mathrm{mix}})+1\Bigr),
\]
and finally, by Lemma~\ref{lem:N-change-resolution},
\begin{equation*}
  N_{1,[s,T]}(\widetilde\omega)
  \leq C\Bigl(N_{1,[s,T]}(\omega_{B})
      +N_{1,[s,T]}(\omega_{\mathbf W})
      +N_{1,[s,T]}(\omega_{\mathrm{mix}})+1\Bigr).
\end{equation*}

\medskip
\noindent Then, using the Cauchy--Schwarz inequality, \(\omega_{\mathbf W}\)
being deterministic,
\begin{align*}
  \E_B\Bigl[\exp\bigl(\lambda N_{1,[s,T]}(\widetilde\omega)\bigr)\Bigr]
  &\leq\E_B\Bigl[\exp\Bigl(\lambda C\bigl(N_{1,[s,T]}(\omega_{B})
       +N_{1,[s,T]}(\omega_{\mathbf W})+N_{1,[s,T]}(\omega_{\mathrm{mix}})+1\bigr)\Bigr)\Bigr]\\[4pt]
  &\leq C_{\lambda}\,\E_B\Bigl[
       e^{\lambda C N_{1,[s,T]}(\omega_{B})}\,
       e^{\lambda C N_{1,[s,T]}(\omega_{\mathbf W})}\,
       e^{\lambda C N_{1,[s,T]}(\omega_{\mathrm{mix}})}\Bigr]\\[4pt]
  &\leq C_{\lambda}\,
       \Bigl(\E_B\bigl[e^{2\lambda C N_{1,[s,T]}(\omega_{B})}\bigr]\Bigr)^{1/2}
       e^{\lambda C N_{1,[s,T]}(\omega_{\mathbf W})}
       \Bigl(\E_B\bigl[e^{2\lambda C N_{1,[s,T]}(\omega_{\mathrm{mix}})}\bigr]\Bigr)^{1/2}.
\end{align*}

\medskip
\noindent We have thanks to \ref{thm:Lyons-Catter}
\[
  \E_B\Bigl[\exp\bigl(2\lambda C N_{1,[s,T]}(\omega_{B})\bigr)\Bigr]<\infty ,
\]
and we use Corollary~\ref{cor:globalisation-omega-mix} for the term
\(\omega_{\mathrm{mix}}\):
\[
  \Bigl(\E_B\Bigl[\exp\bigl(2\lambda C N_{1,[s,T]}(\omega_{\mathrm{mix}})\bigr)\Bigr]\Bigr)^{1/2}
  \leq\exp\Bigl(C_{\lambda}\bigl(N_{1,[s,T]}(\omega_{\mathbf W})+1\bigr)\Bigr),
\]
which gives \eqref{eq:conclusion-prop-omega-tilde}.
\end{proof}

\begin{proposition}
\label{prop:integrabilite-Dhu}
For every \(h\in\mathcal H_{\mathbf W}\) and every \(q\geq1\),
\[
  D_{h}u(s,x;\mathbf W)\in L^{q}(\Omega_{\mathbf W}).
\]
\end{proposition}

\begin{proof}
By Lemma~\ref{lem:domination-A},
\[
  \bigl|A^{\varepsilon}_{s,x,\mathbf w}\bigr|
  \ \leq\ C\exp\Bigl(C\,N_{1,[s,T]}(\widetilde\omega)\Bigr),
\]
whence
\[
  \E_B\Bigl[\bigl|A^{\varepsilon}_{s,x,\mathbf w}\bigr|\Bigr]
  \ \leq\ C\,\E_B\Bigl[\exp\Bigl(C\,N_{1,[s,T]}(\widetilde\omega)\Bigr)\Bigr].
\]
Then, by Proposition~\ref{prop:integrabilite-omega-tilde},
\[
  \E_B\Bigl[\bigl|A^{\varepsilon}_{s,x,\mathbf w}\bigr|\Bigr]
  \ \leq\ C\exp\Bigl(C\,N_{1,[s,T]}(\omega_{\mathbf W})\Bigr).
\]
Letting \(\varepsilon\to0\),
\[
  \bigl|D_{h}u(s,x;\mathbf w)\bigr|
  \ \leq\ C\exp\Bigl(C\,N_{1,[s,T]}(\omega_{\mathbf W})\Bigr),
\]
and therefore by \ref{thm:Lyons-Catter}
\[
  \bigl|D_{h}u(s,x;\mathbf W)\bigr|^{q}
  \ \leq\ C^{q}\exp\Bigl(Cq\,N_{1,[s,T]}(\omega_{\mathbf W})\Bigr)\ \in\ L^{1}(\Omega_{\mathbf W}).
\]
\end{proof}
\section{The augmented Hörmander Condition}
\label{sec:hormander}
In this section, we prove that the law of
$u(s,x;\mathbf{W})$ is absolutely continuous with respect
to Lebesgue measure. We first derive a simpler representation
of its Malliavin covariance matrix, then introduce the tools
needed to adapt Hairer's proof of H\"ormander's theorem
\cite{HairerASA} to our setting.

\medskip
\noindent\textbf{Organisation of the section.}
Subsection~\ref{subsec:systeme-augmente} introduces the augmented system and its
linearised flow. Subsection~\ref{sec:ZIP} defines the functionals \(\mathcal Z_P\)
and their equation. Subsection~\ref{subsec:malliavin} computes \(D_hu\) and the
Malliavin covariance \(\mathcal M_{s,x}\). Subsection~\ref{subsec:outils} collects
the probabilistic tools, and Subsection~\ref{subsec:nondegenerescence} proves the
main result.
\subsection{The augmented system}
\label{subsec:systeme-augmente}

We first describe the Feynman--Kac functional as a mere \emph{terminal
integral} of an augmented system.

\begin{definition}[Weight and augmented system]
\label{def:systeme-augmente}
We define the weight
\begin{equation}
\label{eq:def-Y}
  Y_t:=\exp\bigl(I_{s,t}\bigr),
  \qquad
  I_{s,t}:=\int_s^tc(X_a)\,da+\sum_{j=1}^n\int_s^t\gamma_j(X_a)\,d\mathbf W_a^j,
  \qquad t\in[s,T].
\end{equation}
Then \(Y_s=1\) and, since the chain rule has no correction term for the rough
integral,
\begin{equation}
\label{eq:edr-Y}
  dY_t=c(X_t)\,Y_t\,dt+\sum_{j=1}^n\gamma_j(X_t)\,Y_t\,d\mathbf W_t^j .
\end{equation}
We set \(\overline X_t:=(X_t,Y_t)\in\R^{d+1}\) and recall from
paragraphe ~\ref{sec:setting} (see \eqref{eq:sys}) the augmented vector
fields on \(\R^{d+1}\)
\begin{equation}
\label{eq:champs-augmentes-mult}
  \overline b(x,y):=\begin{pmatrix}b(x)\\ y\,c(x)\end{pmatrix},
  \qquad
  \overline\sigma_i(x,y):=\begin{pmatrix}\sigma_i(x)\\ 0\end{pmatrix},
  \qquad
  \overline\beta_j(x,y):=\begin{pmatrix}\beta_j(x)\\ y\,\gamma_j(x)\end{pmatrix},
\end{equation}
for \(1\leq i\leq m\) and \(1\leq j\leq n\).
\end{definition}

With this notation, \eqref{eq:edr-Y} and the equation of the characteristic
combine into a single rough differential equation on \(\R^{d+1}\), we get $\bar X_t := (X_t,Y_t)$ that satisfies the following RDE:
\begin{equation}
\label{eq:edr-augmentee-mult}
  d\overline X_t=\overline b(\overline X_t)\,dt
    +\sum_{i=1}^m\overline\sigma_i(\overline X_t)\,dB_t^i
    +\sum_{j=1}^n\overline\beta_j(\overline X_t)\,d\mathbf W_t^j,
  \qquad
  \overline X_s=\overline x=(x,1).
\end{equation}
Finally, with
\begin{equation*}
  \overline g(x,y)=y\,g(x),
  \qquad\text{so that}\qquad
  \overline g(\overline X_T)=Y_T\,g(X_T),
\end{equation*}
the Feynman--Kac functional simply reads
\begin{equation}
\label{eq:u-comme-esperance}
  u(s,x;\mathbf W)=\E_B\bigl[\overline g(\overline X_T)\bigr],
  \qquad
  \nabla\overline g(x,y)=\begin{pmatrix}y\,\nabla g(x)\\ g(x)\end{pmatrix}.
\end{equation}
We denote by \(\overline J_{t,r}\) the linearised flow associated with the
augmented system \eqref{eq:edr-augmentee-mult}, that is, the derivative of
\(\overline X_t\) with respect to the initial condition \(\overline X_r\).

\begin{proposition}[Explicit form of the augmented linearised flow]
\label{prop:jacobien-augmente}
For \(s\leq r\leq t\leq T\),
\begin{equation}
\label{eq:jacobien-augmente-explicite}
  \overline J_{t,r}
  =
  \begin{pmatrix}
    J_{t,r} & 0
    \\[6pt]
    Y_t\,\Phi_{t,r} & \dfrac{Y_t}{Y_r}
  \end{pmatrix},
  \qquad
  \Phi_{t,r}:=\int_r^tDc(X_a)J_{a,r}\,da
              +\sum_{j=1}^n\int_r^tD\gamma_j(X_a)J_{a,r}\,d\mathbf W_a^j,
\end{equation}
where \(J_{t,r}\) is the linearised flow of the characteristic \(X\).
Moreover,
\begin{multline*}
  \mathrm d\overline J_{t,r}
  =\begin{pmatrix}
     Db(X_t) & 0\\[3pt]
     Y_t\,Dc(X_t) & c(X_t)
   \end{pmatrix}\overline J_{t,r}\,\mathrm dt
  +\sum_{i=1}^{m}
   \begin{pmatrix}
     D\sigma_{i}(X_t) & 0\\[3pt]
     0 & 0
   \end{pmatrix}\overline J_{t,r}\,\mathrm dB^{i}_t
  \\
  +\sum_{k=1}^{n}
   \begin{pmatrix}
     D\beta_{k}(X_t) & 0\\[3pt]
     Y_t\,D\gamma_{k}(X_t) & \gamma_{k}(X_t)
   \end{pmatrix}\overline J_{t,r}\,\mathrm d\mathbf W^{k}_t,
  \qquad
  \overline J_{r,r}=I_{d+1}.
\end{multline*}
Therefore,
\begin{equation}
\begin{aligned}
d\bar J_{t,r}
={}&D\bar b(X_t)\bar J_{t,r}\,dt
+\sum_{i=1}^{m}
D\bar\sigma_i(X_t)\bar J_{t,r}\,dB_t^i+\sum_{k=1}^{n}
D\bar\beta_k(X_t)\bar J_{t,r}\,d\mathbf W_t^k.
\end{aligned}
\end{equation}
\end{proposition}

\begin{proof}
We write the augmented flow started from a variable point \((z,y)\) at time
\(r\):
\[
  \overline\varphi_{t,r}(z,y)
  =\begin{pmatrix}
     \varphi_{t,r}(z)\\[2pt]
     y\,e^{A_{t,r}(z)}
   \end{pmatrix},
\]
with
\[
  A_{t,r}(z)
  =\int_{r}^{t}c\bigl(\varphi_{a,r}(z)\bigr)\,\mathrm da
   +\sum_{j=1}^{n}\int_{r}^{t}\gamma_{j}\bigl(\varphi_{a,r}(z)\bigr)\,\mathrm d\mathbf W_{a}^{j},
\]
and \(\varphi_{t,r}(z)\) the flow associated with \(X\). By definition,
\[
  \overline J_{t,r}
  =D_{(z,y)}\overline\varphi_{t,r}(X_{r},Y_{r})
  =\begin{pmatrix}
     D_{z}\varphi_{t,r}(z) & D_{y}\varphi_{t,r}(z)\\[4pt]
     D_{z}\bigl(y\,e^{A_{t,r}(z)}\bigr) & D_{y}\bigl(y\,e^{A_{t,r}(z)}\bigr)
   \end{pmatrix}\bigg|_{(z,y)=(X_r,Y_r)}.
\]
Again by definition,
\[
  D_{z}\varphi_{t,r}(z)=J_{t,r},
  \qquad
  D_{y}\varphi_{t,r}(z)=0,
  \qquad
  D_{z}\bigl(y\,e^{A_{t,r}(z)}\bigr)=y\,D_{z}A_{t,r}(z)\,e^{A_{t,r}(z)},
\]
where
\[
  D_{z}A_{t,r}(z)
  =\int_{r}^{t}Dc(X_{a})\,J_{a,r}\,\mathrm da
   +\sum_{j=1}^{n}\int_{r}^{t}D\gamma_{j}(X_{a})\,J_{a,r}\,\mathrm d\mathbf W_{a}^{j}
\]
(to differentiate, we used the continuity of the rough integral), and
\[
  D_{y}\bigl(y\,e^{A_{t,r}(z)}\bigr)=e^{A_{t,r}(z)}=\frac{Y_{t}}{Y_{r}} .
\]
Hence, at \((z,y)=(X_{r},Y_{r})\),
\[
  \overline J_{t,r}
  =\begin{pmatrix}
     J_{t,r} & 0\\[6pt]
     Y_{t}\,D_{z}A_{t,r}(X_{r}) & \dfrac{Y_{t}}{Y_{r}}
   \end{pmatrix}.
\]
\end{proof}

\subsection{The functionals \texorpdfstring{$\mathcal Z_P$}{Z\_P} and their equation}
\label{sec:ZIP}
Recall that, for a fixed rough path $\mathbf w$,
\[
v(r,\bar z;\mathbf w)
=
\mathbb E_B\!\left[
\bar g\bigl(\bar\varphi_{T,r}(\bar z)\bigr)
\right],
\qquad
\bar g(x,y)=y\,g(x),
\]
where $\bar\varphi_{T,r}$ denotes the flow of the augmented
system from time $r$ to time $T$. In particular,
\[
v(r,x,y;\mathbf w)=y\,u(r,x;\mathbf w),
\qquad
u(s,x;\mathbf w)=v(s,(x,1);\mathbf w).
\]

\begin{definition*}
Let $P$ be a differential operator acting on the spatial
variables $(x,y)$. Whenever the expectation is well defined,
we set
\begin{equation}
\mathcal Z_P(r)
:=
\mathbb E_B\!\left[
(Pv)(r,\bar X_r;\mathbf w)
\right],
\qquad r\in[s,T].
\end{equation}
For a smooth vector field $V$, define
\[
P_Vf:=V\cdot\nabla f
\]
and, whenever the expectation is well defined,
\begin{equation}
\widetilde{\mathcal Z}_V(r)
:=
\mathbb E_B\!\left[
D\bar g(\bar X_T)\,
\bar J_{T,r}V(\bar X_r)
\right].
\end{equation}
\end{definition*}

\begin{remark}
\label{rmq:DP}
Fix $\mathbf w$. Under the assumptions of
\cite[Theorem~2.8(3)]{DFS2017},
$u(\cdot,\cdot;\mathbf w)\in C_b^{0,4}$.
Let $V=(V^x,V^y)$ be a smooth bounded vector field on
$\mathbb R^{d+1}$. Since
$v(r,x,y;\mathbf w)=y\,u(r,x;\mathbf w)$,
\[
(P_Vv)(r,x,y;\mathbf w)
=
y\,V^x(x,y)\cdot\nabla_xu(r,x;\mathbf w)
+
V^y(x,y)\,u(r,x;\mathbf w).
\]
Consequently,
\begin{align*}
\mathbb E_B\!\left[
|(P_Vv)(r,\bar X_r;\mathbf w)|
\right]
&\le
\|V^x\|_\infty
\|\nabla_xu(r,\cdot;\mathbf w)\|_\infty
\mathbb E_B[|Y_r|]
+
\|V^y\|_\infty
\|u(r,\cdot;\mathbf w)\|_\infty.
\end{align*}
Thus $\mathcal Z_{P_V}(r)$ is well defined provided. More details are collected inside the proof \ref{lem:Z-pvar}.
\end{remark}

\begin{lemma}
\label{lem:ZPZPV}
Let $V$ be a smooth vector field and let $P_Vf=V\cdot\nabla f$.Then
\begin{equation}
\widetilde{\mathcal Z}_V(r)
=
\mathcal Z_{P_V}(r),
\qquad r\in[s,T].
\end{equation}
\end{lemma}

\begin{proof}
Fix $\mathbf w$, and let $(\mathcal F_r^B)$ denote the
filtration of $B$. Since $V(\bar X_r)$ is
$\mathcal F_r^B$-measurable,
\[
\widetilde{\mathcal Z}_V(r)
=
\mathbb E_B\!\left[
\mathbb E_B\!\left[
D\bar g(\bar X_T)\bar J_{T,r}
\,\middle|\,\mathcal F_r^B
\right]
V(\bar X_r)
\right].
\]
The random map $\bar z\mapsto\bar\varphi_{T,r}(\bar z)$
depends only on the increments of $B$ over $[r,T]$ and on
the fixed rough path $\mathbf w$. It is therefore independent
of $\mathcal F_r^B$. Using the flow property, we obtain
\begin{align*}
&\mathbb E_B\!\left[
D\bar g(\bar X_T)\bar J_{T,r}
\,\middle|\,\mathcal F_r^B
\right]
=
\left.
\mathbb E_B\!\left[
D\bar g\bigl(\bar\varphi_{T,r}(\bar z)\bigr)
D_{\bar z}\bar\varphi_{T,r}(\bar z)
\right]
\right|_{\bar z=\bar X_r}.
\end{align*}
By differentiation under the expectation,
\begin{align*}
&\mathbb E_B\!\left[
D\bar g\bigl(\bar\varphi_{T,r}(\bar z)\bigr)
D_{\bar z}\bar\varphi_{T,r}(\bar z)
\right]
=
D_{\bar z}
\left(
\mathbb E_B\!\left[
\bar g\bigl(\bar\varphi_{T,r}(\bar z)\bigr)
\right]
\right)
=
D_{\bar z}v(r,\bar z;\mathbf w).
\end{align*}
Consequently,
\begin{align*}
\widetilde{\mathcal Z}_V(r)
=
\mathbb E_B\!\left[
D_{\bar z}v(r,\bar X_r;\mathbf w)V(\bar X_r)
\right]
=
\mathbb E_B\!\left[
(P_Vv)(r,\bar X_r;\mathbf w)
\right]
=
\mathcal Z_{P_V}(r).
\end{align*}
\end{proof}
For a smooth vector field $V$ on $\mathbb R^{d+1}$, define
the first-order differential operator
\[
P_Vf:=V\cdot\nabla f.
\]
In particular, set
\[
\mathcal S_i:=P_{\bar\sigma_i},
\qquad
\Gamma_j:=P_{\bar\beta_j},
\]
and define the second-order differential operator that is well-defined thanks to Remark \ref{rmq:DP} 
\[
\mathcal Lf
:=
P_{\bar b}f
+\frac12\sum_{i=1}^{m}
D^2f[\bar\sigma_i,\bar\sigma_i].
\]
For two differential operators $A$ and $P$, we use the convention
\[
[A,P]:=AP-PA.
\]

\begin{proposition}[Differential equation satisfied by $\mathcal Z_P$]
\label{prop:edo-Z-P}
Let $P$ be a deterministic, time-independent differential
operator. Then, for a fixed geometric rough path $\mathbf w$,
\begin{equation}
\label{eq:edo-Z-P}
d\mathcal Z_P(r)
=
\mathcal Z_{[\mathcal L,P]}(r)\,dr
+
\sum_{j=1}^{n}
\mathcal Z_{[\Gamma_j,P]}(r)\,d\mathbf w_r^j.
\end{equation}
\end{proposition}

\begin{proof}
Fix $\mathbf w$. The backward equation for $v$ reads
\[
-d_rv(r,\cdot;\mathbf w)
=
\mathcal Lv(r,\cdot;\mathbf w)\,dr
+
\sum_{j=1}^{n}
\Gamma_jv(r,\cdot;\mathbf w)\,d\mathbf w_r^j.
\]
We suppress the dependence on $\mathbf w$ below.
Since $P$ is time independent, the function
$f_r:=(Pv)(r,\cdot)$ satisfies
\[
d_rf_r
=
-(P\mathcal Lv)(r,\cdot)\,dr
-
\sum_{j=1}^{n}
(P\Gamma_jv)(r,\cdot)\,d\mathbf w_r^j.
\]
The augmented process satisfies
\[
d\bar X_r
=
\bar b(\bar X_r)\,dr
+
\sum_{i=1}^{m}
\bar\sigma_i(\bar X_r)\,dB_r^i
+
\sum_{j=1}^{n}
\bar\beta_j(\bar X_r)\,d\mathbf w_r^j.
\]
Applying the mixed rough It\^o--Wentzell formula
(Theorem~\ref{thm:ito-wentzell}) (the verification of its conditions is done in Remark~\ref{rem:verif-ito-wentzell})
gives
\[
\begin{aligned}
d\bigl(f_r(\bar X_r)\bigr)
={}&
(d_rf_r)(\bar X_r)
+
(\mathcal Lf_r)(\bar X_r)\,dr
+
\sum_{i=1}^{m}
(\mathcal S_if_r)(\bar X_r)\,dB_r^i
+
\sum_{j=1}^{n}
(\Gamma_jf_r)(\bar X_r)\,d\mathbf w_r^j.
\end{aligned}
\]
Collecting terms, we obtain
\begin{equation}
\label{eq:ito-wentzell-Pv}
\begin{aligned}
d\bigl((Pv)(r,\bar X_r)\bigr)
={}&
([\mathcal L,P]v)(r,\bar X_r)\,dr
+
\sum_{j=1}^{n}
([\Gamma_j,P]v)(r,\bar X_r)\,d\mathbf w_r^j
+
\sum_{i=1}^{m}
(\mathcal S_iPv)(r,\bar X_r)\,dB_r^i.
\end{aligned}
\end{equation}
For fixed $\mathbf w$, the function $v$ is deterministic
with respect to the Brownian randomness. Hence
$r\mapsto(\mathcal S_iPv)(r,\bar X_r)$ is adapted to
$(\mathcal F_r^B)$. By the assumed integrability, the
corresponding It\^o integrals are martingales, so
\[
\mathbb E_B\!\left[
\int_s^t
(\mathcal S_iPv)(r,\bar X_r)\,dB_r^i
\right]=0.
\]

Taking $\mathbb E_B$ in the integrated form of
\eqref{eq:ito-wentzell-Pv}, and using the assumed
interchange with the time and rough integrals, yields
\[
\begin{aligned}
\mathcal Z_P(t)-\mathcal Z_P(s)
={}&
\int_s^t
\mathcal Z_{[\mathcal L,P]}(r)\,dr
+
\sum_{j=1}^{n}
\int_s^t
\mathcal Z_{[\Gamma_j,P]}(r)\,d\mathbf w_r^j.
\end{aligned}
\]
This proves \eqref{eq:edo-Z-P}.
\end{proof}
\begin{lemma}[Local \(p\)-variation of \(\mathcal Z_{\overline\Gamma_k}\)]
\label{lem:Z-pvar}
For every \(k\in\{1,\dots,n\}\) and every \([u,v]\subseteq[s,T]\),
\[
  \bigl\|\mathcal Z_{\overline\Gamma_k}\bigr\|_{p\text{-var};[u,v]}
  \lesssim
  \Bigl(|v-u|+\|W\|_{p\text{-var};[u,v]}+\|\mathbb W\|_{\frac p2\text{-var};[u,v]}\Bigr)
  \exp\Bigl(C\,N_{1,[s,T]}(\omega_{\mathbf W})\Bigr).
\]
\end{lemma}

\begin{proof}
By Proposition~\ref{prop:edo-Z-P}, for \(s\leq u\leq v\leq T\),
\[
  \mathcal Z_{\overline\Gamma_k}(v)-\mathcal Z_{\overline\Gamma_k}(u)
  =\int_u^v\mathcal Z_{[\mathcal A,\overline\Gamma_k]}(r)\,dr
   +\sum_{j=1}^{n}\int_u^v\mathcal Z_{[\overline\Gamma_j,\overline\Gamma_k]}(r)\,d\mathbf W^j_r ,
\]
hence
\[
  \bigl|\mathcal Z_{\overline\Gamma_k}(v)-\mathcal Z_{\overline\Gamma_k}(u)\bigr|
  \leq|v-u|\,\bigl\|\mathcal Z_{[\mathcal A,\overline\Gamma_k]}\bigr\|_{\infty}
   +\sum_{j=1}^{n}\Bigl|\int_u^v\mathcal Z_{[\overline\Gamma_j,\overline\Gamma_k]}(r)\,d\mathbf W^j_r\Bigr| .
\]

\medskip\noindent\textbf{Step 1 (bound on \(\|\mathcal Z_{[\mathcal A,\overline\Gamma_k]}\|_\infty\)).}
We introduce the operators acting on the variable \(x\),
\[
  Af=b\cdot D_xf+\frac12\sum_{i}D_x^2f[\sigma_i,\sigma_i]+cf,
  \qquad
  G_kf=\beta_k\cdot D_xf+\gamma_kf .
\]
For a function of the form \(y\,f(x)\),
\[
  \mathcal A(yf)=b\cdot D_x(yf)+yc\,\partial_y(yf)+\frac12\sum_iD_x^2(yf)[\sigma_i,\sigma_i]=y\,(Af),
  \qquad
  \overline\Gamma_k(yf)=\beta_k\cdot D_x(yf)+y\gamma_k\,\partial_y(yf)=y\,(G_kf).
\]
Since \(v=y\,u\),
\[
  [\mathcal A,\overline\Gamma_k]v
  =\mathcal A(y\,G_ku)-\overline\Gamma_k(y\,Au)
  =y\,AG_ku-y\,G_kAu
  =y\,[A,G_k]u .
\]
Since \([A,G_k]\) is a differential operator of order at most two with bounded
coefficients, \(|[A,G_k]u(r,x)|\lesssim\|u(r,\cdot)\|_{C^2_b}\), and therefore
\[
  \bigl|\mathcal Z_{[\mathcal A,\overline\Gamma_k]}(r)\bigr|
  \leq C\,\E_B\bigl[|Y_r|\bigr]\,\bigl\|u(r,\cdot;\mathbf w)\bigr\|_{C^2_b}.
\]
We now bound \(\|u(r,\cdot;\mathbf w)\|_{C^2_b}\). First,
\[
  |u(r,x;\mathbf w)|\leq\bigl|\E_B\bigl[g(X_T)\exp(I_{r,T})\bigr]\bigr|
  \lesssim\exp\bigl(C\,N_{1,[s,T]}(\omega_{\mathbf W})\bigr).
\]
By Corollary~\ref{lem:gronwall-condition-initiale},
\[
  \|J_{T,\cdot}\|_{p\text{-var};[u,v]}
  +\|R^{J_{T,\cdot}}\|_{\frac p2\text{-var};[u,v]}
  +\|J'_{T,\cdot}\|_{p\text{-var};[u,v]}
  \lesssim\exp\bigl(C\,N_{1,[s,T]}(\mathbf Z)\bigr),
  \qquad Z_t:=(t,B_t,w_t),
\]
so that \(\|J\|_{\infty}\lesssim\exp(C\,N_{1,[s,T]}(\mathbf Z))\). We recall that
\[
  \Phi_{t,r}=\int_r^tDc(X_a)J_{a,r}\,da
   +\sum_{j=1}^{n}\int_r^tD\gamma_j(X_a)J_{a,r}\,d\mathbf W^j_a ,
\]
so that, for all \(t,r\),
\[
  |\Phi_{T,r}|\leq|T|\exp\bigl(C\,N_{1,[s,T]}(\mathbf Z)\bigr)
   +\sum_{j=1}^{n}\Bigl|\int_r^TD\gamma_j(X_a)J_{a,r}\,d\mathbf W^j_a\Bigr| .
\]
Set \(A^j_a:=D\gamma_j(X_a)J_{a,r}\). It is a controlled path, with Gubinelli
derivative
\[
  (A^j)'_a=D^2\gamma_j(X_a)\bigl[X'_a,J_{a,r}\bigr]+D\gamma_j(X_a)J'_{a,r}
\]
and remainder
\[
\begin{aligned}
  R^{A^j}_{a,b}
  ={}&D\gamma_j(X_a)R^{J}_{a,b}
   +D^2\gamma_j(X_a)\bigl[R^X_{a,b},J_{a,r}\bigr]\\
  &+\Bigl(D\gamma_j(X_b)-D\gamma_j(X_a)-D^2\gamma_j(X_a)\bigl[X_b-X_a,\cdot\,\bigr]\Bigr)J_{a,r}
   +\bigl(D\gamma_j(X_b)-D\gamma_j(X_a)\bigr)\bigl(J_{b,r}-J_{a,r}\bigr).
\end{aligned}
\]
Bounding \(\|R^{A^j}\|_{\frac p2\text{-var}}\) and \((A^j)'\) with the estimates above,
Proposition~\ref{prop:itegra} yields
\(\|\Phi\|_{\infty}\lesssim\exp(C\,N_{1,[s,T]}(\mathbf Z))\). Hence
\[
  |D_xu|\leq\E_B\Bigl[\bigl|e^{I}\bigl(Dg(X_T)J+g(X_T)\Phi\bigr)\bigr|\Bigr]
  \lesssim\E_B\Bigl[\exp\bigl(C\,N_{1,[s,T]}(\mathbf Z)\bigr)\Bigr]
  \lesssim\exp\bigl(C\,N_{1,[s,T]}(\omega_{\mathbf W})\bigr).
\]
For the second derivative, let \(K_t:=D_x^2X_t\). Then
\[
  K_t=\int_r^tJ_{t,a}\Bigl(D^2b(X_a)[J_{a,r},J_{a,r}]\,da
   +\sum_iD^2\sigma_i(X_a)[J_{a,r},J_{a,r}]\,dB^i_a
   +\sum_jD^2\beta_j(X_a)[J_{a,r},J_{a,r}]\,d\mathbf W^j_a\Bigr)
\]
and
\[
  D_x\Phi=\int_r^T\Bigl(D^2c(X_a)[J_{a,r},J_{a,r}]+Dc(X_a)K_a\Bigr)da
   +\sum_j\int_r^T\Bigl(D^2\gamma_j(X_a)[J_{a,r},J_{a,r}]+D\gamma_j(X_a)K_a\Bigr)d\mathbf W^j_a ,
\]
so that, as above,
\[
  |K_t|\lesssim\exp\bigl(C\,N_{1,[s,T]}(\mathbf Z)\bigr),
  \qquad
  |D_x\Phi|\lesssim\exp\bigl(C\,N_{1,[s,T]}(\mathbf Z)\bigr).
\]
Since
\[
  D_x^2u=\E_B\Bigl[e^{I}\Bigl(D^2g(X_T)[J,J]+Dg(X_T)K+2\,Dg(X_T)J\otimes\Phi
   +g(X_T)\bigl(\Phi\otimes\Phi+D_x\Phi\bigr)\Bigr)\Bigr],
\]
\begin{remark*}[Tensor product of linear forms]
\label{rem:tensor}
For two linear forms \(a,b:\R^{d}\to\R\), we denote by \(a\otimes b\) the bilinear
form defined by
\[
  (a\otimes b)[h,k]:=a(h)\,b(k),\qquad h,k\in\R^{d}.
\]
In matrix form, identifying \(a\) and \(b\) with row vectors, \(a\otimes b=a^{\top}b\).
\end{remark*}
we obtain
\[
  |D_x^2u|\lesssim\E_B\Bigl[\exp\bigl(C\,N_{1,[s,T]}(\mathbf Z)\bigr)\Bigr]
  \lesssim\exp\bigl(C\,N_{1,[s,T]}(\omega_{\mathbf W})\bigr).
\]
Consequently,
\[
  \bigl\|\mathcal Z_{[\mathcal A,\overline\Gamma_k]}\bigr\|_{\infty}
  \lesssim\exp\bigl(C\,N_{1,[s,T]}(\omega_{\mathbf W})\bigr).
\]

\medskip\noindent\textbf{Step 2 (the rough integral
\(\int_u^v\mathcal Z_{[\overline\Gamma_j,\overline\Gamma_k]}(r)\,d\mathbf W^j_r\)).}
The path \(\mathcal Z_{[\overline\Gamma_j,\overline\Gamma_k]}\) is controlled by
\((t,W_t)\): by Proposition~\ref{prop:edo-Z-P},
\[
  \mathcal Z_{[\overline\Gamma_j,\overline\Gamma_k]}(v)
  -\mathcal Z_{[\overline\Gamma_j,\overline\Gamma_k]}(u)
  =\mathcal Z_{[\mathcal A,[\overline\Gamma_j,\overline\Gamma_k]]}(u)\,(v-u)
   +\sum_{\ell=1}^{n}\mathcal Z_{[\overline\Gamma_\ell,[\overline\Gamma_j,\overline\Gamma_k]]}(u)\,W^{\ell}_{u,v}
   +R^{\mathcal Z_{[\overline\Gamma_j,\overline\Gamma_k]}}_{u,v},
\]
that is, its Gubinelli derivative is
\[
  \bigl(\mathcal Z'_{[\overline\Gamma_j,\overline\Gamma_k]}\bigr)^{0}(u)
  =\mathcal Z_{[\mathcal A,[\overline\Gamma_j,\overline\Gamma_k]]}(u),
  \qquad
  \bigl(\mathcal Z'_{[\overline\Gamma_j,\overline\Gamma_k]}\bigr)^{\ell}(u)
  =\mathcal Z_{[\overline\Gamma_\ell,[\overline\Gamma_j,\overline\Gamma_k]]}(u),
  \quad \ell\in\llbracket1,n\rrbracket .
\]
We have
\[
  \mathcal Z_{[\overline\Gamma_\ell,[\overline\Gamma_j,\overline\Gamma_k]]}(r)
  =\E_B\Bigl[D\overline g(\overline X_T)\,\overline J_{T,r}\,
    \bigl[\overline\beta_\ell,[\overline\beta_j,\overline\beta_k]\bigr](\overline X_r)\Bigr]
  \lesssim\exp\bigl(C\,N_{1,[s,T]}(\omega_{\mathbf W})\bigr).
\]
Moreover, writing \(V:=[\overline\beta_\ell,[\overline\beta_j,\overline\beta_k]]\), for a
partition \(\{t_i\}\) of \([u,v]\),
\[
\begin{aligned}
  &\sum_{t_i\in[u,v]}\bigl|\mathcal Z_{[\overline\Gamma_\ell,[\overline\Gamma_j,\overline\Gamma_k]]}(t_{i+1})
   -\mathcal Z_{[\overline\Gamma_\ell,[\overline\Gamma_j,\overline\Gamma_k]]}(t_i)\bigr|^{p}\\
  &\quad=\sum_{t_i\in[u,v]}\Bigl|\E_B\Bigl[D\overline g(\overline X_T)\Bigl(
   \bigl(\overline J_{T,t_{i+1}}-\overline J_{T,t_i}\bigr)V(\overline X_{t_{i+1}})
   +\overline J_{T,t_i}\bigl(V(\overline X_{t_{i+1}})-V(\overline X_{t_i})\bigr)\Bigr)\Bigr]\Bigr|^{p}\\
  &\quad\lesssim\sum_{t_i\in[u,v]}\E_B\Bigl[|D\overline g(\overline X_T)|^{p}\Bigl(
   \|\overline J_{T,\cdot}\|^{p}_{p\text{-var};[t_i,t_{i+1}]}
   +\|\overline J_{T,\cdot}\|^{p}_{\infty}\,\|\overline X\|^{p}_{p\text{-var};[t_i,t_{i+1}]}\Bigr)\Bigr],
\end{aligned}
\]
so that
\[
  \bigl\|\mathcal Z_{[\overline\Gamma_\ell,[\overline\Gamma_j,\overline\Gamma_k]]}\bigr\|_{p\text{-var};[u,v]}
  \lesssim\exp\bigl(C\,N_{1,[s,T]}(\omega_{\mathbf W})\bigr)
   \Bigl(\E_B\bigl[\|\overline J\|^{p}_{p\text{-var};[s,T]}\bigr]
   +\E_B\bigl[\|\overline X\|^{p}_{p\text{-var};[s,T]}\bigr]\Bigr)
  \lesssim\exp\bigl(C\,N_{1,[s,T]}(\omega_{\mathbf W})\bigr).
\]
In the same way as in Step~1,
\[
  \bigl\|\mathcal Z_{[\mathcal A,[\overline\Gamma_j,\overline\Gamma_k]]}\bigr\|_{p\text{-var};[u,v]}
  \lesssim\exp\bigl(C\,N_{1,[s,T]}(\omega_{\mathbf W})\bigr).
\]
For the remainder, with \(V:=[\overline\beta_j,\overline\beta_k]\),
\[
\begin{aligned}
  R^{\mathcal Z_{[\overline\Gamma_j,\overline\Gamma_k]}}_{u,v}
  =\E_B\Bigl[D\overline g(\overline X_T)\Bigl(&
   R^{\overline J}_{u,v}V(\overline X_u)
   +\overline J_{T,u}\,DV(\overline X_u)\,R^{\overline X}_{u,v}+\overline J_{T,u}\bigl(V(\overline X_v)-V(\overline X_u)-DV(\overline X_u)(\overline X_v-\overline X_u)\bigr)\\
  &+\bigl(\overline J_{T,v}-\overline J_{T,u}\bigr)\bigl(V(\overline X_v)-V(\overline X_u)\bigr)\Bigr)\Bigr],
\end{aligned}
\]
and, by Jensen's inequality, writing \(F:=\mathcal Z_{[\overline\Gamma_j,\overline\Gamma_k]}\),
\[
\begin{aligned}
  \sum_{t_i\in[u,v]}\bigl|R^{F}_{t_i,t_{i+1}}\bigr|^{\frac p2}
  &\lesssim\sum_{t_i\in[u,v]}\E_B\Bigl[
   \|R^{\overline J}\|^{\frac p2}_{\frac p2\text{-var};[t_i,t_{i+1}]}
   +\|R^{\overline X}\|^{\frac p2}_{\frac p2\text{-var};[t_i,t_{i+1}]}\\
  &\qquad\qquad
   +\|\overline J\|^{p}_{p\text{-var};[t_i,t_{i+1}]}\,\|\overline X\|^{p}_{p\text{-var};[t_i,t_{i+1}]}
   +\|\overline X\|^{2p}_{p\text{-var};[t_i,t_{i+1}]}\Bigr]
  \lesssim\exp\bigl(C\,N_{1,[s,T]}(\omega_{\mathbf W})\bigr).
\end{aligned}
\]
By Proposition~\ref{prop:itegra}, we conclude that
\[
  \Bigl|\int_u^v\mathcal Z_{[\overline\Gamma_j,\overline\Gamma_k]}(r)\,d\mathbf W^j_r\Bigr|
  \lesssim\Bigl(\|W\|_{p\text{-var};[u,v]}+\|\mathbb W\|_{\frac p2\text{-var};[u,v]}\Bigr)
   \exp\bigl(C\,N_{1,[s,T]}(\omega_{\mathbf W})\bigr).
\]
Combining Steps~1 and~2 gives the claim.
\end{proof}

\begin{corollary}
\label{cor:Z-holder}
As \(\mathbf W\) is \(\alpha\)-Hölder, then
\[
  \bigl|\mathcal Z_{\overline\Gamma_k}(v)-\mathcal Z_{\overline\Gamma_k}(u)\bigr|
  \lesssim|v-u|^{\alpha}\,\bigl(1+\|\mathbf W\|_{\alpha}\bigr)^{2}
   \exp\bigl(C\,N_{1,[s,T]}(\omega_{\mathbf W})\bigr),
\]
hence \(\|\mathcal Z_{\overline\Gamma_k}\|_{\alpha}\lesssim(1+\|\mathbf W\|_{\alpha})^{2}
\exp(C\,N_{1,[s,T]}(\omega_{\mathbf W}))\) and, for every \(q\geq1\),
\(\E\bigl[\|\mathcal Z_{\overline\Gamma_k}\|_{\alpha}^{q}\bigr]\leq C_q<\infty\).
\end{corollary}
\subsection{Malliavin derivative and Malliavin matrix}
\label{subsec:malliavin}
\begin{proposition}[Representation of the directional derivative]
\label{prop:Dh-u}
For every \(h\in\mathcal H_{\mathbf W}\),
\begin{equation*}
  D_hu(s,x;\mathbf W)=\sum_{k=1}^n\int_s^T\mathcal Z_{\overline\Gamma_{k}}(r)\,dh_r^k .
\end{equation*}
\end{proposition}

\begin{proof}
\medskip\noindent\textbf{Step 1 (Differentiating the expectation).}
Differentiating \eqref{eq:u-comme-esperance} and writing
\(Z_T^h:=D_hX_T\), we get
\begin{equation}
\label{eq:Dh-u-brut}
  D_hu(s,x;\mathbf W)
  =\E_B\Bigl[e^{I_{s,T}}\bigl(\nabla g(X_T)\cdot Z_T^h+g(X_T)\,D_hI_{s,T}\bigr)\Bigr]
  =\E_B\Bigl[\nabla\overline g(\overline X_T)\cdot D_h\overline X_T\Bigr],
\end{equation}
the second equality following from \eqref{eq:u-comme-esperance} and from
\(D_hY_T=Y_T\,D_hI_{s,T}\), that is,
\(D_h\overline X_T=\bigl(Z_T^h,\ Y_T\,D_hI_{s,T}\bigr)\).

\medskip\noindent\textbf{Step 2 (Derivatives of \(X\) and of the weight).}
By Proposition~\ref{prop:dervcar},
\begin{equation}
\label{eq:Zh-r}
  Z_r^h=\sum_{k=1}^n\int_s^rJ_{r,a}\,\beta_k(X_a)\,dh_a^k,
\end{equation}
and, differentiating \eqref{eq:def-Y},
\begin{equation*}
  D_hI_{s,T}
  =\int_s^TDc(X_r)Z_r^h\,dr
   +\sum_{j=1}^n\int_s^TD\gamma_j(X_r)Z_r^h\,d\mathbf W_r^j
   +\sum_{k=1}^n\int_s^T\gamma_k(X_r)\,dh_r^k .
\end{equation*}

\medskip\noindent\textbf{Step 3 (Exchanging the integrals).}
We have
\begin{equation*}
  \int_s^TDc(X_r)Z_r^h\,dr
  =\sum_{k=1}^n\int_s^T\left(\int_a^TDc(X_r)J_{r,a}\,dr\right)\beta_k(X_a)\,dh_a^k,
\end{equation*}
\begin{equation*}
  \sum_{j=1}^n\int_s^TD\gamma_j(X_r)Z_r^h\,d\mathbf W_r^j
  =\sum_{k=1}^n\int_s^T\left(\sum_{j=1}^n\int_a^TD\gamma_j(X_r)J_{r,a}\,d\mathbf W_r^j\right)\beta_k(X_a)\,dh_a^k .
\end{equation*}
The sum of the two inner integrals is exactly \(\Phi_{T,a}\) defined in
\eqref{eq:jacobien-augmente-explicite}, hence
\begin{equation}
\label{eq:Dh-I-final}
  D_hI_{s,T}
  =\sum_{k=1}^n\int_s^T\Bigl(\Phi_{T,a}\,\beta_k(X_a)+\gamma_k(X_a)\Bigr)dh_a^k .
\end{equation}

\medskip\noindent\textbf{Step 4 (Identification with \(\overline J\,\overline\beta_k\)).}
From \eqref{eq:Zh-r} with \(r=T\) and from \eqref{eq:Dh-I-final},
\begin{equation}
\label{eq:Dh-Xbar}
  D_h\overline X_T
  =\sum_{k=1}^n\int_s^T
   \begin{pmatrix}
     J_{T,a}\,\beta_k(X_a)\\[4pt]
     Y_T\,\Phi_{T,a}\,\beta_k(X_a)+Y_T\,\gamma_k(X_a)
   \end{pmatrix}dh_a^k .
\end{equation}
Now, by \eqref{eq:jacobien-augmente-explicite} and
\eqref{eq:champs-augmentes-mult},
\begin{equation*}
  \overline J_{T,a}\,\overline\beta_k(\overline X_a)
  =\begin{pmatrix}J_{T,a}&0\\ Y_T\Phi_{T,a}&\frac{Y_T}{Y_a}\end{pmatrix}
   \begin{pmatrix}\beta_k(X_a)\\ Y_a\gamma_k(X_a)\end{pmatrix}
  =\begin{pmatrix}
     J_{T,a}\beta_k(X_a)\\[2pt]
     Y_T\Phi_{T,a}\beta_k(X_a)+Y_T\gamma_k(X_a)
   \end{pmatrix},
\end{equation*}
which is the integrand of \eqref{eq:Dh-Xbar}. Thus
\(D_h\overline X_T=\sum_k\int_s^T\overline J_{T,a}\overline\beta_k(\overline X_a)\,dh_a^k\),
and, substituting into \eqref{eq:Dh-u-brut} and exchanging \(\E_B\) and
\(\int\cdot\,dh\),
\[
  D_hu(s,x;\mathbf W)
  =\sum_{k=1}^n\int_s^T\E_B\Bigl[\nabla\overline g(\overline X_T)\cdot\overline J_{T,a}\overline\beta_k(\overline X_a)\Bigr]dh_a^k .
\]
This yields the result by \ref{lem:ZPZPV}.
\end{proof}

\begin{definition}[Malliavin matrix]
\label{def:matrice-malliavin}
The Malliavin matrix of \(u(s,x;\mathbf W)\) is
\(\mathcal M_{s,x}:=\bigl\|Du(s,x;\mathbf W)\bigr\|_{\mathcal H_{\mathbf W}}^2\);
by Proposition~\ref{prop:Dh-u},
\begin{equation}
\label{eq:def-M}
  \mathcal M_{s,x}
  =\sum_{k=1}^n\int_s^T\mathcal Z_{\overline\Gamma_{k}}(r)^2\,dr .
\end{equation}
Since \(u(s,x;\mathbf W)\) is scalar, \(\mathcal M_{s,x}\) is a nonnegative
scalar rather than a matrix.
\end{definition}

\subsection{Probabilistic tools}
\label{subsec:outils}
\begin{definition*}[``Almost true'' events; {\cite{HairerMattingly2011}}, {\cite{Hairer2026}}]
\label{def:presque-vrai}
Let \(A=\{A_{\varepsilon}\}_{\varepsilon\in(0,1]}\) be a family of events
depending on a parameter \(\varepsilon>0\). We say that \(A\) is
\emph{almost true} if, for every \(q>0\), there exists a constant \(C_{q}\)
such that
\[
  \mathbb P\bigl(A_{\varepsilon}\bigr)\geq1-C_{q}\,\varepsilon^{q},
  \qquad \varepsilon\in(0,1],
\]
and \emph{almost false} if its complement is almost true. Given two such
families \(A\) and \(B\), we say that \(A\) \emph{almost implies} \(B\), and
we write
\[
  A\ \Rightarrow_{\varepsilon}\ B,
\]
if \(A\setminus B\) is almost false.
\end{definition*}

\begin{lemma}[Inverse moments, scalar case; {\cite[Lemma~6.23]{Hairer2026}}]
\label{lem:moments-inverses-scalaire}
Let \(M\) be a nonnegative random variable. If
\begin{equation*}
  \forall q\geq1,\ \exists C_{q}>0,\ \forall\varepsilon\in(0,1]:\qquad
  \mathbb P\bigl(M<\varepsilon\bigr)\leq C_{q}\,\varepsilon^{q},
\end{equation*}
then \(M>0\) almost surely and \(\mathbb E\bigl[M^{-q}\bigr]<\infty\) for
every \(q\geq1\).
\end{lemma}

\begin{lemma}[Interpolation; {\cite[Lemma~6.27]{Hairer2026}}]
\label{lem:interpolation}
Let \(\eta\in(0,1]\) and let \(f:[0,1]\to\R\) be continuously differentiable,
with \(\eta\)-Hölder derivative. Then
\begin{equation*}
  \|\partial_tf\|_\infty
  \leq
  4\,\|f\|_\infty
  \max\Bigl\{1,\ \|f\|_\infty^{-\frac{1}{1+\eta}}
                 \|\partial_tf\|_{\mathcal C^\eta}^{\frac{1}{1+\eta}}\Bigr\}.
\end{equation*}
\end{lemma}
\subsection{Conclusion of the proof}
\label{subsec:nondegenerescence}

Throughout this subsection we assume that
\begin{equation}
\label{eq:hyp-finale}
  g(x)\geq c_{0}>0\quad\text{for all }x\in\R^{d},
  \qquad
  \mathrm{Span}\bigl\{\overline\beta_{1}(\overline x),\dots,\overline\beta_{n}(\overline x)\bigr\}=\R^{d+1}.
\end{equation}

\medskip\noindent\textbf{Step 1 (from \(\mathcal M_{s,x}\) to \(\|\mathcal Z_{\overline\Gamma_k}\|_\infty\)).}
By \eqref{eq:def-M},
\[
  \mathcal M_{s,x}=\sum_{k=1}^{n}\int_{s}^{T}\mathcal Z_{\overline\Gamma_{k}}^{2}(r)\,dr<\varepsilon
  \quad\Longrightarrow\quad
  \forall k\in\llbracket1,n\rrbracket,\quad
  \int_{s}^{T}\mathcal Z_{\overline\Gamma_{k}}^{2}(r)\,dr<\varepsilon .
\]
Moreover, by the Cauchy--Schwarz inequality,
\[
  \mathcal M_{s,x}
  =\sum_{k=1}^{n}\int_{s}^{T}\mathcal Z_{\overline\Gamma_{k}}^{2}(r)\,dr
  \geq\sum_{k=1}^{n}\frac{1}{T-s}\Bigl(\int_{s}^{T}\bigl|\mathcal Z_{\overline\Gamma_{k}}(r)\bigr|\,dr\Bigr)^{2}.
\]
\medskip\noindent\textbf{Step 1 (from \(\mathcal M_{s,x}\) to \(\|\mathcal Z_{\overline\Gamma_k}\|_\infty\)).}
By Corollary~\ref{cor:Z-holder} and Lemma~\ref{lem:interpolation}, there exist
\(\kappa>0\) and \(\gamma>0\) such that, for every \(k\in\llbracket1,n\rrbracket\),
\[
  \bigl\{\mathcal M_{s,x}<\varepsilon\bigr\}
  \ \Rightarrow_{\varepsilon}\
  \bigl\{\|\mathcal Z_{\overline\Gamma_k}\|_{\infty}<(T-s)^{\gamma}\varepsilon^{\kappa}\bigr\}.
\]

\medskip\noindent\textbf{Step 2 (evaluation at \(r=s\)).}
Set
\[
  \eta=\eta(\mathbf w):=\E_B\bigl[\nabla\overline g(\overline X_T)^{\top}\,\overline J_{T,s}\bigr]\in\R^{d+1}.
\]
Since \(\overline X_s=\overline x\), Proposition~\ref{prop:Dh-u} gives
\(\mathcal Z_{\overline\Gamma_k}(s)=\eta\cdot\overline\beta_k(\overline x)\). Hence, on the
event of Step~1, for every \(k\in\llbracket1,n\rrbracket\),
\[
  \bigl|\eta\cdot\overline\beta_k(\overline x)\bigr|
  =\bigl|\mathcal Z_{\overline\Gamma_k}(s)\bigr|
  \leq\|\mathcal Z_{\overline\Gamma_k}\|_{\infty}
  <(T-s)^{\gamma}\varepsilon^{\kappa}.
\]

\medskip\noindent\textbf{Step 3 (\(\eta\neq0\)).}
Since \(\nabla\overline g(x,y)=(y\nabla g(x),g(x))\) and the last column of
\(\overline J_{T,s}\) is \((0,Y_T)^{\top}\), the last component of \(\eta\) is
\[
  \eta_{d+1}=\E_B\bigl[Y_Tg(X_T)\bigr]=\E_B\bigl[e^{I_{s,T}}g(X_T)\bigr]
  \geq c_0\,\E_B\bigl[e^{I_{s,T}}\bigr]
  \geq c_0\,\E_B\bigl[e^{-CN_{1,[s,T]}(\mathbf Z)}\bigr]
  \geq c_0\,e^{-C(N_{1,[s,T]}(\omega_{\mathbf W})+1)}>0,
\]
by \eqref{eq:I-vs-N1}, Jensen's inequality and
Proposition~\ref{prop:integrabilite-omega-tilde}. Hence \(\eta\neq0\) for every
realisation \(\mathbf w\).

\medskip\noindent\textbf{Step 4 }
Since \(\eta\neq0\) and
\(\mathrm{Span}\{\overline\beta_j(\overline x)\}=\R^{d+1}\), there exists
\(\lambda=(\lambda_1,\dots,\lambda_n)\in\R^{n}\setminus\{0\}\) such that
\[
  \sum_{j=1}^{n}\lambda_j\,\overline\beta_j(\overline x)=\eta .
\]
Note that \(\lambda\) depends on the realisation \(\mathbf w\). To control it, we
introduce the deterministic matrix
\[
  M:=\bigl(\overline\beta_1(\overline x)\,|\,\cdots\,|\,\overline\beta_n(\overline x)\bigr)
  \in\R^{(d+1)\times n},
\]
which is surjective, so that \(MM^{\top}\) is invertible, and its pseudo-inverse
\(M^{+}:=M^{\top}(MM^{\top})^{-1}\). We choose
\[
  \lambda(\mathbf w)=\bigl(\lambda_1(\mathbf w),\dots,\lambda_n(\mathbf w)\bigr)
  :=M^{+}\eta(\mathbf w),
\]
so that \(M\lambda(\mathbf w)=\eta(\mathbf w)\), and
\[
  \sum_{j=1}^{n}|\lambda_j(\mathbf w)|
  \leq\sqrt n\,\|M^{+}\|\,\|\eta(\mathbf w)\|
  =:C_{\overline x}\,\|\eta(\mathbf w)\|,
\]
where the constant \(C_{\overline x}\) is deterministic. On the event of Step~1,
\[
  \|\eta\|^{2}
  =\Bigl|\eta\cdot\sum_{j=1}^{n}\lambda_j\overline\beta_j(\overline x)\Bigr|
  \leq\sum_{j=1}^{n}|\lambda_j|\,\bigl|\eta\cdot\overline\beta_j(\overline x)\bigr|
  <C_{\overline x}\,\|\eta\|\,(T-s)^{\gamma}\varepsilon^{\kappa},
\]
\medskip\noindent\textbf{Step 5 (Conclusion)}
So that, by Step~3,
\(c_0\,e^{-C(N_{1,[s,T]}(\omega_{\mathbf W})+1)}<C_{\overline x}(T-s)^{\gamma}\varepsilon^{\kappa}\),
which is absurd for \(\varepsilon\) small, unless \(N_{1,[s,T]}(\omega_{\mathbf W})\) is
large. More precisely, this event is contained in
\(\{N_{1,[s,T]}(\omega_{\mathbf W})>a\log\frac1\varepsilon-b\}\) for some \(a,b>0\), whose
probability is at most \(e^{\lambda b}\E[e^{\lambda N_{1,[s,T]}(\omega_{\mathbf W})}]\,
\varepsilon^{\lambda a}\) for every \(\lambda>0\) \cite{CassLittererLyons2013}. Hence
\[
  \bigl\{\mathcal M_{s,x}<\varepsilon\bigr\}\ \Rightarrow_{\varepsilon}\ \varnothing ,
\]
and Lemma~\ref{lem:moments-inverses-scalaire} together with
Theorem~\ref{thm:kolchi} conclude the proof of the main theorem of this article ~\ref{thm:densite-feynman-kac}.
\begin{remark}
\label{rem:D1p-regularite}
Recall the criterion of Bouleau and Hirsch \cite{BouleauHirsch1991} (see also
\cite[Section~2.1]{Nualart2006}): if a real random variable \(F\) belongs to
\(\mathbb D^{1,2}\) and satisfies \(\|DF\|_{\mathcal H}>0\) almost surely, then the law of
\(F\) is absolutely continuous with respect to Lebesgue measure. Hence, to prove that
the law of \(u(s,x;\mathbf W)\) has a density, it suffices to show that
\(u(s,x;\mathbf W)\in\mathbb D^{1,2}\) and that \(\mathcal M_{s,x}>0\) almost surely.
We have in fact proved more: \(u(s,x;\mathbf W)\in\mathbb D^{1,q}\) for every \(q>1\)
(Proposition~\ref{prop:integrabilite-Dhu}), and \(\mathcal M_{s,x}\) has inverse moments
of all orders. These stronger estimates are the first-order ingredients of the
following regularity criterion (see \cite[Section~2.1]{Nualart2006}): for \(k\geq0\),
\[
  u(s,x;\mathbf W)\in\mathbb D^{k+2,\infty}
  \quad\text{and}\quad
  \E\bigl[\mathcal M_{s,x}^{-q}\bigr]<\infty\ \ \text{for every }q\geq1
  \qquad\Longrightarrow\qquad
  \text{the law of }u(s,x;\mathbf W)\text{ has a density of class }C^k .
\]
The second derivative can be studied with the same tools as in Sections~\ref{sec:derv} and~\ref{sec:integra}: second-order linearisation of the characteristic, the rough Gronwall lemma (Lemma~\ref{lem:grownallth}) and bounds of the form \(\exp(CN_{1,[s,T]})\). We leave this for future work.
\end{remark}
\appendix
\section{Rough path preliminaries and estimates}
\label{sec:prem}
Rough path theory, introduced by Lyons~\cite{Lyons1998},
treats differential equations driven by irregular signals
by enhancing them with iterated integrals.
For $p\in(2,3)$, $\mathbf W=(W,\mathbb W)$ has levels
of finite $p$- and $p/2$-variation, respectively.
Continuity of the solution map ensures stability under
rough path approximation.
Given such a rough path $\mathbf W$,
Gubinelli~\cite{Gubinelli2004} constructs a space of
controlled paths $(Y,Y')$ satisfying
$Y_{s,t}=Y'_s W_{s,t}+R^Y_{s,t}$,
where $Y'$ has finite $p$-variation and $R^Y$
has finite $p/2$-variation.
This structure allows integration against the fixed
rough path $\mathbf W$ and is used throughout this work in the section\ref{sec:derv}.
Bailleul~\cite{Bailleul2015} constructs the associated flows
from approximate flows, obtaining existence, uniqueness
and Euler estimates, this approache will be use in the section \ref{sec:hormander}.

For a Brownian driving signal, the rough path enhancement is explicit. Let \(W\) be
an \(n\)-dimensional Brownian motion and let \(\mathbf W=(W,\mathbb W)\) be its
Stratonovich lift,
\[
  \mathbb W_{s,t}=\int_s^tW_{s,r}\otimes\circ\,\mathrm dW_r ,
  \qquad 0\leq s\leq t\leq T .
\]
Almost surely, \(\mathbf W\) is a geometric \(\alpha\)-Hölder rough path for every
\(\alpha<\frac12\), hence a geometric rough path of finite \(p\)-variation for every
\(p\in(2,3)\), see \cite[Chapter~3]{FrizHairer2020} and
\cite[Chapter~13]{FrizVictoir2010}. Its Cameron--Martin space is
\(\mathcal H=H^{1}_{0}([0,T];\R^{n})\). Equation~\eqref{eq:mixed} is then interpreted
as an RDE driven by the joint lift of \((t,B,W)\).

We work with Brownian inputs not only because they are Brownians:
their structure provides the integrability estimates needed in
the whole article. In particular, we use greedy partitions and
the exponential integrability of their counting function, established
by Cass--Litterer--Lyons
\cite[Theorem~6.3]{CassLittererLyons2013}. Moreover, its Cameron--Martin space is
explicit, \(\mathcal H=H^{1}_{0}([0,T];\R^{n})\), with
\(\langle h,k\rangle_{\mathcal H}=\sum_{j=1}^{n}\int_0^T\dot h^j_t\,\dot k^j_t\,\mathrm dt\).
This makes the Malliavin derivative and the Malliavin matrix of
\(u(s,x;\mathbf W)\) easy to compute.

This appendix collects the results from rough path theory that are used in the
article. Subsection~\ref{subsec:edr} gathers those concerning the rough
integral and rough differential equations; subsection~\ref{subsec:controles}
those concerning controls and the number of greedy jumps \(N_{\alpha}\).

\subsection{Rough integral and rough differential equations}
\label{subsec:edr}

\begin{proposition}[Rough integration, {\cite[Proposition~2.6]{FrizZhang2018}}]
\label{prop:itegra}
Let \(T>0\), \(\mathbf X=(X,\mathbb X)\in\mathcal C^p([0,T],\mathbb R^d)\), and let \((Y,Y')\in\mathcal D_X^p([0,T],\mathbb R^{n\times d})\). Then the rough integral
\[
\int_0^T Y_r\,d\mathbf X_r
:=
\lim_{|\pi|\to0}
\sum_{[s,t]\in\pi}
\bigl(Y_sX_{s,t}+Y_s'\mathbb X_{s,t}\bigr)
\]
exists. Moreover, for all \(0\leq s\leq t\leq T\),
\[
\Bigl|
\int_s^t Y_r\,d\mathbf X_r
-Y_sX_{s,t}
-Y_s'\mathbb X_{s,t}
\Bigr|
\leq
C_p\left(
\|R^Y\|_{\frac p2\text{-var};[s,t]}
\|X\|_{p\text{-var};[s,t]}
+
\|Y'\|_{p\text{-var};[s,t]}
\|\mathbb X\|_{\frac p2\text{-var};[s,t]}
\right),
\]
where \(C_p\) depends only on \(p\).
\end{proposition}

\begin{lemma}[Rough Gronwall lemma]
\label{lem:gronwall-rugueux}
\cite[Lemma~2.12]{DGHT2019}
Let \(T>0\) be a fixed time horizon and let
\[
  G:[0,T]\longrightarrow[0,+\infty)
\]
be a path. Assume that there exist constants \(C,L>0\), a real number
\(\kappa\geq1\) and two controls \(\omega_1,\omega_2\) on \([0,T]\), with
\(\omega_1\) regular, such that, for all \(s<t\) in \([0,T]\) satisfying
\(\omega_1(s,t)\leq L\),
\begin{equation*}
  \delta G_{st}
  \leq
  C\Bigl(\sup_{0\leq r\leq t}G_r\Bigr)\,\omega_1(s,t)^{1/\kappa}
  +\omega_2(s,t).
\end{equation*}
Then
\begin{equation*}
  \sup_{0\leq t\leq T}G_t
  \leq
  2\exp\!\left(\frac{\omega_1(0,T)}{\theta L}\right)
  \left\{
    G_0+\sup_{0\leq t\leq T}
    \left(\omega_2(0,t)\exp\!\left(-\frac{\omega_1(0,t)}{\theta L}\right)\right)
  \right\},
\end{equation*}
where
\begin{equation*}
  \theta:=\min\!\left(1,\ \frac{1}{L\,(2Ce^{2})^{\kappa}}\right).
\end{equation*}
\end{lemma}

\begin{lemma}[Stability of an implicit bound]
\label{lem:stabilite-borne-implicite}
\cite[Lemma~4.17]{ZorinKranich2024}
Let \(\mathbf X=(X,\XX)\) and \(\widetilde{\mathbf X}=(\widetilde X,\widetilde\XX)\)
be two rough paths. Assume that \((Y,Y')\) is controlled by \(X\) and that
\((\widetilde Y,\widetilde Y')\) is controlled by \(\widetilde X\), that is,
for all \(u\leq s\leq t\leq v\),
\begin{equation*}
  Y_{s,t}=Y'_s X_{s,t}+R^{Y}_{s,t},
  \qquad
  \widetilde Y_{s,t}=\widetilde Y'_s\widetilde X_{s,t}+R^{\widetilde Y}_{s,t}.
\end{equation*}
Set
\begin{equation*}
  \Delta Y:=Y-\widetilde Y,
  \qquad
  \Delta Y':=Y'-\widetilde Y',
  \qquad
  \Delta X:=X-\widetilde X,
\end{equation*}
and define the difference of the remainders by
\begin{equation*}
  \Delta R^{Y}:=R^{Y}-R^{\widetilde Y}.
\end{equation*}
Then
\begin{equation*}
  \Delta Y_{s,t}
  =\Delta Y'_s\,X_{s,t}+\widetilde Y'_s\,\Delta X_{s,t}+\Delta R^{Y}_{s,t}.
\end{equation*}
Consequently,
\begin{equation*}
  \|\Delta Y\|_{p\text{-var};[u,v]}
  \leq
  \|\Delta Y'\|_{\infty;[u,v]}\|X\|_{p\text{-var};[u,v]}
  +\|\widetilde Y'\|_{\infty;[u,v]}\|\Delta X\|_{p\text{-var};[u,v]}
  +\|\Delta R^{Y}\|_{\frac p2\text{-var};[u,v]}.
\end{equation*}
\end{lemma}

\begin{lemma}[Stability of rough integration]
\label{lem:stabilite-integration}
\cite[Lemma~4.16]{ZorinKranich2024}
Let \(\mathbf Z=(Z,\ZZ)\) and \(\widetilde{\mathbf Z}=(\widetilde Z,\widetilde\ZZ)\)
be two rough paths. Let \(X\) be a path controlled by \(Z\) and
\(\widetilde X\) a path controlled by \(\widetilde Z\). Assume that \(V\)
is sufficiently regular and set
\begin{equation*}
  X_t:=X_0+\int_0^{t}V(X_r)\,d\mathbf Z_r,
  \qquad
  X'_t:=V(X_t),
\end{equation*}
as well as
\begin{equation*}
  \widetilde X_t:=\widetilde X_0+\int_0^{t}V(\widetilde X_r)\,d\widetilde{\mathbf Z}_r,
  \qquad
  \widetilde X'_t:=V(\widetilde X_t).
\end{equation*}
Then
\begin{equation*}
\begin{aligned}
  \bigl\|\Delta R^{X}\bigr\|_{\frac p2}
  \lesssim_p{}&
   \bigl\|\Delta(V(X))'\bigr\|_{\infty}\|\ZZ\|_{\frac p2}
  +\bigl\|\Delta(V(X))'\bigr\|_{p}\|\ZZ\|_{\frac p2}
  +\bigl\|\Delta R^{V(X)}\bigr\|_{\frac p2}\|Z\|_{p}
  \\
  &+\bigl\|(V(\widetilde X))'\bigr\|_{\infty}\|\Delta\ZZ\|_{\frac p2}
  +\bigl\|(V(\widetilde X))'\bigr\|_{p}\|\Delta\ZZ\|_{\frac p2}
  +\bigl\|R^{V(\widetilde X)}\bigr\|_{\frac p2}\|\Delta Z\|_{p}.
\end{aligned}
\end{equation*}
Here,
\begin{equation*}
  \Delta R^{X}:=R^{X}-R^{\widetilde X},
  \qquad
  \Delta Z:=Z-\widetilde Z,
  \qquad
  \Delta\ZZ:=\ZZ-\widetilde\ZZ,
\end{equation*}
and
\begin{equation*}
  \Delta(V(X))':=(V(X))'-(V(\widetilde X))',
  \qquad
  \Delta R^{V(X)}:=R^{V(X)}-R^{V(\widetilde X)}.
\end{equation*}
In particular, since \(X'=V(X)\),
\begin{equation*}
  (V(X))'=DV(X)V(X),
  \qquad
  (V(\widetilde X))'=DV(\widetilde X)V(\widetilde X).
\end{equation*}
\end{lemma}

\begin{proposition}[Stability of the characteristic and of the weight]
\label{prop:stabilite-caracteristique}
Adapted from \cite[Proposition~2.6]{AllanCohen2020}.
Let \(L>0\), and let \(\mathbf Z=(Z,\ZZ)\),
\(\widetilde{\mathbf Z}=(\widetilde Z,\widetilde\ZZ)\) be two geometric
rough paths in \(\mathcal C_g^{p\text{-var}}\bigl([s,T];\R^{1+m+n}\bigr)\)
satisfying
\begin{equation*}
  \|\mathbf Z\|_{p\text{-var};[s,T]}\leq L,
  \qquad
  \|\widetilde{\mathbf Z}\|_{p\text{-var};[s,T]}\leq L .
\end{equation*}
Let \(V=(V_\ell)_{0\leq\ell\leq m+n}\) be vector fields of class
\(C_b^{3}\) on \(\R^d\), and let \((X,X')=(X,V(X))\) and
\((\widetilde X,\widetilde X')=(\widetilde X,V(\widetilde X))\) be the unique
controlled solutions of
\begin{equation*}
  X_t=x+\int_s^{t}V(X_r)\,d\mathbf Z_r,
  \qquad
  \widetilde X_t=\widetilde x+\int_s^{t}V(\widetilde X_r)\,d\widetilde{\mathbf Z}_r,
  \qquad t\in[s,T].
\end{equation*}
Then there exists \(C>0\), depending only on \(V\), \(p\), \(T-s\) and \(L\),
such that
\begin{equation*}
  \bigl\|X'-\widetilde X'\bigr\|_{p\text{-var};[s,T]}
  +\bigl\|R^{X}-R^{\widetilde X}\bigr\|_{\frac p2\text{-var};[s,T]}
  \leq
  C\Bigl(|x-\widetilde x|
        +\rho_{p\text{-var};[s,T]}\bigl(\mathbf Z,\widetilde{\mathbf Z}\bigr)\Bigr).
\end{equation*}
Moreover, for every \(\psi\in C_b^{3}(\R^d)\), there exists \(C'>0\), depending
also on \(\psi\), such that
\begin{equation*}
  \left\|\int_s^{\,\cdot}\psi(X_r)\,d\mathbf Z_r
        -\int_s^{\,\cdot}\psi(\widetilde X_r)\,d\widetilde{\mathbf Z}_r
  \right\|_{p\text{-var};[s,T]}
  \leq
  C'\Bigl(|x-\widetilde x|
        +\rho_{p\text{-var};[s,T]}\bigl(\mathbf Z,\widetilde{\mathbf Z}\bigr)\Bigr).
\end{equation*}
\end{proposition}
\begin{theorem}[It\^o--Wentzell formula
{\cite[Theorem~4.1]{CastrequiniCatuognoHernandez2022}}]
\label{thm:ito-wentzell}
Let $U,V,W$ be Banach spaces,
$\alpha\in(1/3,1/2]$, and let
$\mathbf X=(X,\mathbb X)$ be an $\alpha$-H\"older rough
path over $V$. Let
\[
(h,\partial_Xh)
\in
C\bigl(U,\mathcal D_X^{2\alpha}
([0,T];\mathcal L(V,W))\bigr).
\]
Assume that:
\begin{enumerate}
\item
$h:[0,T]\times U\to\mathcal L(V,W)$ is continuous
and twice differentiable in the spatial variable;
\item
$Dh:[0,T]\times U\to\mathcal L(U,\mathcal L(V,W))$
is continuous and differentiable in the spatial variable;
\item
\[
(Dh,\partial_XDh)
\in
C\bigl(U,\mathcal D_X^{2\alpha}
([0,T];\mathcal L(U,\mathcal L(V,W)))\bigr).
\]
\end{enumerate}
Define
\[
g(t,x)
=
g(0,x)+\int_0^t h(r,x)\,d\mathbf X_r.
\]
Assume that $g$ is twice differentiable in the spatial
variable and that
\[
(t,x)\longmapsto Dg(t,x),
\qquad
(t,x)\longmapsto D^2g(t,x)
\]
are continuous. Then, for every controlled path
$(Z,\partial_XZ)\in\mathcal D_X^{2\alpha}([0,T];U)$,
\begin{equation}
\label{eq:ito-wentzell-rough}
\begin{aligned}
g(t,Z_t)
={}&g(0,Z_0)
+\int_0^t h(r,Z_r)\,d\mathbf X_r
+\int_0^t Dg(r,Z_r)\,d_XZ_r+\int_0^t
Dh(r,Z_r)\circ\partial_XZ_r\,d[\mathbf X]_r\\
&+\frac12\int_0^t
D^2g(r,Z_r)
\bigl(\partial_XZ_r\otimes\partial_XZ_r\bigr)
\,d[\mathbf X]_r.
\end{aligned}
\end{equation}
Here, $d_XZ$ denotes integration against the controlled
path $Z$ relative to $\mathbf X$, and
\[
[\mathbf X]_{s,t}
:=
X_{s,t}\otimes X_{s,t}
-\mathbb X_{s,t}-\mathbb X_{s,t}^{\top}
\]
is the bracket of $\mathbf X$. The integrals against
$[\mathbf X]$ are understood in the Young sense.
\end{theorem}
\subsection{Controls and number of greedy jumps}
\label{subsec:controles}

\begin{definition}[Control and greedy partition]
\label{def:controle-partition-gloutonne}
Let \(T>0\). A \emph{control} is a continuous map
\(\omega:[0,T]^{2}\to\R\) such that \(\omega(s,t)\geq0\) and which is
\emph{super-additive}:
\[
  \omega(s,t)+\omega(t,u)\leq\omega(s,u),
  \qquad s\leq t\leq u\ \text{in }[0,T].
\]
Given a control \(\omega\), a resolution \(\alpha>0\) and an
interval \([s,t]\subseteq[0,T]\), we define \(\tau_{0}:=s\) and, for
\(i\in\N\cup\{0\}\),
\begin{equation}
\label{eq:greedy-times}
  \tau_{i+1}:=\inf\bigl\{u\in(\tau_{i},t]:\ \omega(\tau_{i},u)\geq\alpha\bigr\}\wedge t,
  \qquad \inf\varnothing:=+\infty ,
\end{equation}
and then the \emph{number of greedy jumps} and the \emph{greedy partition} of
\([s,t]\):
\[
  N_{\alpha,[s,t]}(\omega):=\sup\bigl\{n\in\N\cup\{0\}:\ \tau_{n}<t\bigr\},
  \qquad
  \bigl\{\tau_{i}:\ i=0,1,\dots,N_{\alpha,[s,t]}(\omega)+1\bigr\}.
\]
Finally, for \(\mathbf X=(X,\mathbb X)\in\mathcal C^{p}([0,T],\R^{d})\),
we write
\[
  \omega_{\mathbf X}(s,t):=\|X\|^{p}_{p\text{-var};[s,t]}
    +\|\mathbb X\|^{\frac p2}_{\frac p2\text{-var};[s,t]},
  \qquad
  N_{\alpha,[s,t]}(\mathbf X):=N_{\alpha,[s,t]}(\omega_{\mathbf X}).
\]
\end{definition}

\begin{lemma}
\label{lem:scaling-Nalpha}
\cite[Lemma~1]{FrizRiedel2013}
Let \(\omega\) be a control and \(\lambda>0\). Then
\((s,t)\mapsto\lambda\,\omega(s,t)\) is again a control and, for all
\(s<t\),
\begin{equation*}
  N_{\alpha,[s,t]}\bigl(\lambda\omega\bigr)
  =N_{\alpha/\lambda,[s,t]}\bigl(\omega\bigr).
\end{equation*}
\end{lemma}

\begin{lemma}\cite[Lemma~2]{FrizRiedel2013}
\label{lem:w1vsw2}
Let \(\omega_1,\omega_2\) be two controls, \(s<t\) and \(\alpha>0\). Assume
that \(\omega_1(u,v)\leq C\,\omega_2(u,v)\) whenever \(\omega_2(u,v)\leq\alpha\),
for some constant \(C\). Then
\begin{equation*}
  N_{C\alpha,[s,t]}(\omega_1)\leq N_{\alpha,[s,t]}(\omega_2).
\end{equation*}
\end{lemma}

\begin{lemma}
\label{lem:N-change-resolution}
\cite[Lemma~3]{FrizRiedel2013}
Let \(\omega\) be a control and \(0<\alpha\leq\beta\). Then
\begin{equation*}
  N_{\alpha,[s,t]}(\omega)
  \leq\frac{\beta}{\alpha}\Bigl(2N_{\beta,[s,t]}(\omega)+1\Bigr).
\end{equation*}
\end{lemma}

\begin{lemma}
\label{lem:N-somme-controles}
\cite[Lemma~6]{BFRS2013}
Let \(\omega^{1}\) and \(\omega^{2}\) be two controls. Then
\begin{equation*}
  N_{\alpha,[s,t]}\bigl(\omega^{1}+\omega^{2}\bigr)
  \;\leq\;
  2N_{\alpha,[s,t]}\bigl(\omega^{1}\bigr)
  +2N_{\alpha,[s,t]}\bigl(\omega^{2}\bigr)
  +2
\end{equation*}
for all \(s<t\) and all \(\alpha>0\).
\end{lemma}

\begin{theorem}
\label{thm:lipschitz-locale}
\cite[Theorem~4]{BayerFrizRiedelSchoenmakers2016}
Consider the rough differential equations
\[
  dy_t^{i}=V^{i}\bigl(y_t^{i}\bigr)\,d\mathbf x_t^{i},
  \qquad
  y_0^{i}\in\R^{e},
\]
for \(i=1,2\) on \([0,T]\), where \(V^{1}\) and \(V^{2}\) are two families of
vector fields, \(\gamma>p\) and \(\nu\) is a bound on
\(|V^{1}|_{\mathrm{Lip}^{\gamma}}\) and \(|V^{2}|_{\mathrm{Lip}^{\gamma}}\).
Then, for every \(\alpha>0\), there exists a constant
\(C=C(\gamma,p,\nu,\alpha)\) such that
\begin{equation*}
\begin{aligned}
  \bigl|y^{1}-y^{2}\bigr|_{\infty;[0,T]}
  \leq{}&C\Bigl[\bigl|y_0^{1}-y_0^{2}\bigr|
        +\bigl|V^{1}-V^{2}\bigr|_{\mathrm{Lip}^{\gamma-1}}
        +\rho_{p\text{-var};[0,T]}\bigl(\mathbf x^{1},\mathbf x^{2}\bigr)\Bigr]
  \\
  &\times\exp\Bigl\{C\Bigl(N_{\alpha,[0,T]}\bigl(\mathbf x^{1}\bigr)
        +N_{\alpha,[0,T]}\bigl(\mathbf x^{2}\bigr)\Bigr)\Bigr\}.
\end{aligned}
\end{equation*}
\end{theorem}

The following concatenation property is standard (cf.\ \cite{CassLittererLyons2013}); we include a proof for completeness.

\begin{lemma}
\label{lem:concatenation-N}
Let $\omega$ be a continuous control and $\alpha>0$.
For every $a<b<c$,
\[
N_\alpha(\omega;[a,c])
\leq N_\alpha(\omega;[a,b])
   +N_\alpha(\omega;[b,c])+1.
\]
Consequently, for every partition $a=t_0<\cdots<t_M=c$,
\[
N_\alpha(\omega;[a,c])
\leq \sum_{j=0}^{M-1}
N_\alpha(\omega;[t_j,t_{j+1}])+M-1.
\]
\end{lemma}

\begin{proof}
Let $(\tau_j)$ be the greedy partition of $[a,c]$.
If $b>\tau_{N_\alpha(\omega;[a,c])}$, the result is immediate.
Otherwise, choose $i$ such that $\tau_{i-1}<b\leq\tau_i$.
Then $i=N_\alpha(\omega;[a,b])+1$, and
\[
\sum_{j=0}^{i-1}\omega(\tau_j,\tau_{j+1})
=\alpha\bigl(N_\alpha(\omega;[a,b])+1\bigr).
\]

Let $(\widetilde\tau_j)$ be the greedy partition of $[b,c]$.
By superadditivity of $\omega$, comparison of the greedy
times gives
\[
\widetilde\tau_0=b\leq\tau_i,\qquad
\tau_{i+j-1}\leq\widetilde\tau_j\leq\tau_{i+j},
\quad 1\leq j\leq N_\alpha(\omega;[a,c])-i.
\]
In particular,
\[
\widetilde\tau_{N_\alpha(\omega;[a,c])-i}
\leq\tau_{N_\alpha(\omega;[a,c])}<c,
\]
hence $N_\alpha(\omega;[a,c])-i
\leq N_\alpha(\omega;[b,c])$. Therefore,
\[
\sum_{j=i}^{N_\alpha(\omega;[a,c])-1}
\omega(\tau_j,\tau_{j+1})
\leq\alpha N_\alpha(\omega;[b,c]).
\]
Adding the two estimates and dividing by $\alpha$ yields
\[
N_\alpha(\omega;[a,c])
\leq N_\alpha(\omega;[a,b])
   +N_\alpha(\omega;[b,c])+1.
\]
The estimate for a finite partition follows by induction.
\end{proof}

\begin{theorem}[Exponential integrability of the greedy partition]
\label{thm:Lyons-Catter}
Under the covariance assumptions stated above, for every $\alpha>0$,
the greedy partition count $N_\alpha(\mathbf{W};[0,T])$ satisfies
\[
\mathbb{E}_W\!\left[
\exp\!\left(\lambda N_\alpha(\mathbf{W};[0,T])\right)
\right]<\infty
\qquad \text{for every }\lambda>0.
\]
This follows from \cite[Theorem~6.3 and Remark~6.4]{CassLittererLyons2013}.
\end{theorem}
\begin{proposition}[Rough integral estimate via greedy partitions]
\label{prop:rough-integral-greedy}
Let $2<p<3$, let $\mathbf{Z}$ be a geometric $p$-rough path
over $\mathbb{R}^d$, and let
$F\in C_b^2(\mathbb{R}^d;\mathcal{L}(\mathbb{R}^d,\mathbb{R}^e))$.
For every $\alpha>0$, there exists a constant
$C=C(p,\alpha,\|F\|_{C_b^2})$ such that
\begin{equation}
\label{eq:rough-integral-greedy}
\left|\int_s^t F(Z_r)\,d\mathbf{Z}_r\right|
\leq
C\left(1+N_\alpha(\mathbf{Z};[s,t])\right),
\qquad 0\leq s<t\leq T,
\end{equation}
where $N_\alpha(\mathbf{Z};[s,t])$ is the greedy partition
count associated with the control
$\omega_{\mathbf{Z}}(u,v)
=\|\mathbf{Z}\|_{p\text{-var};[u,v]}^p$
at threshold $\alpha$.
This estimate follows by applying
\cite[Section~11.2.3, equation~(11.10)]{FrizHairer2020}
on each interval of the greedy partition and summing.
\end{proposition}
\section{General estimates for rough differential equations}\label{subsec:general}
These estimates are used in Section~\ref{sec:derv} and Section~\ref{sec:integra}.
\begin{lemma}[Concatenation inequalities for a controlled path]
\label{lem:chen}
Let \(X\colon[0,T]\to\R^d\) be a path of finite \(p\)-variation and let
\((Y,Y')\in\mathcal D_X^p([0,T];\R^m)\) be a path controlled by \(X\), with remainder
\[
  R^Y_{a,b}:=Y_{a,b}-Y'_aX_{a,b}.
\]
Then, for all \(0\leq a\leq u\leq v\leq b\leq T\),
\begin{equation}
\label{eq:recollement}
  \|Y\|_{p\text{-var};[a,v]}-\|Y\|_{p\text{-var};[a,u]}
  \leq\|Y\|_{p\text{-var};[u,v]},
  \qquad
  \|Y'\|_{p\text{-var};[a,v]}-\|Y'\|_{p\text{-var};[a,u]}
  \leq\|Y'\|_{p\text{-var};[u,v]},
\end{equation}
and
\begin{equation}
\label{eq:recollement-reste}
  \|R^Y\|_{\frac p2\text{-var};[a,v]}-\|R^Y\|_{\frac p2\text{-var};[a,u]}
  \leq
  \|R^Y\|_{\frac p2\text{-var};[u,v]}
  +\|Y'\|_{p\text{-var};[a,u]}\|X\|_{p\text{-var};[u,v]}.
\end{equation}
\end{lemma}

\begin{proof}
Let \(\Pi=\{a=t_0<t_1<\cdots<t_N=v\}\) be a partition of \([a,v]\). If \(u\in\Pi\), the
estimates are immediate; we therefore assume \(u\notin\Pi\), and denote by
\(k\in\{0,\dots,N-1\}\) the unique index such that \(t_k<u<t_{k+1}\).

Since \(Y\) is a path, its increments are additive:
\(Y_{t_k,t_{k+1}}=Y_{t_k,u}+Y_{u,t_{k+1}}\). Minkowski's inequality in
\(\ell^p\) then gives
\begin{multline*}
  \left(\sum_{i=0}^{N-1}|Y_{t_i,t_{i+1}}|^p\right)^{1/p}
  \leq
  \left(\sum_{i=0}^{k-1}|Y_{t_i,t_{i+1}}|^p+|Y_{t_k,u}|^p\right)^{1/p}
  +\left(|Y_{u,t_{k+1}}|^p+\sum_{i=k+1}^{N-1}|Y_{t_i,t_{i+1}}|^p\right)^{1/p}
  \leq
  \|Y\|_{p\text{-var};[a,u]}+\|Y\|_{p\text{-var};[u,v]}.
\end{multline*}
Taking the supremum over all partitions of \([a,v]\), we obtain the first
inequality of \eqref{eq:recollement}; the second one is obtained in the same way for \(Y'\).

On the other hand, Chen's relation for the controlled remainder reads
\[
  R^Y_{r,t}=R^Y_{r,c}+R^Y_{c,t}+Y'_{r,c}X_{c,t},
  \qquad r\leq c\leq t,
\]
and gives in particular
\(R^Y_{t_k,t_{k+1}}=R^Y_{t_k,u}+R^Y_{u,t_{k+1}}+Y'_{t_k,u}X_{u,t_{k+1}}\).
Applying this time Minkowski's inequality in \(\ell^{p/2}\), and bounding
\(|Y'_{t_k,u}X_{u,t_{k+1}}|\leq\|Y'\|_{p\text{-var};[a,u]}\|X\|_{p\text{-var};[u,v]}\),
we get
\[
  \left(\sum_{i=0}^{N-1}|R^Y_{t_i,t_{i+1}}|^{\frac p2}\right)^{2/p}
  \leq
  \|R^Y\|_{\frac p2\text{-var};[a,u]}
  +\|R^Y\|_{\frac p2\text{-var};[u,v]}
  +\|Y'\|_{p\text{-var};[a,u]}\|X\|_{p\text{-var};[u,v]}.
\]
We take the supremum over the partitions of \([a,v]\), then subtract
\(\|R^Y\|_{\frac p2\text{-var};[a,u]}\): this is \eqref{eq:recollement-reste}.
\end{proof}

\begin{lemma}[Concatenation at both levels]
\label{lem:recollement-deux-niveaux}
Let \(\mathbf Z=(Z,\ZZ)\) be a rough path of finite \(p\)-variation. For all
\(u\leq v\leq w\),
\begin{equation}
\label{eq:recollement-niveau1}
  \|Z\|_{p\text{-var};[u,w]}
  \leq\|Z\|_{p\text{-var};[u,v]}+\|Z\|_{p\text{-var};[v,w]},
\end{equation}
\begin{equation}
\label{eq:recollement-niveau2}
  \|\ZZ\|_{\frac p2\text{-var};[u,w]}
  \leq\|\ZZ\|_{\frac p2\text{-var};[u,v]}+\|\ZZ\|_{\frac p2\text{-var};[v,w]}
     +\|Z\|_{p\text{-var};[u,v]}\,\|Z\|_{p\text{-var};[v,w]} .
\end{equation}
\end{lemma}
\begin{proof}
Let \(\pi=\{u=t_0<\cdots<t_M=w\}\) be a subdivision of \([u,w]\). If \(v\in\pi\), the
estimates are immediate; otherwise, let \(j_0\) be the unique index such that
\(t_{j_0}<v<t_{j_0+1}\).
At the first level, the additivity \(Z_{t_{j_0},t_{j_0+1}}=Z_{t_{j_0},v}+Z_{v,t_{j_0+1}}\)
and Minkowski's inequality in \(\ell^{p}\) give
\begin{equation*}
  \Bigl(\sum_{j=0}^{M-1}\bigl|Z_{t_j,t_{j+1}}\bigr|^{p}\Bigr)^{1/p}
  \leq\|Z\|_{p\text{-var};[u,v]}+\|Z\|_{p\text{-var};[v,w]} .
\end{equation*}
We take the supremum over the subdivisions of \([u,w]\): this is
\eqref{eq:recollement-niveau1}.

At the second level, Chen's relation reads
\begin{equation*}
  \ZZ_{t_{j_0},t_{j_0+1}}=\ZZ_{t_{j_0},v}+\ZZ_{v,t_{j_0+1}}+Z_{t_{j_0},v}\otimes Z_{v,t_{j_0+1}},
  \qquad u\leq t_{j_0}\leq v\leq t_{j_0+1}\leq w.
\end{equation*}
Applying this time Minkowski's inequality in \(\ell^{p/2}\), and
bounding
\(\bigl|Z_{t_{j_0},v}\otimes Z_{v,t_{j_0+1}}\bigr|
\leq\|Z\|_{p\text{-var};[u,v]}\|Z\|_{p\text{-var};[v,w]}\), we get
\begin{equation*}
  \Bigl(\sum_{j=0}^{M-1}\bigl|\ZZ_{t_j,t_{j+1}}\bigr|^{\frac p2}\Bigr)^{2/p}
  \leq\|\ZZ\|_{\frac p2\text{-var};[u,v]}+\|\ZZ\|_{\frac p2\text{-var};[v,w]}
     +\|Z\|_{p\text{-var};[u,v]}\|Z\|_{p\text{-var};[v,w]} .
\end{equation*}
We take the supremum over the subdivisions of \([u,w]\): this is
\eqref{eq:recollement-niveau2}.
\end{proof}

\begin{lemma}
\label{lem:omega-vs-Nalpha}
Let \(\alpha>0\). With
\(\omega_{\mathbf Z}(u,v):=\|Z\|_{p\text{-var};[u,v]}^{p}
+\|\ZZ\|_{\frac p2\text{-var};[u,v]}^{p/2}\), we have
\begin{equation}
\label{eq:omega-vs-Nalpha}
  \omega_{\mathbf Z}(s,T)
  \leq
  2\,\alpha\,\Bigl(N_{\alpha,[s,T]}(\mathbf Z)+1\Bigr)^{p}.
\end{equation}
\end{lemma}
Bounds of this type are standard, see e.g. \cite{CassLittererLyons2013,FrizRiedel2013};
we include the short proof for completeness.

\begin{proof}
Set \(N:=N_{\alpha,[s,T]}(\mathbf Z)\) and let
\begin{equation}
\label{eq:partition-gloutonne-B}
  s=z_0<z_1<\cdots<z_N<z_{N+1}=T
\end{equation}
be the greedy partition of \(\omega_{\mathbf Z}\) on \([s,T]\) with resolution
\(\alpha\), so that \(\omega_{\mathbf Z}(z_i,z_{i+1})\leq\alpha\) and therefore
\begin{equation}
\label{eq:blocs}
  \|Z\|_{p\text{-var};[z_i,z_{i+1}]}\leq\alpha^{1/p},
  \qquad
  \|\ZZ\|_{\frac p2\text{-var};[z_i,z_{i+1}]}\leq\alpha^{2/p},
  \qquad i=0,\dots,N .
\end{equation}

\medskip\noindent\textbf{Step 1 (first level).}
Iterating \eqref{eq:recollement-niveau1} over the \(N+1\) blocks of
\eqref{eq:partition-gloutonne-B}, then using \eqref{eq:blocs},
\begin{equation}
\label{eq:niveau1-final}
  \|Z\|_{p\text{-var};[s,T]}
  \leq\sum_{i=0}^{N}\|Z\|_{p\text{-var};[z_i,z_{i+1}]}
  \leq\alpha^{1/p}\,(N+1),
  \qquad\text{hence}\qquad
  \|Z\|_{p\text{-var};[s,T]}^{p}\leq\alpha\,(N+1)^{p}.
\end{equation}

\medskip\noindent\textbf{Step 2 (second level, by induction).}
Set \(A_i:=\|\ZZ\|_{\frac p2\text{-var};[s,z_i]}\), so that \(A_0=0\).
The concatenation inequality \eqref{eq:recollement-niveau2} applied to \((s,z_i,z_{i+1})\)
gives
\[
  A_{i+1}
  \leq A_i
   +\|\ZZ\|_{\frac p2\text{-var};[z_i,z_{i+1}]}
   +\|Z\|_{p\text{-var};[s,z_i]}\,\|Z\|_{p\text{-var};[z_i,z_{i+1}]} .
\]
Now \eqref{eq:niveau1-final} applied on \([s,z_i]\) gives
\(\|Z\|_{p\text{-var};[s,z_i]}\leq i\,\alpha^{1/p}\); together with \eqref{eq:blocs},
\begin{equation}
\label{eq:recurrence-A}
  A_{i+1}\leq A_i+\alpha^{2/p}+i\,\alpha^{2/p}=A_i+(i+1)\,\alpha^{2/p} .
\end{equation}
Summing \eqref{eq:recurrence-A} from \(i=0\) to \(i=N\),
\begin{equation*}
  \|\ZZ\|_{\frac p2\text{-var};[s,T]}=A_{N+1}
  \leq\alpha^{2/p}\sum_{i=0}^{N}(i+1)
  =\alpha^{2/p}\,\frac{(N+1)(N+2)}{2},
\end{equation*}
and raising to the power \(p/2\),
\begin{equation}
\label{eq:niveau2-puissance}
  \|\ZZ\|_{\frac p2\text{-var};[s,T]}^{p/2}
  \leq\alpha\left(\frac{(N+1)(N+2)}{2}\right)^{p/2}
  \leq2^{-p/2}\Bigl(1+\tfrac{1}{N+1}\Bigr)^{p/2}\alpha\,(N+1)^{p}
  \leq\alpha\,(N+1)^{p}.
\end{equation}

\medskip\noindent\textbf{Step 3 (conclusion).}
Adding \eqref{eq:niveau1-final} and \eqref{eq:niveau2-puissance},
\[
  \omega_{\mathbf Z}(s,T)
  =\|Z\|_{p\text{-var};[s,T]}^{p}+\|\ZZ\|_{\frac p2\text{-var};[s,T]}^{p/2}
  \leq2\,\alpha\,(N+1)^{p},
\]
which is \eqref{eq:omega-vs-Nalpha}.
\end{proof}

\begin{lemma}[Estimate of the solution and of its controlled remainder]
\label{lem:estimation-solution-reste}
Let \(\mathbf Z=(Z,\ZZ)\) be a geometric rough path of finite \(p\)-variation on
\([0,T]\) with values in \(\R^{m+n}\). We consider the rough differential equation
\[
  X_t=x+\int_s^t b(X_r)\,dr+\sum_{i=1}^{m+n}\int_s^t\widehat V_i(X_r)\,d\mathbf Z_r^i,
  \qquad t\in[s,T],
\]
where \(b,\widehat V_1,\dots,\widehat V_{m+n}\in C_b^3(\R^e;\R^e)\). We introduce the
augmented driver
\[
  \overline Z_t:=(t,Z_t)\in\R^{1+m+n},
  \qquad\text{so that}\qquad
  \overline Z^0_{u,v}=v-u,
  \qquad
  \overline Z^i_{u,v}=Z^i_{u,v}\quad(1\leq i\leq m+n),
\]
and its rough path lift \(\overline{\mathbf Z}=(\overline Z,\overline{\ZZ})\), where
\(\overline{\ZZ}^{ij}_{u,v}:=\ZZ^{ij}_{u,v}\) for \(1\leq i,j\leq m+n\), and the
iterated integrals involving the time component are Young (Riemann--Stieltjes)
integrals:
\[
  \overline{\ZZ}^{00}_{u,v}:=\frac{(v-u)^2}{2},
  \qquad
  \overline{\ZZ}^{0j}_{u,v}:=\int_u^v(r-u)\,dZ^j_r,
  \qquad
  \overline{\ZZ}^{j0}_{u,v}:=\int_u^vZ^j_{u,r}\,dr,
  \qquad 1\leq j\leq m+n.
\]
We also introduce the augmented fields \(\overline V_0=b\) and
\(\overline V_i=\widehat V_i\) \((1\leq i\leq m+n)\). Let \(\overline\omega\) be a
control associated with \(\overline{\mathbf Z}\), that is, such that
\[
  |v-u|\lesssim\overline\omega(u,v)^{1/p},
  \qquad
  \|\overline Z\|_{p\text{-var};[u,v]}\lesssim\overline\omega(u,v)^{1/p},
  \qquad
  \|\overline{\ZZ}\|_{\frac p2\text{-var};[u,v]}\lesssim\overline\omega(u,v)^{2/p}.
\]
Set \(\Omega:=\overline\omega(a,b)\) and \(A_\Omega:=1+\Omega^{1-\frac1p}\).
Then, for all \([u,v]\subseteq[a,b]\subseteq[0,T]\),
\begin{equation}
\label{eq:estimation-X-pvar}
  \|X\|_{p\text{-var};[u,v]}\lesssim A_\Omega\,\overline\omega(u,v)^{1/p},
\end{equation}
and, if the controlled remainder relative to the augmented driver is defined by
\[
  R^X_{u,v}:=X_{u,v}-b(X_u)(v-u)-\sum_{i=1}^{m+n}\widehat V_i(X_u)Z^i_{u,v},
\]
then
\begin{equation}
\label{eq:estimation-RX}
  \|R^X\|_{\frac p2\text{-var};[u,v]}
  \lesssim
  \exp\bigl(C\overline\omega(u,v)\bigr)\bigl(1+\Omega^{1/p}\bigr)A_\Omega^2\,
  \overline\omega(u,v)^{2/p}.
\end{equation}
Here \(C>0\) and the implicit constants depend only on \(p\), on the dimensions and on
the \(C_b^3\) norms of \(b,\widehat V_1,\dots,\widehat V_{m+n}\); in particular
they are independent of \(\overline\omega\), \(u\), \(v\), \(a\) and \(b\).
\end{lemma}

\begin{proof}
\medskip\noindent\textbf{Step 1 (\(p\)-variation of \(X\)).}
For \(s\leq u<v\leq T\), we have
\(X_{u,v}=\int_u^v b(X_r)\,dr+\sum_i\int_u^v\widehat V_i(X_r)\,d\mathbf Z_r^i\). The
boundedness of \(b\) gives \(\bigl|\int_u^v b(X_r)\,dr\bigr|\lesssim|v-u|\lesssim
\overline\omega(u,v)^{1/p}\), while the rough integral estimate
(Proposition~\ref{prop:itegra}) gives
\[
  \left|\sum_{i=1}^{m+n}\int_u^v\widehat V_i(X_r)\,d\mathbf Z_r^i\right|
  \lesssim
  \|Z\|_{p\text{-var};[u,v]}\vee\|Z\|^p_{p\text{-var};[u,v]}
  \lesssim
  \overline\omega(u,v)^{1/p}+\overline\omega(u,v)
  \lesssim
  A_\Omega\,\overline\omega(u,v)^{1/p}.
\]
Hence, for every partition \(\pi=\{u=t_0<\cdots<t_N=v\}\) of \([u,v]\),
\(\sum_k|X_{t_k,t_{k+1}}|^p\lesssim A_\Omega^p\sum_k\overline\omega(t_k,t_{k+1})
\leq A_\Omega^p\,\overline\omega(u,v)\), and \eqref{eq:estimation-X-pvar} follows by taking
the supremum.

\medskip\noindent\textbf{Step 2 (decomposition of the remainder \(R^X\)).}
By definition,
\[
  R^X_{u,v}
  =\int_u^v\bigl(b(X_r)-b(X_u)\bigr)dr
  +\sum_{i=1}^{m+n}\left(\int_u^v\widehat V_i(X_r)\,d\mathbf Z_r^i-\widehat V_i(X_u)Z^i_{u,v}\right).
\]
For the drift term,
\(\bigl|\int_u^v(b(X_r)-b(X_u))dr\bigr|\lesssim|v-u|\sup_{r\in[u,v]}|X_r-X_u|
\lesssim\overline\omega(u,v)^{1/p}\|X\|_{p\text{-var};[u,v]}\); hence, by
\eqref{eq:estimation-X-pvar},
\begin{equation}
\label{eq:reste-drift}
  \left\|\int_\cdot^\cdot\bigl(b(X_r)-b(X_\cdot)\bigr)dr\right\|_{\frac p2\text{-var};[u,v]}
  \lesssim
  A_\Omega\,\overline\omega(u,v)^{2/p}.
\end{equation}

\medskip\noindent\textbf{Step 3 (the controlled path \(Y^i=\widehat V_i(X)\)).}
Fix \(i\) and set \(Y^i_t:=\widehat V_i(X_t)\). Its Gubinelli derivative
with respect to the augmented driver is
\(\bigl((Y^i)'_u\bigr)^j=D\widehat V_i(X_u)\overline V_j(X_u)\),
\(0\leq j\leq m+n\). By boundedness of the fields and of their derivatives,
\(\|(Y^i)'\|_{\infty;[u,v]}\lesssim1\); since \(x\mapsto D\widehat V_i(x)\overline
V_j(x)\) is Lipschitz,
\(\|(Y^i)'\|_{p\text{-var};[u,v]}\lesssim\|X\|_{p\text{-var};[u,v]}
\lesssim A_\Omega\overline\omega(u,v)^{1/p}\). Finally, Taylor's formula gives
\[
  R^{Y^i}_{u,v}
  =D\widehat V_i(X_u)R^X_{u,v}
  +\int_0^1(1-\theta)D^2\widehat V_i(X_u+\theta X_{u,v})[X_{u,v},X_{u,v}]\,d\theta,
\]
whence \(|R^{Y^i}_{u,v}|\lesssim|R^X_{u,v}|+|X_{u,v}|^2\), and consequently
\begin{equation}
\label{eq:RY-simple}
  \|R^{Y^i}\|_{\frac p2\text{-var};[u,v]}
  \lesssim
  \|R^X\|_{\frac p2\text{-var};[u,v]}+A_\Omega^2\,\overline\omega(u,v)^{2/p}.
\end{equation}

\medskip\noindent\textbf{Step 4 (remainder of the rough integral).}
Set \(J^i_{u,v}:=\int_u^vY^i_r\,d\mathbf Z_r^i-Y^i_uZ^i_{u,v}\).
Proposition~\ref{prop:itegra} gives
\begin{multline*}
  \|J^i\|_{\frac p2\text{-var};[u,v]}
  \lesssim
  \|(Y^i)'\|_{\infty;[u,v]}\|\ZZ\|_{\frac p2\text{-var};[u,v]}
  +\|R^{Y^i}\|_{\frac p2\text{-var};[u,v]}\|Z\|_{p\text{-var};[u,v]}\\
  +\|(Y^i)'\|_{p\text{-var};[u,v]}\|\ZZ\|_{\frac p2\text{-var};[u,v]},
\end{multline*}
that is, with \eqref{eq:RY-simple} and the estimates of Step~3,
\[
  \|J^i\|_{\frac p2\text{-var};[u,v]}
  \lesssim
  \overline\omega(u,v)^{2/p}
  +\overline\omega(u,v)^{1/p}\|R^X\|_{\frac p2\text{-var};[u,v]}
  +A_\Omega^2\,\overline\omega(u,v)^{3/p}
  +A_\Omega\,\overline\omega(u,v)^{3/p}.
\]
Since \(\overline\omega(u,v)^{3/p}\leq\Omega^{1/p}\overline\omega(u,v)^{2/p}\) and
\(A_\Omega\geq1\), summing over \(i\) and using \eqref{eq:reste-drift}, we
obtain
\begin{equation}
\label{eq:increment-RX}
  \|R^X\|_{\frac p2\text{-var};[u,v]}
  \lesssim
  (1+\Omega^{1/p})A_\Omega^2\,\overline\omega(u,v)^{2/p}
  +\overline\omega(u,v)^{1/p}\|R^X\|_{\frac p2\text{-var};[u,v]}.
\end{equation}

\medskip\noindent\textbf{Step 5 (application of the rough Gronwall lemma).}
Let \(0\leq a\leq u\leq r_1 \leq r_2 \leq v\leq b\leq T\). By Step~3, the assumption on
\(\overline\omega\) and \eqref{eq:increment-RX}, we have
\begin{align}
\label{eq:RX-bloc}
  \bigl\|R^{X}\bigr\|_{\frac p2\text{-var};[r_{1},r_{2}]}
  &\lesssim\bigl(1+\Omega^{1/p}\bigr)A_{\Omega}^{2}\,\overline\omega(r_{1},r_{2})^{2/p}
   +\overline\omega(r_{1},r_{2})^{1/p}\,
    \bigl\|R^{X}\bigr\|_{\frac p2\text{-var};[r_{1},r_{2}]},
\end{align}
and
\begin{align}
\label{eq:Xprime-ZZ}
  \bigl\|X'\bigr\|_{p\text{-var};[u,r_{1}]}\,
  \bigl\|Z\bigr\|_{p\text{-var};[r_{1},r_{2}]}
  &\lesssim A_{\Omega}\,\overline\omega(u,r_{1})^{1/p}\,\overline\omega(r_{1},r_{2})^{1/p}
   \;\lesssim\;A_{\Omega}\,\Omega^{1/p}\,\overline\omega(r_{1},r_{2})^{1/p}.
\end{align}

\medskip
\noindent By Lemma~\ref{lem:chen},
\begin{equation*}
  \bigl\|R^{X}\bigr\|_{\frac p2\text{-var};[u,r_{2}]}
  \leq
  \bigl\|R^{X}\bigr\|_{\frac p2\text{-var};[u,r_{1}]}
  +\bigl\|R^{X}\bigr\|_{\frac p2\text{-var};[r_{1},r_{2}]}
  +\bigl\|X'\bigr\|_{p\text{-var};[u,r_{1}]}\,
   \bigl\|Z\bigr\|_{p\text{-var};[r_{1},r_{2}]},
\end{equation*}
whence, plugging in \eqref{eq:RX-bloc} and \eqref{eq:Xprime-ZZ} (and using
\(\|R^X\|_{\frac p2\text{-var};[r_1,r_2]}\leq\|R^X\|_{\frac p2\text{-var};[u,r_2]}\),
\(\overline\omega(r_1,r_2)^{2/p}\leq\Omega^{1/p}\,\overline\omega(r_1,r_2)^{1/p}\) and
\(A_\Omega\geq1\)),
\begin{align}
  \bigl\|R^{X}\bigr\|_{\frac p2\text{-var};[u,r_{2}]}
  -\bigl\|R^{X}\bigr\|_{\frac p2\text{-var};[u,r_{1}]}
  &\lesssim\overline\omega(r_{1},r_{2})^{1/p}
   \Bigl[\bigl\|R^{X}\bigr\|_{\frac p2\text{-var};[u,r_{2}]}
        +\bigl(1+\Omega^{1/p}\bigr)A_{\Omega}^{2}\,\Omega^{1/p}
        +\Omega^{1/p}A_{\Omega}\Bigr]\notag\\[4pt]
  &\lesssim\overline\omega(r_{1},r_{2})^{1/p}
   \Bigl[\bigl\|R^{X}\bigr\|_{\frac p2\text{-var};[u,r_{2}]}
        +\bigl(1+\Omega^{1/p}\bigr)A_{\Omega}^{2}\,\Omega^{1/p}\Bigr]. \label{eq:iteration-RX}
\end{align}
We then apply the rough Gronwall lemma (Lemma~\ref{lem:gronwall-rugueux}) on \([u,v]\),
with \(\omega_1=\overline\omega\), \(\kappa=p\) and \(\omega_2\equiv0\), to
\[
  G_t:=\|R^X\|_{\frac p2\text{-var};[u,t]}
       +(1+\Omega^{1/p})A_\Omega^2\Omega^{1/p},
  \qquad t\in[u,v],
\]
which satisfies
\[
  \delta G_{r_1,r_2}\leq C_0\,\overline\omega(r_1,r_2)^{1/p}\sup_{r\in[u,r_2]}G_r,
  \qquad u\leq r_1\leq r_2\leq v,
\]
for a constant \(C_0>0\) independent of \(\overline\omega\). Indeed, the additive
constant cancels in \(\delta G_{r_1,r_2}\), so that \(\delta G_{r_1,r_2}\) is exactly the
left-hand side of \eqref{eq:iteration-RX}, while the bracket on its right-hand side is
\(G_{r_2}\leq\sup_{r\in[u,r_2]}G_r\); \(C_0\) is the implicit constant in
\eqref{eq:iteration-RX}. With
\(L=\overline\omega(u,v)\) and
\(\theta=\min\bigl\{1,(\overline\omega(u,v)(2C_0e^2)^p)^{-1}\bigr\}\), we obtain, since
\(G\) is nondecreasing,
\[
  G_v\leq
  2\exp\!\left(\frac{\overline\omega(u,v)}{\theta L}\right)
  (1+\Omega^{1/p})A_\Omega^2\,\overline\omega(u,v)^{1/p}.
\]
If \(\theta=1\), then \(\overline\omega(u,v)/(\theta L)=1\); otherwise
\(\theta=(\overline\omega(u,v)(2C_0e^2)^p)^{-1}\) and hence
\(\overline\omega(u,v)/(\theta L)=(2C_0e^2)^p\overline\omega(u,v)\). In both cases,
there exists \(C>0\) independent of \(\overline\omega\) such that
\(\overline\omega(u,v)/(\theta L)\leq C\bigl(1+\overline\omega(u,v)\bigr)\), whence
\begin{equation}
\label{eq:RX-intermediaire}
  \|R^X\|_{\frac p2\text{-var};[u,v]}
  \lesssim
  \exp\bigl(C\overline\omega(u,v)\bigr)(1+\Omega^{1/p})A_\Omega^2\,
  \overline\omega(u,v)^{1/p}.
\end{equation}
Finally, plugging \eqref{eq:RX-intermediaire} into \eqref{eq:increment-RX} (up to
changing \(C\)), we obtain \eqref{eq:estimation-RX}.
\end{proof}

\begin{corollary}
\label{cor:bornes-Nalpha}
Under the assumptions of Lemma~\ref{lem:estimation-solution-reste}, for every
\(\alpha>0\) there exists \(C=C(p,\gamma,\alpha)\) such that, for every
\([u,v]\subseteq[s,T]\), setting \(N:=N_{\alpha,[u,v]}(\widehat\omega)\),
\begin{equation}
\label{eq:cor-conclusion}
  \|X\|_{p\text{-var};[u,v]}
  \;\lesssim\;(N+1)^{1-\frac1p}\,\widehat\omega(u,v)^{\frac1p},
  \qquad
  \bigl\|R^{X}\bigr\|_{\frac p2\text{-var};[u,v]}
  \;\lesssim\;(N+1)^{2-\frac2p}\,\widehat\omega(u,v)^{\frac2p}.
\end{equation}
\end{corollary}

\begin{proof}
Let \(\alpha>0\). Take the greedy partition of \(\widehat\omega\) on
\([u,v]\) with resolution \(\alpha\),
\begin{equation}
\label{eq:cor-partition}
  u=z_0<z_1<\cdots<z_{N+1}=v,
  \qquad
  \widehat\omega(z_i,z_{i+1})\leq\alpha
  \quad\text{for }i=0,\dots,N .
\end{equation}
We shall use twice Hölder's inequality in the following form: for
\(\theta\in(0,1]\) and \(a_0,\dots,a_N\geq0\),
\begin{equation}
\label{eq:cor-holder}
  \sum_{i=0}^{N}a_i^{\theta}
  \;\leq\;(N+1)^{1-\theta}\Bigl(\sum_{i=0}^{N}a_i\Bigr)^{\theta},
\end{equation}
applied to \(a_i=\widehat\omega(z_i,z_{i+1})\), whose sum is bounded by
\(\widehat\omega(u,v)\) by super-additivity.

\medskip\noindent\textbf{The solution.}
On each block, Lemma~\ref{lem:estimation-solution-reste} and \eqref{eq:cor-partition} give
\begin{equation*}
  \|X\|_{p\text{-var};[z_i,z_{i+1}]}
  \lesssim\bigl(1+\widehat\omega(z_i,z_{i+1})\bigr)^{1-\frac1p}
          \widehat\omega(z_i,z_{i+1})^{\frac1p}
  \lesssim_{\alpha}\widehat\omega(z_i,z_{i+1})^{\frac1p},
\end{equation*}
the constant depending on \(\alpha\) only through \((1+\alpha)^{1-1/p}\). By
subadditivity of the \(p\)-variation and then \eqref{eq:cor-holder} with
\(\theta=\tfrac1p\),
\begin{equation*}
  \|X\|_{p\text{-var};[u,v]}
  \leq\sum_{i=0}^{N}\|X\|_{p\text{-var};[z_i,z_{i+1}]}
  \lesssim\sum_{i=0}^{N}\widehat\omega(z_i,z_{i+1})^{\frac1p}
  \leq(N+1)^{1-\frac1p}\,\widehat\omega(u,v)^{\frac1p},
\end{equation*}
which is the first assertion of \eqref{eq:cor-conclusion}. Since the Gubinelli
derivative \(X'\) is a Lipschitz image of \(X\), we similarly have
\begin{equation}
\label{eq:cor-Xprime}
  \|X'\|_{p\text{-var};[u,z_i]}
  \lesssim\|X\|_{p\text{-var};[u,z_i]}
  \lesssim(N+1)^{1-\frac1p}\,\widehat\omega(u,v)^{\frac1p}.
\end{equation}

\medskip\noindent\textbf{The remainder.}
Lemma~\ref{lem:estimation-solution-reste} gives on each block
\(\|R^{X}\|_{\frac p2\text{-var};[z_i,z_{i+1}]}
\lesssim\widehat\omega(z_i,z_{i+1})^{\frac2p}\). Set
\(A_i:=\|R^{X}\|_{\frac p2\text{-var};[u,z_i]}\), so that \(A_0=0\). Chen's
relation for the remainder gives
\begin{equation*}
  A_{i+1}\leq A_i
   +\bigl\|R^{X}\bigr\|_{\frac p2\text{-var};[z_i,z_{i+1}]}
   +\|X'\|_{p\text{-var};[u,z_i]}\,\|Z\|_{p\text{-var};[z_i,z_{i+1}]},
\end{equation*}
and then, with \eqref{eq:cor-Xprime} and
\(\|Z\|_{p\text{-var};[z_i,z_{i+1}]}\leq\widehat\omega(z_i,z_{i+1})^{\frac1p}\),
\begin{equation*}
  A_{i+1}\leq A_i
   +C\,\widehat\omega(z_i,z_{i+1})^{\frac2p}
   +C\,(N+1)^{1-\frac1p}\,\widehat\omega(u,v)^{\frac1p}\,
     \widehat\omega(z_i,z_{i+1})^{\frac1p} .
\end{equation*}
Summing from \(i=0\) to \(i=N\), then applying \eqref{eq:cor-holder} with
\(\theta=\tfrac2p\) to the first sum and \(\theta=\tfrac1p\) to the second one,
\begin{align*}
  \bigl\|R^{X}\bigr\|_{\frac p2\text{-var};[u,v]}=A_{N+1}
  \;\lesssim\;&\sum_{i=0}^{N}\widehat\omega(z_i,z_{i+1})^{\frac2p}
   +(N+1)^{1-\frac1p}\widehat\omega(u,v)^{\frac1p}
    \sum_{i=0}^{N}\widehat\omega(z_i,z_{i+1})^{\frac1p}\\
  \;\lesssim\;&(N+1)^{1-\frac2p}\,\widehat\omega(u,v)^{\frac2p}
   +(N+1)^{2-\frac2p}\,\widehat\omega(u,v)^{\frac2p}
  \;\lesssim\;(N+1)^{2-\frac2p}\,\widehat\omega(u,v)^{\frac2p},
\end{align*}
the second term dominating the first one. \qedhere
\end{proof}

\begin{lemma}[Variation estimates for solutions and their remainders]
\label{lem:estimation-variation}
Let \(\varepsilon\in[-1,1]\), let
\(\mathbf Z^{0}=(Z^{0},\ZZ^{0})\) and
\(\mathbf Z^{\varepsilon}=(Z^{\varepsilon},\ZZ^{\varepsilon})\) be two geometric
\(p\)-rough paths on \([s,T]\) with values in \(\R^{k}\), and let
\(V=(V_1,\dots,V_k)\) be vector fields on \(\R^{d}\) of class \(C_b^{3}\). Consider the
solutions
\begin{equation*}
  X_t=x+\int_s^{t}V(X_r)\,d\mathbf Z_r^{0},
  \qquad
  X_t^{\varepsilon}=x+\int_s^{t}V(X_r^{\varepsilon})\,d\mathbf Z_r^{\varepsilon},
  \qquad t\in[s,T],
\end{equation*}
with Gubinelli derivatives \(X'=V(X)\), \((X^{\varepsilon})'=V(X^{\varepsilon})\) and
remainders \(R^{X}_{u,v}:=X_{u,v}-V(X_u)Z^{0}_{u,v}\),
\(R^{X^{\varepsilon}}_{u,v}:=X^{\varepsilon}_{u,v}-V(X^{\varepsilon}_u)Z^{\varepsilon}_{u,v}\).
Assume that there exist a control \(\tomega\) on \([s,T]\) and a constant \(K\geq1\)
such that, for all \(s\leq u\leq v\leq T\),
\begin{align}
\label{eq:ev-hyp1}
  \bigl\|Z^{0}\bigr\|_{p\text{-var};[u,v]}^{p}
  +\bigl\|\ZZ^{0}\bigr\|_{\frac p2\text{-var};[u,v]}^{p/2}
  &\leq K\,\tomega(u,v),\\
\label{eq:ev-hyp2}
  \bigl\|Z^{\varepsilon}\bigr\|_{p\text{-var};[u,v]}^{p}
  +\bigl\|\ZZ^{\varepsilon}\bigr\|_{\frac p2\text{-var};[u,v]}^{p/2}
  &\leq K\,\tomega(u,v),\\
\label{eq:ev-hyp3}
  \bigl\|Z^{0}-Z^{\varepsilon}\bigr\|_{p\text{-var};[u,v]}
  &\leq K\,|\varepsilon|\,\tomega(u,v)^{1/p},\\
\label{eq:ev-hyp4}
  \bigl\|\ZZ^{0}-\ZZ^{\varepsilon}\bigr\|_{\frac p2\text{-var};[u,v]}
  &\leq K\,|\varepsilon|\,\tomega(u,v)^{2/p}.
\end{align}
Then there exists a constant \(C_0\), depending only on \(p\), \(V\) and \(K\) (in
particular independent of \(\varepsilon\) and of \(\tomega\)), such that, for every
\([u,v]\subseteq[s,T]\),
\begin{equation}
\label{eq:ev-conclusion}
  \bigl\|X-X^{\varepsilon}\bigr\|_{p\text{-var};[u,v]}
  +\bigl\|X'-(X^{\varepsilon})'\bigr\|_{p\text{-var};[u,v]}
  \lesssim
  |\varepsilon|\,\tomega(u,v)^{1/p}
  \exp\Bigl(C_0\,N_{1,[s,T]}(\tomega)\Bigr),
\end{equation}
\begin{equation}
\label{eq:ev-conclusion2}
  \bigl\|R^{X}-R^{X^{\varepsilon}}\bigr\|_{\frac p2\text{-var};[u,v]}
  \lesssim
  |\varepsilon|\,\tomega(u,v)^{2/p}
  \exp\Bigl(C_0\,N_{1,[s,T]}(\tomega)\Bigr).
\end{equation}
Moreover, for every \(\psi\in C_b^{3}\),
\begin{equation}
\label{eq:ev-conclusion-integrale}
  \left\|\int_s^{\,\cdot}\psi(X_r^{\varepsilon})\,d\mathbf Z_r^{\varepsilon}
        -\int_s^{\,\cdot}\psi(X_r)\,d\mathbf Z_r^{0}\right\|_{p\text{-var};[s,T]}
  \lesssim
  |\varepsilon|\exp\Bigl(C_0\,N_{1,[s,T]}(\tomega)\Bigr).
\end{equation}
Here the implicit constants depend only on \(p\), \(V\), \(K\) (and on \(\psi\) in
\eqref{eq:ev-conclusion-integrale}).
\end{lemma}

\begin{proof}
The constant \(C\) changes from line to line and never depends on \(\varepsilon\) or on
\(\tomega\). Throughout the proof we write
\[
  \mathcal N:=N_{1,[s,T]}(\tomega)
\]
for the number of greedy jumps of \(\tomega\) at the resolution \(1\); it should not be
confused with the number \(M\) of blocks of the partition \eqref{eq:ev-partition} below.

\medskip
\noindent\textbf{Step 1 (Gubinelli derivatives and remainders on \([s,T]\)).}
By Proposition~\ref{prop:stabilite-caracteristique}, there exists \(L>0\) such that, if
\begin{equation*}
  \bigl\|Z^{0}\bigr\|_{p\text{-var};[u,v]}^{p}
  +\bigl\|\ZZ^{0}\bigr\|_{\frac p2\text{-var};[u,v]}^{p/2}
  +\bigl\|Z^{\varepsilon}\bigr\|_{p\text{-var};[u,v]}^{p}
  +\bigl\|\ZZ^{\varepsilon}\bigr\|_{\frac p2\text{-var};[u,v]}^{p/2}\leq L,
\end{equation*}
then
\begin{equation}
\label{eq:ev-locale}
  \bigl\|(X^{\varepsilon})'-X'\bigr\|_{p\text{-var};[u,v]}
  +\bigl\|R^{X}-R^{X^{\varepsilon}}\bigr\|_{\frac p2\text{-var};[u,v]}
  \lesssim
  \bigl|X_u-X_u^{\varepsilon}\bigr|
  +\rho_{p\text{-var};[u,v]}\bigl(\mathbf Z^{0},\mathbf Z^{\varepsilon}\bigr).
\end{equation}
Now \eqref{eq:ev-hyp1}--\eqref{eq:ev-hyp2} give
\[
  \bigl\|Z^{0}\bigr\|_{p\text{-var};[u,v]}^{p}
  +\bigl\|\ZZ^{0}\bigr\|_{\frac p2\text{-var};[u,v]}^{p/2}
  +\bigl\|Z^{\varepsilon}\bigr\|_{p\text{-var};[u,v]}^{p}
  +\bigl\|\ZZ^{\varepsilon}\bigr\|_{\frac p2\text{-var};[u,v]}^{p/2}
  \leq2K\,\tomega(u,v).
\]
We therefore choose the greedy partition of \(\tomega\) with resolution \(L/(2K)\),
\begin{equation}
\label{eq:ev-partition}
  z_0=s<z_1<\cdots<z_{M+1}=T,
  \qquad
  M:=N_{\frac{L}{2K},[s,T]}(\tomega),
\end{equation}
so that \(2K\,\tomega(z_i,z_{i+1})\leq L\) and \eqref{eq:ev-locale} applies on each
\([z_i,z_{i+1}]\):
\begin{equation}
\label{eq:ev-locale-bloc}
  \bigl\|(X^{\varepsilon})'-X'\bigr\|_{p\text{-var};[z_i,z_{i+1}]}
  +\bigl\|R^{X}-R^{X^{\varepsilon}}\bigr\|_{\frac p2\text{-var};[z_i,z_{i+1}]}
  \lesssim
  \bigl|X_{z_i}^{\varepsilon}-X_{z_i}\bigr|
  +\rho_{p\text{-var};[z_i,z_{i+1}]}\bigl(\mathbf Z^{0},\mathbf Z^{\varepsilon}\bigr).
\end{equation}
We bound the two terms on the right-hand side separately. On the one hand,
\eqref{eq:ev-hyp3}--\eqref{eq:ev-hyp4} and \(\tomega(z_i,z_{i+1})\leq L/(2K)\) give
\begin{equation}
\label{eq:ev-rho-bloc}
  \rho_{p\text{-var};[z_i,z_{i+1}]}\bigl(\mathbf Z^{0},\mathbf Z^{\varepsilon}\bigr)
  =\bigl\|Z^{0}-Z^{\varepsilon}\bigr\|_{p\text{-var};[z_i,z_{i+1}]}
   +\bigl\|\ZZ^{0}-\ZZ^{\varepsilon}\bigr\|_{\frac p2\text{-var};[z_i,z_{i+1}]}
  \lesssim|\varepsilon| .
\end{equation}
On the other hand, recalling that \(\mathcal N=N_{1,[s,T]}(\tomega)\),
\begin{equation}
\label{eq:ev-cm-bloc}
  \bigl|X_{z_i}-X_{z_i}^{\varepsilon}\bigr|
  \leq\bigl\|X-X^{\varepsilon}\bigr\|_{\infty;[s,T]}
  \lesssim|\varepsilon|\exp\bigl(C\mathcal N\bigr).
\end{equation}
Indeed, by \eqref{eq:ev-hyp1}--\eqref{eq:ev-hyp2}, Lemma~\ref{lem:w1vsw2} (with the
resolution \(1\) for \(\tomega\)) gives
\(N_{K,[s,T]}(\mathbf Z^{0})+N_{K,[s,T]}(\mathbf Z^{\varepsilon})\leq2\mathcal N\);
Theorem~\ref{thm:lipschitz-locale} with the resolution \(K\) (same vector fields, same
initial condition), together with
\(\rho_{p\text{-var};[s,T]}(\mathbf Z^{0},\mathbf Z^{\varepsilon})
\leq2K|\varepsilon|\bigl(1+\tomega(s,T)\bigr)^{2/p}\) (by
\eqref{eq:ev-hyp3}--\eqref{eq:ev-hyp4}) and Lemma~\ref{lem:omega-vs-Nalpha}, then gives
\eqref{eq:ev-cm-bloc}; this is the argument of the proof of
Lemma~\ref{lem:cameron-martin}.

Summing \eqref{eq:ev-locale-bloc} over the \(M+1\) blocks, we first get
\begin{equation}
\label{eq:ev-Xprime}
  \bigl\|X'-(X^{\varepsilon})'\bigr\|_{p\text{-var};[s,T]}
  \leq\sum_{i=0}^{M}\bigl\|X'-(X^{\varepsilon})'\bigr\|_{p\text{-var};[z_i,z_{i+1}]}
  \lesssim|\varepsilon|(M+1)\exp\bigl(C\mathcal N\bigr).
\end{equation}
For the remainders, let
\(A_i:=\bigl\|R^{X}-R^{X^{\varepsilon}}\bigr\|_{\frac p2\text{-var};[s,z_i]}\).
For \(r\leq c\leq t\), Chen's relation for the remainders gives
\begin{equation*}
\begin{aligned}
  R_{r,t}^{X^{\varepsilon}}-R_{r,t}^{X}
  ={}&\bigl(R_{r,c}^{X^{\varepsilon}}-R_{r,c}^{X}\bigr)
     +\bigl(R_{c,t}^{X^{\varepsilon}}-R_{c,t}^{X}\bigr)\\
  &+\Bigl((X^{\varepsilon})'_{r,c}-X'_{r,c}\Bigr)Z_{c,t}^{\varepsilon}
    +X'_{r,c}\Bigl(Z_{c,t}^{\varepsilon}-Z_{c,t}^{0}\Bigr),
\end{aligned}
\end{equation*}
hence, by gluing,
\begin{equation*}
\begin{aligned}
  A_i\leq{}&A_{i-1}
   +\bigl\|R^{X^{\varepsilon}}-R^{X}\bigr\|_{\frac p2\text{-var};[z_{i-1},z_i]}\\
  &+\bigl\|(X^{\varepsilon})'-X'\bigr\|_{p\text{-var};[s,z_i]}
    \bigl\|Z^{\varepsilon}\bigr\|_{p\text{-var};[z_{i-1},z_i]}
   +\bigl\|X'\bigr\|_{p\text{-var};[s,z_i]}
    \bigl\|Z^{\varepsilon}-Z^{0}\bigr\|_{p\text{-var};[z_{i-1},z_i]} .
\end{aligned}
\end{equation*}
The first added term is bounded by \eqref{eq:ev-locale-bloc}, \eqref{eq:ev-rho-bloc}
and \eqref{eq:ev-cm-bloc}; the second one by \eqref{eq:ev-Xprime} and
\(\|Z^{\varepsilon}\|_{p\text{-var};[z_{i-1},z_i]}\lesssim1\); for the third one,
Lemma~\ref{lem:estimation-solution-reste} (bound \eqref{eq:estimation-X-pvar} on each
block of \eqref{eq:ev-partition}) and the partition \eqref{eq:ev-partition} give
\begin{equation*}
  \bigl\|X'\bigr\|_{p\text{-var};[s,T]}
  \lesssim\bigl\|X\bigr\|_{p\text{-var};[s,T]}
  \leq\sum_{i=0}^{M}\bigl\|X\bigr\|_{p\text{-var};[z_i,z_{i+1}]}
  \lesssim(M+1)\exp\bigl(C\mathcal N\bigr),
\end{equation*}
while \(\|Z^{\varepsilon}-Z^{0}\|_{p\text{-var};[z_{i-1},z_i]}\lesssim|\varepsilon|\)
by \eqref{eq:ev-rho-bloc}. Altogether,
\begin{equation*}
  A_i\leq A_{i-1}+C\,|\varepsilon|(M+1)\exp\bigl(C\mathcal N\bigr),
  \qquad i=1,\dots,M+1.
\end{equation*}
We sum these \(M+1\) steps, with \(A_0=0\), and use
Lemma~\ref{lem:N-change-resolution} to go back to the resolution \(1\): choosing
\(K\) large enough so that \(\tfrac{L}{2K}\leq1\), we get
\begin{equation*}
  M=N_{\frac{L}{2K},[s,T]}(\tomega)\lesssim N_{1,[s,T]}(\tomega)+1=\mathcal N+1 .
\end{equation*}
Then, the polynomial factors in \(M+1\) being absorbed by the exponential,
\begin{equation}
\label{eq:ev-restes-global}
  \bigl\|X'-(X^{\varepsilon})'\bigr\|_{p\text{-var};[s,T]}
  +\bigl\|R^{X}-R^{X^{\varepsilon}}\bigr\|_{\frac p2\text{-var};[s,T]}
  \lesssim|\varepsilon|\exp\bigl(C\mathcal N\bigr).
\end{equation}

\medskip
\noindent\textbf{Step 2 (\(p\)-variation of \(X-X^{\varepsilon}\)).}
Lemma~\ref{lem:stabilite-borne-implicite} applied to \(Y=X\),
\(\widetilde Y=X^{\varepsilon}\) gives
\begin{equation*}
\begin{aligned}
  \bigl\|X-X^{\varepsilon}\bigr\|_{p\text{-var};[u,v]}
  \leq{}&
  \bigl\|X'-(X^{\varepsilon})'\bigr\|_{\infty;[u,v]}\bigl\|Z^{0}\bigr\|_{p\text{-var};[u,v]}
  +\bigl\|(X^{\varepsilon})'\bigr\|_{\infty;[u,v]}\bigl\|Z^{0}-Z^{\varepsilon}\bigr\|_{p\text{-var};[u,v]}\\
  &+\bigl\|R^{X}-R^{X^{\varepsilon}}\bigr\|_{\frac p2\text{-var};[u,v]} .
\end{aligned}
\end{equation*}
With \eqref{eq:ev-restes-global}, \eqref{eq:ev-hyp1} and \eqref{eq:ev-hyp3},
\begin{equation}
\label{eq:ev-etape2}
  \bigl\|X-X^{\varepsilon}\bigr\|_{p\text{-var};[u,v]}
  \lesssim
  |\varepsilon|\,\tomega(u,v)^{1/p}\exp\bigl(C\mathcal N\bigr)
  +\bigl\|R^{X}-R^{X^{\varepsilon}}\bigr\|_{\frac p2\text{-var};[u,v]},
\end{equation}
and, by Lemma~\ref{lem:omega-vs-Nalpha} and \eqref{eq:ev-restes-global},
\begin{equation}
\label{eq:ev-etape2b}
  \bigl\|X-X^{\varepsilon}\bigr\|_{p\text{-var};[u,v]}
  \lesssim
  |\varepsilon|\,\exp\bigl(C\mathcal N\bigr).
\end{equation}

\medskip
\noindent\textbf{Step 3 (Bound on the remainders).}
Lemma~\ref{lem:stabilite-integration} gives
\begin{equation}
\label{eq:ev-etape3-brute}
\begin{aligned}
  \bigl\|R^{X}-R^{X^{\varepsilon}}\bigr\|_{\frac p2\text{-var};[u,v]}
  \lesssim{}&
   \bigl\|\Delta(V(X))'\bigr\|_{\infty;[u,v]}\bigl\|\ZZ^{0}\bigr\|_{\frac p2\text{-var};[u,v]}
  +\bigl\|\Delta(V(X))'\bigr\|_{p\text{-var};[u,v]}\bigl\|\ZZ^{0}\bigr\|_{\frac p2\text{-var};[u,v]}\\
  &+\bigl\|R^{V(X)}-R^{V(X^{\varepsilon})}\bigr\|_{\frac p2\text{-var};[u,v]}
    \bigl\|Z^{0}\bigr\|_{p\text{-var};[u,v]}\\
  &+\bigl\|(V(X^{\varepsilon}))'\bigr\|_{\infty;[u,v]}
    \bigl\|\ZZ^{0}-\ZZ^{\varepsilon}\bigr\|_{\frac p2\text{-var};[u,v]}\\
  &+\bigl\|(V(X^{\varepsilon}))'\bigr\|_{p\text{-var};[u,v]}
    \bigl\|\ZZ^{0}-\ZZ^{\varepsilon}\bigr\|_{\frac p2\text{-var};[u,v]}\\
  &+\bigl\|R^{V(X^{\varepsilon})}\bigr\|_{\frac p2\text{-var};[u,v]}
    \bigl\|Z^{0}-Z^{\varepsilon}\bigr\|_{p\text{-var};[u,v]},
\end{aligned}
\end{equation}
with \(\Delta(V(X))':=(V(X))'-(V(X^{\varepsilon}))'\).

Let \(F(y):=DV(y)V(y)\), so that \((V(X))'=F(X)\) and
\((V(X^{\varepsilon}))'=F(X^{\varepsilon})\). Then, by \eqref{eq:ev-cm-bloc},
\begin{equation}
\label{eq:ev-DeltaV-infini}
  \bigl\|\Delta(V(X))'\bigr\|_{\infty;[u,v]}
  \lesssim\bigl\|X-X^{\varepsilon}\bigr\|_{\infty;[s,T]}
  \lesssim|\varepsilon|\exp\bigl(C\mathcal N\bigr),
\end{equation}
and, by the mean value theorem applied to \(F\),
\begin{equation}
\label{eq:ev-DeltaV-pvar}
\begin{aligned}
  \bigl\|F(X)-F(X^{\varepsilon})\bigr\|_{p\text{-var};[u,v]}
  \lesssim{}&
  \|DF\|_{\infty}\bigl\|X-X^{\varepsilon}\bigr\|_{p\text{-var};[u,v]}\\
  &+\|D^{2}F\|_{\infty}\bigl\|X-X^{\varepsilon}\bigr\|_{\infty}
   \Bigl(\bigl\|X\bigr\|_{p\text{-var};[u,v]}+\bigl\|X^{\varepsilon}\bigr\|_{p\text{-var};[u,v]}\Bigr).
\end{aligned}
\end{equation}
By Corollary~\ref{cor:bornes-Nalpha}, Lemma~\ref{lem:omega-vs-Nalpha} and
\eqref{eq:ev-etape2b},
\begin{equation}
\label{eq:ev-normes-X}
\begin{aligned}
  \|X\|_{p\text{-var};[u,v]}&\leq\|X\|_{p\text{-var};[s,T]}\lesssim\exp(C\mathcal N),\\
  \bigl\|X^{\varepsilon}\bigr\|_{p\text{-var};[u,v]}
  &\leq\bigl\|X^{\varepsilon}\bigr\|_{p\text{-var};[s,T]}
  \leq\bigl\|X^{\varepsilon}-X\bigr\|_{p\text{-var};[s,T]}+\|X\|_{p\text{-var};[s,T]}
  \lesssim\exp(C\mathcal N).
\end{aligned}
\end{equation}
Similarly, with \eqref{eq:ev-restes-global},
\begin{equation}
\label{eq:ev-normes-RX}
\begin{aligned}
  \bigl\|R^{X}\bigr\|_{\frac p2\text{-var};[u,v]}
  &\leq\bigl\|R^{X}\bigr\|_{\frac p2\text{-var};[s,T]}\lesssim\exp(C\mathcal N),\\
  \bigl\|R^{X^{\varepsilon}}\bigr\|_{\frac p2\text{-var};[u,v]}
  &\leq\bigl\|R^{X^{\varepsilon}}-R^{X}\bigr\|_{\frac p2\text{-var};[s,T]}
   +\bigl\|R^{X}\bigr\|_{\frac p2\text{-var};[s,T]}
  \lesssim\exp(C\mathcal N).
\end{aligned}
\end{equation}
It remains to treat \(R^{V(X)}-R^{V(X^{\varepsilon})}\). Taylor's formula for \(V\)
gives
\begin{equation*}
  V(X_v)-V(X_u)=DV(X_u)X_{u,v}+Q_{u,v}^{X},
  \qquad
  Q_{u,v}^{X}=\int_0^1(1-\theta)D^{2}V\bigl(X_u+\theta X_{u,v}\bigr)
              \bigl[X_{u,v},X_{u,v}\bigr]\,d\theta,
\end{equation*}
and similarly for \(X^{\varepsilon}\), hence
\(R_{u,v}^{V(X)}=DV(X_u)R_{u,v}^{X}+Q_{u,v}^{X}\). Consequently,
\begin{equation}
\label{eq:ev-Q}
\begin{aligned}
  \bigl\|Q^{X^{\varepsilon}}-Q^{X}\bigr\|_{\frac p2\text{-var};[u,v]}
  \;\lesssim\;&
  \Bigl(\bigl\|X^{\varepsilon}-X\bigr\|_{\infty}
       +\bigl\|X-X^{\varepsilon}\bigr\|_{p\text{-var};[s,T]}\Bigr)
  \bigl\|X^{\varepsilon}\bigr\|^{2}_{p\text{-var};[u,v]}\\[4pt]
  &+\Bigl(\|X\|_{p\text{-var};[u,v]}
        +\bigl\|X^{\varepsilon}\bigr\|_{p\text{-var};[u,v]}\Bigr)
   \bigl\|X^{\varepsilon}-X\bigr\|_{p\text{-var};[u,v]} .
\end{aligned}
\end{equation}
Then, by \eqref{eq:ev-restes-global}, \eqref{eq:ev-normes-RX}, \eqref{eq:ev-Q} and
\eqref{eq:ev-cm-bloc},
\begin{equation}
\label{eq:ev-R}
\begin{aligned}
  \bigl\|R^{V(X^{\varepsilon})}-R^{V(X)}\bigr\|_{\frac p2\text{-var};[u,v]}
  \;\lesssim\;&
  \bigl\|X^{\varepsilon}-X\bigr\|_{\infty}\,\bigl\|R^{X^{\varepsilon}}\bigr\|_{\frac p2\text{-var};[u,v]}
  +\bigl\|R^{X^{\varepsilon}}-R^{X}\bigr\|_{\frac p2\text{-var};[u,v]}\\
  &+\bigl\|Q^{X^{\varepsilon}}-Q^{X}\bigr\|_{\frac p2\text{-var};[u,v]}\\[4pt]
  \;\lesssim\;&|\varepsilon|\exp(C\mathcal N).
\end{aligned}
\end{equation}
We also have
\begin{equation}
\label{eq:ev-RV}
\begin{aligned}
  \bigl\|R^{V(X^{\varepsilon})}\bigr\|_{\frac p2\text{-var};[u,v]}
  \;\lesssim\;&
  \bigl\|R^{X^{\varepsilon}}\bigr\|_{\frac p2\text{-var};[u,v]}
  +\bigl\|Q^{X^{\varepsilon}}\bigr\|_{\frac p2\text{-var};[u,v]}\\
  \;\lesssim\;&
  \bigl\|R^{X^{\varepsilon}}\bigr\|_{\frac p2\text{-var};[u,v]}
  +\bigl\|X^{\varepsilon}\bigr\|^{2}_{p\text{-var};[u,v]}
  \;\lesssim\;\exp(C\mathcal N).
\end{aligned}
\end{equation}

\medskip
\noindent\textbf{Step 4 (Conclusion).}
We insert into \eqref{eq:ev-etape3-brute} the estimates
\eqref{eq:ev-DeltaV-infini}--\eqref{eq:ev-DeltaV-pvar},
\eqref{eq:ev-normes-X}--\eqref{eq:ev-normes-RX}, \eqref{eq:ev-R},
\eqref{eq:ev-RV} and the hypotheses \eqref{eq:ev-hyp1}--\eqref{eq:ev-hyp4}, except for
\(\|X-X^{\varepsilon}\|_{p\text{-var};[u,v]}\), which we replace by
\eqref{eq:ev-etape2}, and \(\|R^{X}-R^{X^{\varepsilon}}\|_{\frac p2\text{-var};[u,v]}\),
which we replace by \eqref{eq:ev-restes-global}. We obtain
\begin{equation}
\label{eq:ev-prem}
\begin{aligned}
  \bigl\|X-X^{\varepsilon}\bigr\|_{p\text{-var};[u,v]}
  +\bigl\|X'-(X^{\varepsilon})'\bigr\|_{p\text{-var};[u,v]}
  &+\bigl\|R^{X}-R^{X^{\varepsilon}}\bigr\|_{\frac p2\text{-var};[u,v]}\\
  &\lesssim
  |\varepsilon|\,\tomega(u,v)^{1/p}
  \exp\Bigl(C_0\,N_{1,[s,T]}(\tomega)\Bigr).
\end{aligned}
\end{equation}
This gives \eqref{eq:ev-conclusion}. We then repeat the same argument, but this time
replacing \(\|R^{X}-R^{X^{\varepsilon}}\|_{\frac p2\text{-var};[u,v]}\) by
\eqref{eq:ev-prem}, and making \(\tomega(u,v)^{1/p}\) appear in the bounds of
\(\bigl\|R^{X}\bigr\|_{\frac p2\text{-var};[u,v]}\),
\(\bigl\|R^{X^{\varepsilon}}\bigr\|_{\frac p2\text{-var};[u,v]}\),
\(\|X\|^{2}_{p\text{-var};[u,v]}\) and
\(\bigl\|X^{\varepsilon}\bigr\|^{2}_{p\text{-var};[u,v]}\) by means of
Corollary~\ref{cor:bornes-Nalpha}; this yields \eqref{eq:ev-conclusion2}.

\medskip
\noindent\textbf{Step 5 (Second assertion).}
The argument is identical with \(V\) replaced by \(\psi\):
Lemma~\ref{lem:stabilite-integration} applied to \(\psi\in C_b^{3}\) bounds the
difference of the two rough integrals by the same six terms, which
\eqref{eq:ev-conclusion} and the preliminary bounds
\eqref{eq:ev-DeltaV-infini}--\eqref{eq:ev-RV} control by
\(|\varepsilon|\exp(C\mathcal N)\). This gives
\eqref{eq:ev-conclusion-integrale}.
\end{proof}
\label{rem:verif-ito-wentzell}
\begin{remark}[Verification of the assumptions of Theorem~\ref{thm:ito-wentzell}]

Fix \(\mathbf w\) and a first-order operator \(P\). Set
\[
  f:=Pv,
  \qquad
  h:=\bigl(-P\mathcal Lv,\ 0,\dots,0,\ -P\Gamma_1v,\dots,-P\Gamma_nv\bigr),
\]
so that \(\mathrm df=h\,\mathrm d\overline{\mathbf Z}\), where
\(\overline{\mathbf Z}\) is the joint rough path above \(\overline Z_t=(t,B_t,w_t)\),
with the Itô convention for \(B\).

\begin{enumerate}[label=(\roman*)]
\item \emph{Spatial regularity.} Since the coefficients are \(\mathcal C^\infty_b\),
  \(v(r,\cdot)\in\mathcal C^\infty\). Hence \(f\), \(h\), \(Dh\) are smooth in space,
  and \(Df\), \(D^2f\) are jointly continuous.

\item \emph{Temporal control.} By \cite[Definition~2.6 and Theorem~2.8]{DFS2017},
  \(v\) is a regular solution of the backward rough equation. The rough integral
  estimate (Proposition~\ref{prop:itegra}) then gives
  \[
    v_b-v_a=-\sum_{\ell}\Gamma_\ell v_a\,w^\ell_{a,b}
    +O\bigl(|b-a|^{2\alpha}\bigr).
  \]
  Since the coefficients are \(\mathcal C^\infty_b\), the same argument applies to the
  spatial derivatives of \(v\) up to order \(5\), uniformly on compact sets in
  \(\overline z\). Hence \(h\) and \(Dh\) are controlled by \(\overline{\mathbf Z}\),
  continuously in \(\overline z\).

\item \emph{Controlled path.} \(\partial_{\overline{\mathbf Z}}\overline X
  =(\overline b,\overline\sigma_1,\dots,\overline\sigma_m,\overline\beta_1,\dots,\overline\beta_n)\).

\item \emph{Bracket.} \([\overline{\mathbf Z}]_{s,t}=(t-s)I_m\) on the \(B\otimes B\)
  block and vanishes elsewhere. 
\end{enumerate}
\end{remark}
\bibliographystyle{alpha}

\end{document}